\documentclass[11pt]{elsarticle}
\usepackage{mathtools,amsmath,amssymb,amsthm}
\usepackage{mathrsfs}
\usepackage{graphicx}
\usepackage{tikz}
\usetikzlibrary{cd} 
\usetikzlibrary{positioning}
\usepackage[inline]{enumitem}
\usepackage{float}
\usetikzlibrary{calc}
\usepackage{url}

\theoremstyle{plain}
\newtheorem{theorem}{Theorem}[section]
\newtheorem{lemma}[theorem]{Lemma}
\newtheorem{proposition}[theorem]{Proposition}
\newtheorem{fact}[theorem]{Fact}

\theoremstyle{definition}
\newtheorem{definition}[theorem]{Definition}
\newtheorem{remark}[theorem]{Remark}
\newtheorem{corollary}[theorem]{Corollary}
\newtheorem{example}[theorem]{Example}
\newtheorem{question}[theorem]{Question}

\makeatletter
\newcommand{\supp}{\operatorname{supp}}

\newcommand{\cl}{\mathrm{cl}}
\newcommand{\fin}{\mathrm{fin}}
\newcommand{\intt}{\mathrm{int}}

\newcommand{\Rmnum}[1]{\expandafter\@slowromancap\romannumeral #1@}
\makeatother
\DeclareMathOperator{\ua}{\uparrow\!}
\DeclareMathOperator{\da}{\downarrow\!}

\newcommand\Smyth{{\mathcal Q}}
\newcommand\Smythz{\Smyth_0}
\newcommand\Hoare{{\mathcal H}}
\newcommand\Hoarez{\Hoare_0}

\newcommand\Open{{\mathcal O}}
\newcommand\bPi{\boldsymbol\Pi}

\newcommand\diff{\smallsetminus}
\newcommand\eqdef{\mathrel{\buildrel \text{def}\over=}}
\newcommand\nat{\mathbb{N}}
\newcommand\rat{\mathbb{Q}}
\newcommand\limp{\mathrel{\Rightarrow}}
\newcommand\liff{\mathrel{\Leftrightarrow}}

\newcommand\real{\mathbb{R}}
\newcommand\last{\mathop{\mathrm{last}}}

\newcommand\Rp{\real_+}
\newcommand\creal{\overline\real_+}

\newcommand\quasi{\mathrm{q}} %{{\mathrm{qc}}}
\newcommand\QL{\Plotkin^\quasi}
\newcommand\QLV{\QL}

\newcommand\Plotkin{\mathop{\mathcal P\ell}}

\newcommand\Plotkinn{\Plotkin}
\newcommand\PV\Plotkinn %{\mathcal P_{\mathcal V}}

\newcommand\ForAuthors[1]%          %  temporary remark for the
 {\par\smallskip                     %  authors:
  \begin{center}%                    %
   \fbox%                            %    --------
   {\parbox{0.9\linewidth}%          %    |  #1  |
    {\raggedright--- #1}%         %    --------
   }%                                %
  \end{center}%                      %
  \par\smallskip                     %
 }

\makeatletter
\def\ps@pprintTitle{%
  \let\@oddhead\@empty
  \let\@evenhead\@empty
  \def\@oddfoot{\reset@font\hfil\thepage\hfil}
  \let\@evenfoot\@oddfoot
}\makeatother

\begin{document}
\begin{frontmatter}

\title{On Compactly Choquet-Complete spaces}
\tnotetext[t1]{Supported by NSF of China (No.12371457).}

\author[1,2]{Rongqi Xiao}
\ead{rongqixiao2024@163.com}
\address[1]{School of Mathematics, Hunan University, Changsha, Hunan, 410082, China}

\author[2]{Jean Goubault-Larrecq}
\ead{jgl@lmf.cnrs.fr}
\address[2]{Universit\'e Paris-Saclay, CNRS, ENS Paris-Saclay,
  Laboratoire M\'ethodes Formelles, 91190, Gif-sur-Yvette, France}

\author[1]{Xiaodong Jia\corref{a1}}
\ead{jiaxiaodong@hnu.edu.cn}
\cortext[a1]{Corresponding author.}

\author[1]{Qingguo Li}
\ead{liqingguoli@aliyun.com}

\begin{abstract}
  Compactly Choquet-complete spaces were invented in 2019 as a
  technical tool to study LCS-complete spaces, namely $G_\delta$
  subspaces of locally compact sober spaces.  We study them here for
  their own sake, with a few side results on convergence
  Choquet-complete spaces and plain Choquet-complete spaces.  We show
  that the class of compactly Choquet-complete spaces is closed under
  closed subspaces, $G_\delta$ subspaces, retracts, quasi-retracts
  (namely, images under proper maps), images under open continuous
  maps, coproducts, lexicographic sums, lifts and colifts, countable
  products, the Smyth and Hoare hyperspaces and spaces of
  quasi-lenses.  We also show that all regular \v{C}ech-complete
  spaces are stationary compactly Choquet-complete, that compactly
  Choquet-complete spaces are consonant and even $\odot$-consonant,
  Choquet-Wilker, and completely Baire.  They are not all sober, but
  we show that those that are sober are exactly those that are
  well-filtered; similarly, we show that the convergence
  Choquet-complete spaces that are sober are exactly those that are
  monotone convergence spaces.
\end{abstract}
% MSC:
% Primary: 91A44; secondary: 54E52, 54B20, 06B35
% 54E52 — Baire category, Baire spaces: This is the standard home for papers focusing on the Choquet game, Choquet-completeness (compactly/convergence), completely Baire spaces, and Choquet-Wilker properties.
% 54B20 — Hyperspaces in general topology: Directly covers your work
% on the Smyth hyperspace and Hoare hyperspace.
% 06B35 — Continuous lattices and posets, applications: Essential if your paper uses domain theory, Scott topologies, or relates sober, quasi-Polish, and LCS-complete spaces to domains.
% [54D35 — Extensions of spaces (compactifications, supercompactifications, completions, etc.): Standard for Čech-complete and LCS-complete (\(G_{\delta }\)-subspaces of locally compact sober spaces) properties.]
% [54D10 — Lower separation axioms (\(T_{0}\)–\(T_{3}\), etc.): Relevant if you emphasize sober spaces and non-Hausdorff separation properties.]
% [54E50 — Complete metric spaces: Frequently used as a secondary tag for quasi-Polish spaces (which generalize Polish spaces to the non-Hausdorff setting).]
% [54D45 — Local compactness, \(\sigma \)-compactness: Useful if consonant spaces and local compactness play a central role in your results.]
% 91A44 — Games involving topology, set theory, or logic: Optional, if the game-theoretic mechanics of the Choquet game itself are a major focus rather than just a tool for completeness.
\end{frontmatter}

\section{Introduction}

Choquet completeness is a fundamental notion in descriptive set theory
and topology.  Choquet-complete spaces spaces were introduced, under
the name of $\alpha$-favorable spaces, by Gustave Choquet
\cite[Definition~7.11]{Choquet:lectures}, who used them to give an
alternate proof that the completely metrizable subspaces of a
completely metrizable space are its $G_\delta$ subspaces.

Choquet complete spaces have been studied extensively, see the classic
textbook \cite{Kechris:dec} or
\cite{GT:stationary,Martin:games,BLR:Choquet:domain,MS:poset,DM:choquet}
for a necessary incomplete list of papers on the subject. Section~7.6
of \cite{goubault13a} provides an accessible introduction to the
notion. There, one can find that all complete metric spaces, but even
all Yoneda-complete quasi-metric spaces and all continuous dcpos are
Choquet-complete, and that every Choquet-complete space is a Baire
space, for example.

The Choquet-complete spaces are the topological spaces in which player
$\alpha$ has a winning strategy in the (strong) Choquet game, meaning
that the sequence of open sets he plays will have a non-empty
intersection. We will define what the strong Choquet game is below.
The notion has several variants, such as convergence Choquet-complete
spaces \cite{DM:choquet}, rediscovered in
\cite[Definition~50]{deBrecht:qPolish} in connection with quasi-Polish
spaces, where the open sets that $\alpha$ plays are required to form a
neighborhood base of some point. \emph{Compactly Choquet-complete}
spaces were introduced in \cite{DGJL-isdt19} as a technical tool in
the study of LCS-complete spaces, namely $G_\delta$ subspaces of
locally compact sober spaces. The class of LCS-complete spaces itself
arose in connection with problems in topological measure theory. In a
compactly Choquet complete space, the open sets that $\alpha$ plays
are required to form a neighborhood base of some non-empty compact
saturated set. Therefore, compact Choquet completeness sits between
convergence Choquet-completeness and ordinary Choquet-completeness.
However, compact Choquet-completeness has not been studied for its own
sake until now.

\paragraph{Outline}

% The outline of this paper is as follows.
We give a few preliminaries in Section~\ref{sec:prelim}.  The rest of
the paper is roughly comprised of two parts.  In the first part
(Sections~\ref{sec:subspaces}--\ref{sec:hoare}), we show that
compactly Choquet-complete spaces are closed under various
constructions.  In the second part
(Sections~\ref{sec:cech-complete}--\ref{sec:sobriety}), we show that
compactly Choquet-completeness is entailed by or entails various
well-known properties of spaces.  We only list the most salient
results here.

\paragraph{First part}

We show that compact Choquet-completeness is preserved by taking
closed subspaces and $G_\delta$ subspaces but not $\bPi^0_2$ or UCO
subspaces in Section~\ref{sec:subspaces}, by taking lexicographic
sums, coproducts, lifts and colifts in Section~\ref{sec:sums}, by
taking countable products but not uncountable products in
Section~\ref{sec:products}.  In Section~\ref{sec:cont-almost-open}, we
show that it is preserved by taking images under continuous open maps.
% Section~\ref{sec:sums} deals with a notion of lexicographic sums that
% encompasses arbitrary coproducts, lifts and colifts.
We must warn the reader that most of the proofs in the sections cited
until now look similar, and we apologize if you feel bored while
reading them; but there are important if slight differences between
any pair of them.

In Section~\ref{sec:smyth}, we deal with Smyth hyperspaces: spaces of
compact saturated (or non-empty compact saturated) subsets, with the
upper Vietoris topology.  This is a staple of domain theory.  We show
that a space is compactly Choquet-complete if and only if its Smyth
hyperspace is convergence Choquet-complete, if and only if its Smyth
hyperspace is compactly Choquet-complete.  In order to do so, we rely
on specific constructions of infinite trees.  The results of
Section~\ref{sec:smyth} are instrumental in showing that images of
compactly Choquet-complete spaces under proper maps are compactly
Choquet-complete, which we do in Section~\ref{sec:retr}.  As a
consequence, compactly Choquet-complete spaces are closed under
retracts; so are convergence Choquet-complete spaces.

Having dealt with Smyth hyperspaces, it is only natural that we
inquire about Hoare hyperspaces, namely spaces of (possibly non-empty)
closed subsets with the lower Vietoris topology: we show that this
construction preserves compactly Choquet-completeness and convergence
Choquet-completeness in Section~\ref{sec:hoare}, again using trees.
Finally, we deal with spaces of quasi-lenses, one possible incarnation
of the Plotkin hyperspace construction, in
Section~\ref{sec:spaces-lenses-quasi}, and we obtain similar results.

\paragraph{Second part}

We start off by showing that every regular \v{C}ech-complete space is
stationary compactly Choquet-complete in
Section~\ref{sec:cech-complete}.  This refines
\cite[Exercise~7.6.21]{goubault13a}.

We show that a majority of properties of LCS-complete spaces still
hold of compactly Choquet-complete spaces: every compactly
Choquet-complete space is consonant and even $\odot$-consonant
(Section~\ref{sec:consonance}), Choquet-Wilker
(Section~\ref{sec:choq-wilk-spac}), and completely Baire
(Section~\ref{sec:compl-baire-spac}).  Every LCS-complete space is
sober, but there are compactly Choquet-complete spaces that are not
sober, as we argue in Section~\ref{sec:sobriety}.  In general,
sobriety implies a few weaker properties, such as well-filteredness or
monotone convergence.  In the same section, we show that monotone
convergence is equivalent to sobriety for convergence Choquet-complete
spaces, and that well-filteredness is equivalent to sobriety for
compactly Choquet-complete spaces.

We conclude in Section~\ref{sec:conc}, with a short summary and a list
of open questions.

\section{Preliminaries}
\label{sec:prelim}

The following definitions and results, and more, can be found in
\cite{abramsky94,deBrecht:qPolish,DGJL-isdt19,gierz03,goubault13a}.

Given a topological space $X$, we write $\Open(X)$ for the lattice of
open subsets of $X$, $\intt$ for the interior operation, or $\intt_X$
in case we need to specify $X$, and $\cl$ or $\cl_X$ for closure.  We
define $\Smythz (X)$ as the set of all compact saturated subsets of
$X$ with the \emph{upper Vietoris topology}, generated by the sets
$\Box U \eqdef \{Q \in \Smythz (X)\mid Q \subseteq U\}$, where $U$
ranges over the open subsets of $X$.  A subset is \emph{saturated} if
and only if it is equal to the intersection of its open neighborhoods.
We write $\Smyth (X)$ for the subspace of $\Smythz (X)$ consisting of
the non-empty compact saturated subsets.  $\Smyth (X)$ is usually
called the \emph{Smyth hyperspace} of $X$.

We will also write $\Hoarez (X)$ for the set of all closed subsets of
$X$ with the \emph{lower Vietoris topology}, generated by the sets
$\Diamond U \eqdef \{F\in \Hoare (X)\mid F\cap U\ne \emptyset\}$ as a
subbase, where $U$ ranges over the open subsets of $X$.  The
\emph{Hoare hyperspace} $\Hoare (X)$ is its subspace of non-empty
closed subsets of $X$.

Let $L$ be a poset, namely, a partially ordered set. We will write
$\leq$ for its ordering, and we will often say that $x$ is
\emph{below} $y$, or that $y$ is \emph{above} $x$, for $x \leq y$.
% and $X$ be a subset of $L$.
A subset $D$ of $L$ is \emph{directed} if and only if it is non-empty
and for all $d_1,d_2\in D$, there exists $d_3\in D$ such that
$d_1, d_2 \leq d_3$. Dually, a subset $F$ of $L$ is \emph{filtered} if
and only if it is non-empty and for all $f_1,f_2\in F$, there exists
$f_3\in F$ such that $f_3 \leq f_1,f_2$. A poset $L$ is a
\emph{directed-complete poset (dcpo)} if and only if every directed
subset of $L$ has a supremum in $L$.

A subset $U$ of $L$ is \emph{upper} if and only if $x \in U$ and
$x \leq y$ implies $y \in U$. \emph{Lower} sets are defined dually. We
write $\ua A$ for the upward closure of $A$ in $L$, namely for the
smallest upper subset of $L$ that contains $A$. Similarly, we will
write $\da A$ for its downward closure. We will also write $\ua x$ and
$\da x$ instead of $\ua \{x\}$ and $\da \{x\}$, for points $x \in L$.

A subset $U$ of $L$ is \emph{Scott-open} if and only if $U$ is upper
and for every directed subset $D$ of $L$, if $\sup D$ exists and is in
$U$, then $D$ intersects $U$.  The collection of all Scott-open
subsets of $L$ is a topology called the \emph{Scott topology} of $L$.

In Section~\ref{sec:smyth}, we will need to know about algebraic
dcpos.  An element $x$ of a dcpo $L$ is \emph{finite} if and only if for
every directed subset $D$ of $L$ such that $x \leq \sup D$, some
element of $D$ is above $x$ already; equivalently, if  $\ua x$ is Scott-open.
A dcpo is \emph{algebraic} if and only if every point is the sup of a
directed family of finite elements below it.  Then the sets $\ua x$ with $x$
finite form a base of the Scott topology on $L$.

% which we will denote by $\sigma (L)$. The
% topological space $(L,\sigma (L))$ is usually referred as the
% \emph{Scott space} of $L$ and written as $\Sigma L$.
%!!! useful?  Else, remove.

% For any two elements $x,y$ in $L$, $x$ is \emph{way below} $y$, in
% notation $x\ll y$, if and only every directed subset $D\subseteq L$
% whose supremum $\sup D$ exists and is above $y$, some element of $D$
% is above $x$. We write $\dda x$ for $\{y\in L \mid y\ll x\}$. A poset
% is \emph{continuous} if and only if for every $x\in L$, the set
% $\dda x$ is directed and $x=\sup \dda x$. Continuous dcpos are also
% called \emph{continuous domains} or simply \emph{domains}.
%!!! useful?  Else, remove.

Every topological space $X$ has a \emph{specialization preordering},
which we also write as $\leq$, defined by $x \leq y$ if and only if
every open subset that contains $x$ also contains $y$. The closure of
a point $x$ is then $\da x$. $X$ is \emph{$T_0$} if and only if $\leq$
is antisymmetric. A subset of $X$ is saturated if and only if it is
upper with respect to $\leq$.  The specialization ordering of $\Hoare
(X)$ and of $\Hoarez (X)$ is inclusion $\subseteq$, the specialization
ordering of $\Smyth (X)$ and of $\Smythz (Z)$ is \emph{reverse}
inclusion $\supseteq$.

A \emph{well-filtered} space is a topological space $X$ such that for
every open set $U$ and every filtered family
$\mathcal{F}\subseteq \Smythz (X)$, if
$\bigcap \mathcal{F}\subseteq U$ then $F\subseteq U$ for some
$F\in \mathcal{F}$.  We follow \cite[Proposition~8.3.5]{goubault13a}
and we do not require the $T_0$ property in the definition.  In a
well-filtered space, the intersection of a filtered family of compact
saturated subsets is again compact saturated.

A closed subset $C$ of a topological space $X$ is \emph{irreducible}
if and only if it is non-empty, and the fact that $C$ is included in a
union of two closed sets implies that $C$ is included in one of them.
Equivalently, $C$ is non-empty, and for all open subsets $U$ and $V$
of $X$, if both $U$ and $V$ intersect $C$, then $U \cap V$ intersects
$C$.  A $T_0$ topological space is \emph{sober} if and only if every
irreducible closed subset $A$ is the closure of some (necessarily
unique) element $x\in X$, namely $A = \da x$.  Every sober space is
well-filtered.

% A \emph{sobrification} of a space $X$ is a space $X^s$ with a
% continuous map $\eta \colon X \to X^s$ with the universal property
% that for every continuous map $f \colon X \to Y$ where $Y$ is a sober
% space, there is a unique continuous map $f^! \colon X^s \to Y$ (the
% \emph{extension} of $f$) such that $f^! \circ \eta = f$.
% Sobrifications always exist. The \emph{standard sobrification}
% $\Sober (X), \eta^s_X$ is built by defining $\Sober (X)$ as the
% subspace of $\Hoare (X)$ consisting of \emph{irreducible} closed
% subsets of $X$, namely those closed subsets $C$ of $X$ that are
% non-empty and such that if $C$ is included in any union of two closed
% sets, it must be included in one of them. The map $\eta^s_X$ is
% defined as mapping every $x \in X$ to its closure $\da x$. The sets
% $\Diamond U \cap \Sober (X)$ form a subbase of the topology on
% $\Sober (X)$, but in fact they are exactly all the open subsets of
% $\Sober (X)$, and we write them as $\diamond U$ for short.

A topological space $X$ is \emph{locally compact} if and only if for
every $x\in X$ and for every open neighborhood $U$ of $x$, there is a
compact saturated subset $Q\subseteq X$ such that $x\in \intt(Q)$ and
$Q \subseteq U$. An \emph{LCS-complete} space is a topological space
$X$ that is homeomorphic to a $G_\delta$ subspace of a locally compact
sober space $Y$, where $G_\delta$ means a countable intersection of
open sets.  A \emph{domain-complete} space is a topological space $X$
that is homeomorphic to a $G_\delta$ subspace of a continuous dcpo
$Y$, but we will not use them in this paper.  LCS-complete spaces and
domain-complete spaces were introduced and studied
in~\cite{DGJL-isdt19}.
% !!! is domain-complete useful here?  Else, remove.

\paragraph{The strong Choquet game, strategies}

The following can be found, possibly in different wording, in
\cite[Section~7.6.1]{goubault13a}, and in~\cite{DGJL-isdt19} for
compactly Choquet-complete spaces.  The strong Choquet game on a
topological space $X$ is a game between two players called $\alpha$
and $\beta$.  Initially, $\beta$ picks a point $x_0 \in X$ and an open
neighborhood $V_0$ of $x_0$. Then $\alpha$ chooses an open
neighborhood $U_0$ of $x_0$ included in $V_0$, $\beta$ picks a point
$x_1$ in $U_0$ and an open neighborhood $V_1$ included in $U_0$, and
so on.
% This is depicted as follows:
%   \[
%     \begin{array}{@{}l*{4}{c}@{}}
%       \text{player \(\beta\):} & (x_0,V_0), & (x_1,V_1), & (x_2,V_2), & \cdots \\
%       \text{player \(\alpha\):}  & U_0,       & U_1,       & U_2,       & \cdots
%     \end{array}
%   \]
%   where it is implicit that
%   $V_0\supseteq U_0\supseteq V_1\supseteq \cdots$ and $x_n \in U_n$
%   for every $n \in \nat$.
%   % !!! Is this any useful?  Else, remove.

\begin{definition}[Histories, Winning, Choquet-completeness]
  \label{defn:Choquet}
  Let $X$ be a %non-empty
  topological space. 
  % Player $\alpha$ \emph{wins} if and only if $\bigcap_{n\in \nat}U_n$,
  % which is also equal to $\bigcap_{n\in \nat}V_n$, is non-empty.
  % Otherwise, $\beta$ wins.
  An \emph{$\alpha$-history} is a sequence
  $x_0, V_0, U_{0},x_1, V_1, U_{1}, \cdots, \allowbreak U_{n-1},
  x_{n}, V_{n}$ of points $x_i$ and open subsets $U_i$ and $V_i$ of
  $X$, where
  $V_0\supseteq U_0\supseteq V_1\supseteq \cdots \supseteq U_{n-1}
  \supseteq V_n$ and $x_0 \in U_0$, \ldots, $x_{n-1} \in U_{n-1}$,
  $x_n \in V_n$.  A \emph{strategy} for $\alpha$ is a map $\sigma$
  from $\alpha$-histories to open subsets $U_n$ of $X$ such that
  $x_n\in U_n\subseteq V_n$, and defines how $\alpha$ plays in
  reaction to $\beta$'s move.  A \emph{Markov strategy} for $\alpha$
  is one that only depends on the last pair $x_n, V_n$ played by
  $\beta$, but may depend on the turn number $n$; we write
  $\sigma_{(n)} (x_n, V_n)$ instead of
  $\sigma(x_0, V_0, U_0, x_1, V_1, U_1, \cdots, U_{n-1}, x_n, V_n)$ in
  that case.  A \emph{stationary strategy} for $\alpha$ is one that
  only depends on the last pair $x_n, V_n$, not even on the turn
  number $n$, and we then write $\sigma(x_n, V_n)$ instead of
  $\sigma_n (x_n, V_n)$.

  Symmetrically, a \emph{$\beta$-history} is a sequence
  $x_0, V_0, U_{0},x_1, V_1, U_{1}, \cdots, x_{n-1}, V_{n-1}, U_{n-1}$
  where
  $V_0\supseteq U_0\supseteq V_1\supseteq \cdots \supseteq V_{n-1}
  \supseteq U_{n-1}$ and $x_0 \in U_0$, \ldots, $x_{n-1} \in U_{n-1}$.
  A \emph{strategy} for $\beta$ is a map $\tau$ from $\beta$-histories
  to pairs of a point $x_n$ and of an open subset $V_n$ of $X$ such
  that $x_n\in V_n\subseteq U_{n-1}$.  Together, a strategy $\sigma$
  for $\alpha$ and a strategy $\tau$ for $\beta$ determine a unique
  \emph{play}
  $x_0, V_0, U_{0}, x_1, V_1, U_{1}, \cdots, x_{n-1}, V_{n-1},
  U_{n-1}, \cdots$ where $(x_0, V_0) \eqdef \tau ()$,
  $U_0 \eqdef \sigma (x_0, V_0)$,
  $(x_1, V_1) \eqdef \tau (x_0, V_0, U_0)$, and so on. We call this
  the \emph{$\sigma$/$\tau$ play}. This play is:
  \begin{itemize}
  \item \emph{winning}, or \emph{plainly winning}, if and only if
    $\bigcap_{n \in \nat} V_n$ (which is equal to
    $\bigcap_{n \in \nat} U_n$) is non-empty;
  \item \emph{convergent winning} if and only if the sequence of open
    sets $U_n$ played by $\alpha$ (equivalently, $V_n$) forms a base
    of open neighborhoods of some point $x_\infty\in X$; then
    $\bigcap_{n \in \nat} U_n = \ua x_\infty$;
  \item \emph{compactly winning} if and only if the sequence of open
    sets $U_n$ played by $\alpha$ (equivalently, $V_n$) forms
    a base of open neighborhoods of some non-empty compact saturated
    subset $Q_\infty\in \Smythz (X)$; necessarily, then,
    $Q_\infty = \bigcap_{n \in \nat} U_n$.
  \end{itemize}
  A space is \emph{Choquet-complete} or \emph{plainly
    Choquet-complete} (resp.\ \emph{convergence Choquet-complete},
  resp.\ \emph{compactly Choquet-complete}) if and only if $\alpha$
  has a winning (resp.\ convergent winning, compactly winning)
  strategy, namely a strategy $\sigma$ such that for every strategy
  $\tau$ for $\beta$, the $\sigma$/$\tau$ play is winning (resp.\
  convergent winning, compactly winning).  It is \emph{stationary}
  (resp.\ \emph{Markov}) Choquet-complete if and only if the winning
  strategy can be made stationary (resp.\ Markov), and similarly with
  the convergent and compact variants.
\end{definition}
Stationary and Markov strategies were introduced by Galvin and
Telg\'arsky \cite{GT:stationary}.  We will attempt to find Markov or
even stationary strategies when we can, but these notions will
not be central to our work.

We have the implications convergence Choquet-complete $\limp$
compactly Choquet-complete $\limp$ Choquet-complete, and stationary
$\limp$ Markov $\limp$ (general strategies).
\begin{remark}
  \label{rem:compact:conv}
  Remark~9.3 of \cite{DGJL-isdt19} shows that $\{0, 1\}^I$, which is
  compact Hausdorff hence LCS-complete, hence compactly
  Choquet-complete by Proposition~9.1 of \cite{DGJL-isdt19}, is not
  domain-complete as soon as $I$ is uncountable.  The proof really
  shows that it is not convergence Choquet-complete, hence the
  implication convergence Choquet-complete $\limp$ compactly
  Choquet-complete is strict.  We will see another example of this
  failure in Example~\ref{exa:H:boolI}.  We will see in
  Example~\ref{exa:closed:Chc} and in Example~\ref{exa:RI:Chc} that
  the implication compactly Choquet-complete $\limp$ Choquet-complete
  is strict, too.
\end{remark}

For a second-countable space $X$, namely if $X$ has a countable base
of open subsets, many of the notions we have mentioned are the same:
by Theorem~9.5 of \cite{DGJL-isdt19}, for a second-countable $T_0$
space $X$, we have the equivalence compactly Choquet-complete $\liff$
convergence Choquet-complete $\liff$ quasi-Polish $\liff$ LCS-complete
$\liff$ domain-complete.  (The quasi-Polish spaces are a natural
generalization of Polish spaces to the $T_0$ setting, and were
introduced by Matthew de Brecht in \cite{deBrecht:qPolish}.)
Differences start to appear without second-countability, as
Remark~\ref{rem:compact:conv} demonstrates.

\paragraph{Memoryful strategies}

It is standard in topological game theory to write in a relaxed style,
and to describe strategies informally. This is relatively dangerous,
as it may lead to subtle errors. It may also make it unclear whether
the strategies can be made Markov, or stationary, or not. One common
problem with an informal description of strategies is to accidentally
use some form of memory. Explicitly, we may describe how $\alpha$
plays $U_n$, given an $\alpha$-history
$x_0, V_0, U_{0},x_1, V_1, U_{1}, \cdots, U_{n-1}, x_{n}, V_{n}$ by
building some auxiliary data first, let us say $D^*_n$, and then
computing $U_n$ from it. It is tempting to compute $D^*_n$ not just
from the $\alpha$-history, but also from the previous values $D^*_0$,
\ldots, $D^*_{n-1}$, but that is not allowed by the definition:
$\sigma$ only takes the $\alpha$-history as argument, not the various
auxiliary data $D^*_i$.
% For an example of this situation, see the proof of
% Proposition~9.1 of \cite{DGJL-isdt19}, where the auxiliary data

It is folkore that this problem is inconsequential. The reason is that
we can recompute $D^*_0$, \ldots, $D^*_{n-1}$, using $\sigma$
recursively.  Formally, let us call a \emph{memoryful} strategy any
function $\mu$ from pairs
$(x_0, V_0, U_{0},x_1, V_1, U_{1}, \cdots, U_{n-1}, x_{n}, V_{n};
D^*_0, \cdots, D^*_{n-1})$ of an $\alpha$-history and a list of
(previously computed) auxiliary data to pairs $(U_n, D^*_n)$ of an
open set $U_n$ such that $x_n \in U_n \subseteq V_n$ and a new piece
of data $D^*_n$. The list $D^*_0, \cdots, D^*_{n-1}$ is the
\emph{memory}. Winning memory strategies (possibly compactly winning
or convergent winning) are defined in the expected way.

Winning with an ordinary strategy $\sigma$ (possibly in the compact or
convergent sense) implies winning with a memoryful strategy $\mu$: we
take the set of auxiliary data to be the uninformative set $\{*\}$,
and we define
$\mu (x_0, V_0, U_{0},x_1, V_1, U_{1}, \cdots, U_{n-1}, x_{n}, V_{n};
*, \cdots, *)$ as
$(\sigma (x_0, V_0, U_{0},x_1, \allowbreak V_1, U_{1}, \allowbreak
\cdots, \allowbreak x_{n}, V_{n}), *)$. Conversely, the existence of a
(compactly, convergent) winning memoryful strategy $\mu$ entails the
existence of a (compactly, convergent) winning strategy in the
ordinary sense, which we will write as $\mu^\circ$: we define
$\mu^\circ (x_0, V_0, U_{0},x_1, V_1, U_{1}, \cdots, U_{n-1}, x_{n},
V_{n})$ as $U'_n$ where $U'_i$ and $D^*_i$ are defined by induction on
$i \in \{0, 1, \cdots, n\}$ by:
\[
  (U'_i, D^*_i) \eqdef \mu (x_0, V_0, U_{0},x_1, V_1, U_{1}, \cdots,
  U_i, x_i, V_i; D^*_0, \cdots, D^*_{i-1}).
\]
This formula looks strange, because it defines $U'_i$ but uses $U_0$,
\ldots, $U_{i-1}$ on the right-hand side. This does not matter,
because $U'_i$ will always be equal to $U_i$ in any actual game.
Explicitly, let us imagine $\alpha$ wins with a memoryful strategy
$\mu$. We claim that it also wins with $\mu^\circ$. In the first
round, given $x_0, V_0$, $\alpha$ plays
$U_0 \eqdef \mu^\circ (x_0, V_0)$, which is obtained by letting
$U_0 \eqdef U'_0$ with $(U'_0, D^*_0) \eqdef \mu (x_0, V_0; )$. Then
$\beta$ plays a new point $x_1$ and an open set $V_1$, with
$x_1 \in V_1 \subseteq U_0$. In the second round, $\alpha$ plays
$U_1 \eqdef \mu^\circ (x_0, V_0, U_0, x_1, V_1)$, which by definition
is $U_1 \eqdef U'_1$ where
$(U'_1, D^*_1) \eqdef \mu (x_0, V_0, U_0, x_1, V_1; D^*_0)$, and
$D^*_0$ is itself obtained by the formula
$(U'_0, D^*_0) \eqdef \mu (x_0, V_0; )$.  Notice that we have reused
the notation $U'_0$: this is indeed the same $U'_0$ as in the first
round. We continue this way, producing open sets $U_n \eqdef U'_n$ for
each $n \in \nat$.  Since $\mu$ is (plainly, resp.\ compactly or
convergent) winning, $\bigcap_{n \in \nat} U'_n$ is non-empty (resp.\
the sets $U'_n$ form a base of open neighborhoods of some compact set,
or of some point).  Because $U_n=U'_n$ for every $n$, $\mu^\circ$ is
winning (resp.\ compactly winning, convergent winning).

\paragraph{$\sigma$-plays}

Fixing a strategy $\sigma$ for $\alpha$ (or a memoryful strategy
$\mu$, and letting $\sigma \eqdef \mu^\circ$) on a topological space
$X$, we call a \emph{$\sigma$-play} (resp.\ a $\mu$-play) any infinite
sequence $x_0, V_0, U_0, \cdots, x_n, V_n, U_n, \cdots$ where each
$x_n$ is a point of $X$, each $V_n$ and each $U_n$ is an open subset
of $X$, and:
\begin{itemize}
\item $x_0, V_0, U_0, \cdots, x_n, V_n$ is an $\alpha$-history for
  every $n \in \nat$,
\item $U_n = \sigma (x_0, V_0, U_0, \cdots, x_n, V_n)$ for every $n
  \in \nat$.
  % ;
% \item $x_n \in V_n \subseteq U_{n-1}$ for every $n \geq 1$.
\end{itemize}
% In other words, a $\sigma$-play is a sequence such that
% $x_0, V_0, U_0, \cdots, x_n, V_n$ is an $\alpha$-history,
% for every $n \in \nat$
For every strategy $\tau$ for $\beta$, the $\sigma$/$\tau$ play is a
$\sigma$-play.  Conversely, every $\sigma$-play is a $\sigma$/$\tau$
play for some strategy $\tau$ for $\beta$ on $X$.  It suffices to
define $\tau$ so that $\tau (x_0, V_0, U_0, \cdots, x_{n-1}, V_{n-1},
U_{n-1})$ is $(x_n, V_n)$ for every $n \in \nat$, and is arbitrary
otherwise.

As a consequence, given any $\sigma$-play written as above, if
$\sigma$ is winning then $\bigcap_{n \in \nat} U_n$ is non-empty; if
$\sigma$ is compactly winning then ${(U_n)}_{n \in \nat}$ is a base of
open neighborhoods of some compact saturated subset $Q_\infty$ of $X$;
and if $\sigma$ is convergence winning then ${(U_n)}_{n \in \nat}$ is
a base of open neighborhoods of some point $x_\infty$ of $X$; and
similarly with $V_n$ instead of $U_n$.

\section{Subspaces}
\label{sec:subspaces}

We start our technical developments by asking ourselves which
subspaces of a compactly Choquet-complete space are compactly
Choquet-complete. While we don't have a definite answer to that
question, two classes of subspaces stick out: $G_\delta$ subspaces and
closed subspaces.

\begin{theorem}
  \label{thm:Gdelta}
  Every $G_\delta$ subspace $Y$ of a compactly Choquet-complete space
  $X$ is compactly Choquet-complete.
  % If $\alpha$ has a Markov
  % compactly winning strategy on $X$, then it has a Markov compactly
  % winning strategy on $Y$.
  Similarly with ``convergence'' or ``plainly'' in lieu of
  ``compactly''.
\end{theorem}
\begin{proof}
  Let $\sigma$ be a compactly winning strategy for player $\alpha$ on
  $X$. Let $Y$ be a $G_\delta$ subset of $X$, equipped with the
  subspace topology. We write $Y$ as $\bigcap_{n \in \nat} W_n$, where
  each $W_n$ is open in $X$.
  % Without loss of generality, we may assume that
  % $W_0 \supseteq W_1 \supseteq \cdots \supseteq W_n \supseteq \cdots$,
  % by replacing each $W_n$ with $W_0 \cap \cdots \cap W_n$ if
  % necessary.

  For every open subset $V$ of $Y$, there exists a largest open subset
  $\overline{V}$ of $X$ such that $\overline{V} \cap Y = V$:
  $\overline{V}$ is the union of all open subsets of $X$
  whose intersection with $Y$ is contained in $V$.

  We define a strategy for $\alpha$ on $Y$ by simulating $\sigma$ on
  $X$. It will be easier to define this strategy as a memoryful
  strategy $\mu$. The idea is as follows.  Player $\beta$ starts with
  $y_0, V_0$, where $y_0 \in V_0$ and $V_0$ is open in $Y$.  Player
  $\alpha$ transforms this into the start of a game in $X$, where a
  simulated version of $\beta$ would have played
  $y_0, \overline V_0 \cap W_0$.  Then $\alpha$ computes
  $U^*_0 \eqdef \sigma (y_0, \overline V_0 \cap W_0)$ in $X$, and
  plays $U_0 \eqdef U^*_0 \cap Y$ in $Y$. Now $\beta$ responds with
  $y_1, V_1$, which we simulate as though $\beta$ had played
  $y_1, \overline V_1 \cap W_1 \cap U^*_0$ in $X$.  This allows
  $\alpha$ to compute
  $U^*_1 \eqdef \sigma (y_0, \overline V_0 \cap W_0, U^*_0, y_1,
  \overline V_1 \cap W_1 \cap U^*_0)$, and to play
  $U_1 \eqdef U^*_1 \cap U$ in $Y$. This goes on. However, notice that
  $\alpha$ needs to have access to $U^*_0$ when computing $U^*_1$. We
  cannot define $U^*_0$ as a function of $U_0$ alone, and this is why
  we need a memoryful strategy $\mu$: the sets $U^*_i$ will be the
  auxiliary data.  For uniformity of notation, we will write
  $U^*_{-1}$ for the whole space $X$.

  Formally, for every $\alpha$-history
  $y_0, V_0, U_0, \cdots, U_{n-1}, y_n, V_n$ on $Y$ and every memory
  $U^*_0, \cdots, U^*_{n-1}$ (and letting $U^*_{-1} \eqdef X$), we
  define
  $(U_n, U^*_n) \eqdef \mu (y_0, V_0, U_0, \cdots, U_{n-1}, y_n, V_n;
  U^*_0, \cdots, U^*_{n-1})$ by:
  \begin{itemize}
  \item
    $U^*_n \eqdef \sigma (y_0, \overline V_0 \cap W_0 \cap U^*_{-1},
    U^*_0, \cdots, %U^*_{n-1},
    y_n, \overline V_n \cap W_n \cap
    U^*_{n-1})$,
  \item and $U_n \eqdef U^*_n \cap Y$.
  \end{itemize}
  Formally, we only define $U_n$ and $U^*_n$ this way provided that
  $y_0, \overline V_0 \cap W_0 \cap U^*_{-1}, U^*_0,
  \cdots, %U^*_{n-1},
  y_n, \overline V_n \cap W_n \cap U^*_{n-1}$ is an $\alpha$-history
  on $X$ at all; otherwise, $U_n$ and $U^*_n$ are defined arbitrarily
  so that $y_n \in U_n \subseteq V_n$.  This will not matter.

  Let $\tau$ be any strategy for $\beta$ on $Y$.  We write the
  $\mu$/$\tau$ play as $y_0, V_0, U_0, \cdots, y_n, V_n, U_n, \cdots$,
  and we let $U^*_n$ be the associated auxiliary data.  We will show
  that the $\mu$/$\tau$ play is compactly winning by comparing it to
  the $\sigma$-play
  $y_0, V'_0, U^*_{0}, \cdots, y_n, V'_n, U^*_n, \cdots$, where:
  \begin{align*}
    V'_n & \eqdef \overline V_n \cap W_n \cap U^*_{n-1}
  \end{align*}
  for every $n \in \nat$.  We check that this is a $\sigma$-play,
  namely that $y_0, V'_0, U^*_0, \cdots, y_n, V'_n$ is an
  $\alpha$-history and that
  $U^*_n = \sigma (y_0, V'_0, U^*_0, \cdots, y_n, V'_n)$ for every
  $n \in \nat$.  Simultaneously we show that $U_n = U^*_n \cap Y$.  We
  do this by induction on $n$.
  % all this by course-of-values induction on $n$, namely by assuming
  % that the property is already true for all indices strictly less than
  % $n$.

  For every $n \in \nat$, it is clear that $V'_n \subseteq U^*_{n-1}$.
  We verify that $y_n \in \overline
  V'_n$. %$V_n \cap W_n \cap U^*_{n-1}$.
  % We recall that $U^*_{-1} = X$ and we let $U_{-1} \eqdef Y$, in case
  % $n=0$, so $U_{-1} = U^*_{-1} \cap Y$.
  By definition of the $\mu$/$\tau$ play, and in particular how $\tau$
  is used at round $n$,
  $(y_n, V_n) = \tau (y_0, V_0, U_0, \cdots, y_{n-1}, V_{n-1},
  U_{n-1})$, so $y_n \in V_n \subseteq U_{n-1}$.  Hence
  $y_n \in \overline V_n$, and if $n \geq 1$ then
  $y_n \in U_{n-1} = U^*_{n-1} \cap Y$ (by induction hypothesis)
  $\subseteq U^*_{n-1}$; if $n=0$, then $y_n \in U^*_{n-1}$ since
  $U^*_{-1} = X$ by convention.  Since $\tau$ is a strategy on $Y$,
  $y_n \in Y \subseteq W_n$.  This shows that
  $y_n \in \overline V_n \cap W_n \cap U^*_{n-1} = V'_n$, as claimed.

  When $n=0$, $y_0 \in V'_0$, so $y_0, V'_0$ is an $\alpha$-history.
  When $n \geq 1$, $y_n \in V'_n \subseteq U^*_{n-1}$.  Additionally,
  $y_0, V'_0, U^*_0, \cdots, y_{n-1}, V'_{n-1}$ is an $\alpha$-history
  and $U^*_{n-1} = \sigma (y_0, V'_0, U^*_0, \cdots, y_n, V'_n)$ by
  induction hypothesis, so
  $y_0, V'_0, U^*_0, \cdots, y_{n-1}, V'_{n-1}, U^*_{n-1}, y_n, V'_n$
  is an $\alpha$-history.  It follows from the definition of $\mu$
  (and the fact that each $V'_i$ is equal to
  $\overline V_i \cap W_i \cap U^*_{i-1}$) that
  $U^*_n = \sigma (y_0, V'_0, U^*_0, \cdots, y_{n-1}, V'_{n-1},
  \allowbreak U^*_{n-1}, y_n, V'_n)$ and that $U_n = U^*_n \cap Y$.
  This completes our proof that $y_0, V'_0, U^*_{0}, \cdots, y_n,
  V'_n, U^*_n, \cdots$ is a $\sigma$-play.

  Since the strategy $\sigma$ is compactly winning on $X$, the
  intersection $Q_\infty = \bigcap_{n \in \nat} U^*_n$ is a non-empty
  compact subset of $X$.  For every $n \in \nat$, we have
  $U^*_n \subseteq V'_n = \overline V_n \cap W_n \cap U^*_{n-1}
  \subseteq W_n$.  Therefore:
  \[
    Q_\infty = \bigcap_{n \in \nat} U^*_n \subseteq \bigcap_{n \in
      \nat} W_n = Y.
  \]
  It is well-known that compactness is an absolute property: a subset
  of a subspace $Y$ of $X$ is compact in $Y$ if and only if it is
  compact in $X$.  Hence $Q_\infty$ is compact not just in $X$, but
  also in $Y$.  Additionally, since $Q_\infty \subseteq Y$, we have:
  \[
    \bigcap_{n \in \nat} U_n = \bigcap_{n \in \nat} (U^*_n \cap Y) =
    \left( \bigcap_{n \in \nat} U^*_n \right) \cap Y = Q_\infty \cap Y =
    Q_\infty.
  \]
  This in particular shows that $Q_\infty$ is saturated.  It remains
  to show that ${(U_n)}_{n \in \nat}$ is a base of open neighborhoods
  of $Q_\infty$ in $Y$. Let $U$ be any open neighborhood of
  $Q_\infty$ in $Y$.  Then $U = \overline{U} \cap Y$. Since
  ${(U^*_n)}_{n \in \nat}$ is a base of open neighborhoods of
  $Q_\infty$ in $X$, there is an $n \in \nat$ such that
  $U^*_n \subseteq \overline{U}$. Then:
  \[
    U_n = U^*_n \cap Y \subseteq \overline{U} \cap Y = U.
  \]
  Therefore $\mu$ is a compactly winning memoryful strategy for
  $\alpha$ on $Y$, and then $\mu^\circ$ is a compactly winning
  strategy for $\alpha$ on $Y$.

  % If $\sigma$ is Markov, then the formulas defining $\mu$ simplify to
  % $U^*_n \eqdef \sigma_{(n)} (y_n, \overline V_n \cap W_n \cap
  % U^*_{n-1})$ and $U_n \eqdef U^*_n \cap Y$.  We note that $U^*_n$
  % does not depend on the memory $U^*_0, \cdots, U^*_{n-1}$ any longer,
  % so $\mu^\circ$ is equivalently defined by
  % $\mu^\circ (y_n, V_n) \eqdef \sigma_{(n)} (y_n, V^*_n) \cap Y$, and
  % is therefore itself Markov.

  Finally, if $\sigma$ is convergent winning, then $Q_\infty$ is equal
  to $\ua x_\infty$ for some point $x_\infty \in X$, taking the upward
  closure in $X$.  Since $Q_\infty \subseteq Y$, $x_\infty$ is in fact
  in $Y$.  We have just argued that ${(U^*_n)}_{n \in \nat}$ is a base
  of open neighborhoods of $Q_\infty$ in $X$, hence a base of open
  neighborhoods of $x_\infty$ in $X$.  Therefore $\mu$ is convergent
  winning.  If instead $\sigma$ is plainly winning, then
  $\bigcap_{n \in \nat} U^*_n$ is non-empty, and included in
  $\bigcap_{n \in \nat} W_n = Y$, as we have seen, and therefore $\mu$
  is plainly winning.
\end{proof}

% \begin{remark}
%   \label{rem:Gdelta}
%   If $\alpha$ has a \emph{stationary} compactly winning strategy $\sigma$
%   on $X$, then $\mu^\circ$ is only Markov, not stationary, in general:
%   $\mu^\circ (y_n, V_n) = \sigma_{(n)} (y_n, \overline V_n \cap W_n) \cap
%   Y$ depends on $n$ through $W_n$.
% \end{remark}

We proceed with closed subspaces.  In metric spaces, closed subsets
are $G_\delta$, but this is no longer true in more general topological
spaces.  In general $T_0$ spaces, $G_\delta$ subsets are upper, while
closed subsets are lower, for example.  However, the proof of the
following theorem is very similar to the proof of the previous one.

\begin{theorem}
  \label{thm:closed}
  Every closed subspace $F$ of a compactly Choquet-complete space $X$
  is compactly Choquet-complete.
  % If $\alpha$ has a Markov, resp.\
  % stationary compactly winning strategy in $X$, then it has a
  % Markov,
  % resp.\ stationary compactly winning strategy in $F$.
  Similarly with
  ``convergence'' instead of ``compactly''.
\end{theorem}
\begin{proof}
  Let us write $F^c$ for the complement $X\diff F$, which is open in
  $X$.  For every open set $V$ of the subspace $F$, $V = V' \cap F$
  for some open subset $V'$ of $X$, and then
  $\overline V \eqdef V' \cup F^c$ is the largest open subset of $X$
  whose intersection with $F$ equals $V$, as one checks easily.  In
  particular, it is independent of the choice of $V'$, and:
  \[
    V = \overline V \cap F.
  \]

  Let $\sigma$ be a compactly winning strategy for $\alpha$ on $X$.
  We define a memoryful strategy $\mu$ for $\alpha$ on $F$.  Memories
  will be list of open subsets $U^*_0, \cdots, U^*_{n-1}$ of $X$, and
  we define $U^*_{-1}$ as $X$ by convention.  For every
  $\alpha$-history $y_0, V_0, U_0, \cdots, U_{n-1}, y_n, V_n$ on $F$
  and every memory, we define
  $(U_n, U^*_n) \eqdef \mu (y_0, V_0, U_0, \cdots, U^*_{n-1},
  \allowbreak y_n, V_n; U^*_0, \cdots, U^*_{n-1})$ by:
  \begin{itemize}
  \item
    $U^*_n \eqdef \sigma (y_0, \overline V_0 \cap U^*_{-1}, U^*_0,
    \cdots,
    % U^*_{n-1},
    y_n, \overline V_n \cap U^*_{n-1})$,
  \item and $U_n \eqdef U^*_n \cap F$.
  \end{itemize}
  This is very similar to the construction of
  Theorem~\ref{thm:Gdelta}, except that we do not take intersections
  with $W_n$.  As we did there, we only define $U_n$ and $U^*_n$ as
  above provided that
  $y_0, \overline V_0 \cap U^*_{-1}, U^*_0, \cdots, %U^*_{n-1},
  y_n, \overline V_n \cap U^*_{n-1}$ is an $\alpha$-history on $X$ at
  all; otherwise, $U_n$ and $U^*_n$ are defined arbitrarily so that
  $y_n \in U_n \subseteq V_n$.

  Let $\tau$ be any strategy for $\beta$ on $F$.  Let us write the
  $\mu$/$\tau$ play as
  $y_0, V_0, U_{0}, y_1, V_1, U_{1}, \cdots, y_{n-1}, \allowbreak
  V_{n-1}, U_{n-1}, \cdots$.  We claim that
  $y_0, V'_0, U^*_{0}, \cdots, y_n, V'_n, U^*_n, \cdots$ is a
  $\sigma$-play on $X$, where:
  \begin{align*}
    V'_n & \eqdef \overline V_n \cap U^*_{n-1}
  \end{align*}
  for every $n \in \nat$.  We do this by induction on $n$, showing
  that $U_n = U^*_n \cap F$ at the same time.

  For every $n \in \nat$, it is clear that $V'_n \subseteq U^*_{n-1}$.
  We verify that $y_n \in \overline V'_n$.  By definition of the
  $\mu$/$\tau$ play,
  $(y_n, V_n) = \tau (y_0, V_0, U_0, \cdots, y_{n-1}, V_{n-1},
  U_{n-1})$, so $y_n \in V_n \subseteq U_{n-1}$.  Hence
  $y_n \in \overline V_n$, and if $n \geq 1$ then
  $y_n \in U_{n-1} = U^*_{n-1} \cap F$ (by induction hypothesis)
  $\subseteq U^*_{n-1}$; if $n=0$, then $y_n \in U^*_{n-1}$ since
  $U^*_{-1} = X$ by convention.

  When $n=0$, $y_0 \in V'_0$, so $y_0, V'_0$ is an $\alpha$-history.
  When $n \geq 1$, $y_n \in V'_n \subseteq U^*_{n-1}$.  Using the
  induction hypothesis,
  $y_0, V'_0, U^*_0, \cdots, y_{n-1}, V'_{n-1}, U^*_{n-1}, y_n, V'_n$
  is an $\alpha$-history.  It follows from the definition of $\mu$
  (and the fact that each $V'_i$ is equal to
  $\overline V_i \cap U^*_{i-1}$) that
  $U^*_n = \sigma (y_0, V'_0, U^*_0, \cdots, y_{n-1}, V'_{n-1},
  \allowbreak U^*_{n-1}, y_n, V'_n)$ and that $U_n = U^*_n \cap F$.

  Since $\sigma$ is compactly winning on $X$, the intersection
  $Q'_\infty = \bigcap_{n \in \nat} U^*_n$ is a non-empty compact
  subset of $X$.  Since $F$ is closed,
  \[
    Q_\infty \eqdef Q'_\infty \cap F
  \]
  is compact in $F$.  Using the fact that the specialization
  preordering of $F$ is the restriction of that of $X$ to $F$,
  $Q_\infty$ is saturated in $F$.  The set $Q_\infty$ is non-empty:
  otherwise, $Q'_\infty$ would be disjoint of $F$, hence included in
  $F^c$.  Since ${(U^*_n)}_{n \in \nat}$ is a base of open
  neighborhoods of $Q'_\infty$, this would entail that
  $U^*_n \subseteq F^c$ for some $n \in \nat$, hence $U^*_n$ would be
  disjoint from $F$.  This is impossible since $y_n \in U^*_n$, by
  definition of the $\sigma$-play, and since $y_n \in F$, by
  definition of the $\mu$/$\tau$ play, which takes place in $F$.

  For every $n \in \nat$, $Q_\infty \subseteq U^*_n \cap F = U_n$.  In
  order to see that the sets $U_n$ form a base of open neighborhoods
  of $Q_\infty$ in $F$, let $U$ be any open neighborhood of $Q_\infty$
  in $F$.  Since $Q_\infty = Q'_\infty \cap F$, $Q'_\infty$ is
  included in $Q_\infty \cup F^c$, which is included in
  $U \cup F^c = (\overline U \cap F) \cup F^c = \overline U \cup F^c$.
  The sets $U^*_n$ form a base of open neighborhoods of $Q'_\infty$,
  so $U^*_n \subseteq \overline U \cup F^c$ for some $n \in \nat$.
  Then
  $U_n = U^*_n \cap F = U^*_n \cap F \subseteq (\overline U \cup F^c)
  \cap F = \overline U \cap F = U$.

  % If $\sigma$ is Markov, then $\mu$ is defined by
  % $U^*_n \eqdef \sigma_{(n)} (y_n, \overline V_n \cap U^*_{n-1})$,
  % $U_n \eqdef U^*_n \cap F$, so
  % $\mu^\circ (y_n, V_n) = \sigma_{(n)} (y_n, \overline V_n) \cap F$:
  % hence $\mu^\circ$ is Markov.  If $\sigma$ is stationary, then this
  % formula does not even depend on $n$, so $\mu^\circ$ is stationary.

  Finally, if $\sigma$ is convergent winning, then
  $Q'_\infty = \bigcap_{n \in \nat} U^*_n$ is the upward closure in
  $X$ of a point $x_\infty$.  We have seen that
  $Q_\infty = Q'_\infty \cap F$ is non-empty, so $\ua x_\infty \cap F$
  is non-empty; since $F$ is closed hence lower, $x_\infty$ is a point
  of $F$.  We have also seen that ${(U_n)}_{n \in \nat}$ is a base of
  open neighborhoods of $Q_\infty$, hence of $x_\infty$.
\end{proof}

\begin{corollary}
  \label{corl:closed:Gdelta}
  Given a closed subset $F$ and a $G_\delta$ subset $G$ of a compactly
  (resp.\ convergence)
  Choquet-complete % (resp.\ Markov compactly Choquet-complete)
  space $X$, the subspace $F \cap G$ is compactly (resp.\ convergence)
  Choquet-complete. % (resp.\
  % Markov compactly Choquet-complete).
\end{corollary}
\begin{proof}
  $F \cap G$ is a closed subspace of the $G_\delta$ subspace $G$ of $X$.
\end{proof}

\begin{example}
  \label{exa:closed}
  The following is an example of a (stationary) Choquet-complete space
  $X$ with a closed subspace $F$ that is not Choquet-complete.  We
  give $\rat$ its usual metric topology.  We define $X$ as the union
  of $\rat$ plus a fresh element $\top$.  Its open subsets are the
  sets of the form $U \cup \{\top\}$ where $U$ is open in $\rat$, plus
  the empty set.  (This is the colift of $\rat$, which will be the
  subject of Corollary~\ref{corl:colift}.  $X$ is a well-known example
  of a Baire space that is not completely Baire.  We will touch upon
  the notion in Proposition~\ref{prop:cBaire}.)  $F$ is its subspace
  $\rat$.
\end{example}
\begin{proof}
  In order to see that $F = \rat$ is not Choquet-complete, we
  enumerate its elements as $q_n$, $n \in \nat$, and we define a
  strategy $\tau$ for $\beta$ by $\tau () \eqdef (q_0, \rat)$ and by
  letting $(x_n, V_n) \eqdef \tau (\cdots, x_{n-1}, V_{n-1}, U_{n-1})$
  be obtained by letting $V_n \eqdef U_{n-1} \diff \{q_n\}$ and $x_n$
  be $q_m$ where $m$ is the first natural number such that
  $q_m \in V_n$.  This is well-defined because every non-empty open
  subset of $\rat$ is infinite: so $U_{n-1}$ is infinite, hence $V_n$
  is infinite and therefore non-empty; $V_n$ is open because $U_{n-1}$
  is and because $\{q_n\}$ is closed.  Whatever strategy $\sigma$
  player $\alpha$ uses, $\bigcap_{n \in \nat} V_n$ contains no $q_n$,
  hence is empty, and $\sigma$ is not winning.  Therefore $F$ is not
  Choquet-complete.

  $F$ is closed in $X$, being the complement of $U \cup \{\top\}$ with
  $U$ empty.

  We define a stationary strategy $\sigma$ for $\alpha$ on $X$ as
  follows: $\sigma (x_n, V_n)$ is defined as $V_n$.  Whatever strategy
  $\tau$ player $\beta$ uses, every $V_n$ must contain $\top$, so
  $\bigcap_{n \in \nat} V_n$ contains $\top$ and is therefore
  non-empty.  Hence $X$ is stationary Choquet-complete.
\end{proof}

\begin{example}
  \label{exa:closed:Chc}
  The space $X$ of Example~\ref{exa:closed} is Choquet-complete, as we
  have seen, but is not compactly Choquet-complete.  Otherwise, its
  closed subspace $F$ would be compactly Choquet-complete by
  Theorem~\ref{thm:closed}, but it is not even Choquet-complete.
  Hence the implication compactly Choquet-complete $\limp$
  Choquet-complete is strict in general.  This space is not Hausdorff,
  and not even $T_1$.  We will see a Hausdorff example in
  Example~\ref{exa:RI:Chc}.
\end{example}

One may wonder whether other kinds of subspace constructions preserve
compact Choquet-completeness.  Considering that the quasi-Polish
spaces of a quasi-Polish subspace are its $\bPi^0_2$ subspaces
\cite[Corollary 23]{deBrecht:qPolish}, and since the quasi-Polish
spaces are exactly the second-countable compactly Choquet-complete
spaces \cite[Theorem~9.5]{DGJL-isdt19}, it is tempting to have a look
at $\bPi^0_2$ spaces here.  Let us recall what they are.  A \emph{UCO
  subset} (short for union of closed and open) of a space $X$ is a
subset of the form
$U \limp V \eqdef \{x \in X \mid \text{if }x \in U \text{ then } x \in
V\}$, where $U$ and $V$ are open in $X$; equivalently, of the form
$F \limp F' \eqdef \{x \in X \mid \text{if }x \in F \text{ then } x
\in F'\}$, where $F$ and $F'$ are closed.
% ; replacing $V$ by $U \cap V$
% shows that we can require $V$ to be included in $U$.
A \emph{$\bPi^0_2$-subset} of $X$ is the intersection of countably
many UCO subsets.
\begin{example}
  \label{exa:UCO}
  $\bPi^0_2$ subspaces of compactly Choquet-complete spaces are not
  compactly Choquet-complete in general.  In fact, even UCO subspaces
  of compact Hausdorff spaces $X$ may fail to be compactly
  Choquet-complete: see Proposition~14.5 of \cite{DGJL-isdt19} for a
  counterexample.  The counterexample is $[0, 1]^I$ where $I$ is an
  uncountable set, and the UCO subset $F_I \limp F'_I$ is defined by:
  $F_I \eqdef C^I$, where $C$ is a closed subset of $[0, 1]$ with
  empty interior, containing $0$ and some other point (for example,
  $C \eqdef \{0, 1\}$), and $F'_I$ contains just the all zero vector.
  The next proposition will justify why compact Hausdorff spaces, and
  more generally locally compact sober spaces, are compactly
  Choquet-complete.
\end{example}

It is already known that every LCS-complete space is compactly
Choquet-complete \cite[Proposition 9.1]{DGJL-isdt19}.  As a special
case, every locally compact sober space is compactly Choquet-complete.
We give the proof of the following because it is simple, and as an
opportunity to show that $\alpha$ even has a \emph{stationary}
compactly winning strategy in this setting.
\begin{lemma}
  \label{lemma:loccomp}
  Every locally compact sober space $X$ is stationary compactly
  Choquet-complete.
\end{lemma}
\begin{proof}
  We define a stationary strategy $\sigma$ for $\alpha$.  For every
  $\alpha$-history
  $(x_0, V_0, U_{0},x_1, V_1, U_{1}, \allowbreak \cdots, \allowbreak
  x_{n}, V_{n})$, let $Q_n$ be a compact saturated neighborhood of
  $x_n$ included in $V_n$ and $U_n \eqdef \intt (Q_n)$.  We define
  $\sigma (x_{n}, V_{n})$ as $U_n$.  (As a technical aside, we collect
  all necessary sets $Q_n$, depending on the $\alpha$-history, using
  the Axiom of Choice.  Note that we are indeed defining a stationary
  strategy.) Now, given any play
  $x_0, V_0, U_{0}, x_1, V_1, U_{1}, \cdots, x_{n-1}, V_{n-1},
  U_{n-1}, \cdots$, with the associated sets $Q_n$, we have
  $V_0 \supseteq Q_0 \supseteq U_0 \supseteq \cdots \supseteq V_n
  \supseteq Q_n \supseteq U_n \supseteq \cdots$, and
  $\bigcap_{n \in \nat} U_n = \bigcap_{n \in \nat} Q_n$.  Since $X$ is
  well-filtered, the latter is compact saturated.  Additionally, every
  open neighborhood $U$ of $\bigcap_{n \in \nat} Q_n$ contains some
  $Q_n$ by well-filteredness, hence $U_n$.  Taking $U$ empty shows
  that if $\bigcap_{n \in \nat} Q_n$ were empty, then $Q_n$ would be
  empty for some $n \in \nat$, which is impossible since
  $x_n \in Q_n$; hence $\bigcap_{n \in \nat} Q_n$ is non-empty.
\end{proof}

Lemma~\ref{lemma:loccomp} and Theorem~\ref{thm:Gdelta} allow us to
retrieve Proposition~9.1 of \cite{DGJL-isdt19}: Every LCS-complete
space is compactly Choquet-complete.

\section{Lexicographic Sums, Coproducts, Lifts and Colifts}
\label{sec:sums}

We will focus on the following pretty general, although non-standard,
notion of sum.
\begin{definition}[Lexicographic sum]
  \label{defn:lex:sum}
  Let ${(X_i)}_{i \in I, \sqsubseteq}$ be a family of topological
  spaces, indexed by a poset $(I, \sqsubseteq)$.  Let us write
  $\sqsubset$ for the strict part of $\sqsubseteq$.  The
  \emph{lexicographic sum} $\sum_{i \in I} X_i$ is the collection of
  pairs $(i, x)$ with $i \in I$ and $x \in X_i$.  A subbase of the
  topology is given by the sets
  $\langle i, U \rangle \eqdef \{(j, x) \in \sum_{j \in I} X_j \mid i
  \sqsubset j \text{ or }(i=j \text{ and } x \in U)\}$, where
  $i \in I$ and $U$ is open in $X_i$.

  When $I = \{1, 2\}$, with $1 \sqsubset 2$, we write $X_1 + X_2$ for
  the lexicographic sum.
\end{definition}

The name comes from the notion of lexicographic sum of posets
\cite{Schröder2016}, or more generally of preordered sets: given a
family of sets $X_i$ indexed by a poset $(I, \sqsubseteq)$, where each
$X_i$ comes with a preordering $\leq_i$, the lexicographic sum is the
disjoint union of the sets $X_i$, with preordering $\leq$ given by
$(i, x) \leq (j, y)$ if and only if $i=j$ and $x \leq_i y$, or
$i \sqsubset j$.
\begin{lemma}
  \label{lemma:lex:sum:spec}
  The specialization preordering of the lexicographic sum $\sum_{i \in
    I} X_i$ is the lexicographic sum of the specialization
  preorderings $\leq_i$ of each $X_i$.
\end{lemma}
\begin{proof}
  Let $\preceq$ be the specialization preordering on
  $X \eqdef \sum_{i \in I} X_i$, and $\leq$ be the lexicographic sum
  of the preorderings $\leq_i$.  It is easy to see that every subbasic
  open set $\langle i, U \rangle$ is upper with respect to $\leq$.
  Therefore $\leq$ is included in $\preceq$.  Conversely, let us
  assume that $(i, x) \preceq (j, y)$.  From
  $(i, x) \in \langle i, X_i \rangle$, we obtain that
  $(j, y) \in \langle i, X_i \rangle$, and therefore
  $i \sqsubseteq j$.  If $i \sqsubset j$, then $(i, x) \leq (j, y)$.
  Otherwise, $i=j$, and for every open neighborhood $U$ of $x$ in
  $X_i$, $\langle i, U \rangle$ is an open neighborhood of $(i, x)$ in
  $X$, so $(j, y) \in \langle i, U \rangle$, and therefore $y \in U$.
  Since $U$ is arbitrary, $x \leq_i y$, and therefore
  $(i, x) \leq (j, y)$.
\end{proof}

In the sequel we will always assume that the sets $X_i$ are pairwise
disjoint, and we will equate $\sum_{i \in I} X_i$ with the (disjoint)
union of the sets $X_i$.  Then $\langle i, U\rangle$ is the collection
of points of $U \cup \bigcup_{j \in I, i \sqsubset j} X_j$.
\begin{lemma}
  \label{lemma:lex:sum:base}
  Let $X \eqdef \sum_{i \in I} X_i$ be a lexicographic sum of
  topological spaces $X_i$, where $(I, \sqsubseteq)$ is a poset.
  \begin{enumerate}
  \item The sets $\langle i, U \rangle$ with $i \in I$ and
    $U \in \Open (X_i)$ form a base of the topology on $X$.
  \item For every $i \in I$, every open subset of $X$ that intersects
    $X_i$ contains every $X_j$ with $i \sqsubset j$.
  \end{enumerate}
\end{lemma}
\begin{proof}
  1.  Let $x \in X$ and let $V$ be an open neighborhood of $x$ $X$.
  Let $i \in I$ be the unique index such that $x \in X_i$.  $V$
  contains a finite intersection
  $\langle j_1, U_1 \rangle \cap \cdots \cap \langle j_n, U_n \rangle$
  that contains $x$.  For each $k \in \{1, \cdots, n\}$, either
  $j_k \sqsubset i$, and then
  $x \in X_i \subseteq \langle i, X_i \rangle \subseteq \langle j_k,
  U_k \rangle$, or $j_k = i$; no other case is possible, since
  $x \in X_i$.  Replacing $\langle j_k, U_k \rangle$ by
  $\langle i, X_i \rangle$ in the first case, we can therefore assume
  that $j_1=\cdots=j_k=i$.  Then
  $\langle j_1, U_1 \rangle \cap \cdots \cap \langle j_n, U_n \rangle
  = \langle i, U_1 \cap \cdots \cap U_n \rangle$ contains $x$ and is
  included in $V$.

  2.  Let $W$ be an open subset of $X$ that intersects $X_i$, say at
  $x$.  By (our proof of) item~1, there is a basic open set
  $\langle i, U \rangle$ that contains $x$ and is included in $W$.  We
  conclude since $\langle i, U \rangle$ contains every $X_j$ with
  $i \sqsubset j$.
\end{proof}

$(I, \sqsubseteq)$ has the \emph{ascending chain condition} if and
only if there is no infinite strictly ascending chain $i_1 \sqsubset
i_2 \sqsubset \cdots \sqsubset i_n \sqsubset \cdots$.
\begin{theorem}
  \label{thm:lex:sum}
  Let ${(X_i)}_{i \in I, \sqsubseteq}$ be a family of topological
  spaces, indexed by a poset $(I, \sqsubseteq)$ with the ascending
  chain condition.  If every $X_i$ is (plainly, resp.\ compactly,
  resp.\ convergence) Choquet-complete, then so is
  $\sum_{i \in I} X_i$.  Similarly for Markov and stationary variants.
\end{theorem}
\begin{proof}
  For every $x \in X \eqdef \sum_{i \in I} X_i$, we will write $|x|$
  for the unique index $i \in I$ such that $x \in X_i$.  We will use
  the following remark: $(*)$ if $x \in \langle j, U \rangle$ then
  $j \sqsubseteq |x|$.

  Let $\sigma_i$ be a winning strategy for $\alpha$ on $X_i$ for each
  $i \in I$.  
  We build a strategy $\sigma$ for $\alpha$ on $X \eqdef
  \sum_{i \in I} X_i$ as follows:
  \begin{itemize}
  \item given a $\beta$-history $x_0, V_0, U_0, \cdots, x_n, V_n$ on
    $X$, let $i \eqdef |x_n|$, and let $m \in \{0, \cdots, n\}$ be the
    least number such that $|x_m| = |x_{m+1}| = \cdots = |x_n|$
    ($=i$);
  \item then we let $\sigma (x_0, V_0, U_0, \cdots, x_n, V_n)$ be
    $\langle i, U^*_n \rangle$, where
    $U^*_n \eqdef \sigma_i (x_m, V_m \cap X_i, U_m \cap X_i, \cdots,
    x_n, \allowbreak V_n \cap X_i)$.
  \end{itemize}
  Let $\tau$ be any strategy for $\beta$ on $X$, and let us write the
  $\sigma$/$\tau$ play as
  $x_0, V_0, U_0, \cdots, x_n, V_n, U_n, \cdots$.  Let
  $i_n \eqdef |x_n|$ for every $n \in \nat$.  We reuse the notation
  $U^*_n$ above, so that $U_n = \langle i_n, U^*_n \rangle$ for every
  $n \in \nat$, and hence $U^*_n = U_n \cap X_{i_n}$.  For every
  $n \in \nat$, $x_n$ is in $U^*_n$ by definition of $\sigma$, and
  then $x_n \in U_n = \langle i_n, U^*_n \rangle$.  At the next round,
  $x_{n+1}$ is in $U_n$, so $i_n \sqsubseteq i_{n+1}$ by $(*)$, and
  this holds for every $n \in \nat$.
  
  Since $(I, \sqsubseteq)$ has the ascending chain condition, only
  finitely many of the inequalities $i_n \sqsubseteq i_{n+1}$ are
  strict.  Hence there is an $m \in \nat$ such that every $i_n$ with
  $n \geq m$ is the same index $i \in I$.  We note that
  $x_m, V_m \cap X_i, U^*_m, \cdots, x_{n+m}, V_{n+m}, U^*_{n+m},
  \cdots$ is a $\sigma$-history.
  
  Since $\sigma_i$ is winning,
  $\bigcap_{n \in \nat} U^*_{n+m} \neq \emptyset$, equivalently
  $\bigcap_{n \in \nat} U_{n+m} \cap X_i \neq \emptyset$.  But
  $\bigcap_{n \in \nat} U_{n+m} = \bigcap_{n \in \nat} U_n$ since
  $U_0 \supseteq U_1 \supseteq \cdots \supseteq U_m$, so the latter is
  non-empty (and intersects $X_i$).  This shows that $\sigma$ is
  winning.

  If $\sigma_i$ is compactly winning, then the sets $U^*_{n+m}$, hence
  also the sets $U_{n+m} \cap X_i$, form a base of open neighborhoods
  of some compact saturated subset $Q$ of $X_i$.  Since compactness is
  an absolute property, $Q$ is compact in $X$, and we let $Q_\infty$
  be the upward closure of $Q$ in $X$.  Since $Q \subseteq U_{n+m}$,
  $Q_\infty$ is included in $U_{n+m}$, too, for every $n \in \nat$.
  Therefore $Q_\infty$ is included in $U_n$ for every $n \in \nat$.
  In order to show that the sets $U_n$ form a base of open
  neighborhoods of $Q_\infty$, let $W$ be any open neighborhood of
  $Q_\infty$ in $X$.  Then $W \cap X_i$ is an open neighborhood of $Q$
  in $X_i$, so $W \cap X_i$ contains $U^*_{n+m}$ for some
  $n \in \nat$.  $W$ contains $Q$, which is a non-empty subset of
  $X_i$, so $W$ intersects $X_i$.  By Lemma~\ref{lemma:lex:sum:base},
  item~2, $W$ contains every $X_j$ with $i \sqsubset j$.  Then
  $U_{n+m} = \langle i, U^*_{n+m} \rangle = U^*_{n+m} \cup \bigcup_{j
    \in I, i \sqsubset j} X_j \subseteq (W \cap X_i) \cup W = W$.
  Therefore the sets $U_n$ form a base of open neighborhoods of
  $Q_\infty$, and hence $\sigma$ is compactly winning.

  If $\sigma_i$ is convergent winning, then in addition $Q$ is the
  upward closure of some point $x$ of $X_i$, and $Q_\infty$ is its
  upward closure in $X$.  Therefore $\sigma$ is convergent winning.

  If each $\sigma_i$ is Markov, then $\sigma$ as defined above is not
  Markov in general.  However, a modified version will be: we now
  define $\sigma$ as the Markov strategy such that
  $\sigma_{(n)} (x_n, V_n) \eqdef \langle i, U^*_n \rangle$ where
  $U^*_n \eqdef \sigma_{i\,(n)} (x_n, V_n \cap X_i)$ and
  $i \eqdef |x_n|$.  As above, $i_n \sqsubseteq i_{n+1}$ for every $n
  \in \nat$ and the rest of the argument is similar.

  If each $\sigma_i$ is stationary, then the modified version of
  $\sigma$ we have just defined is stationary.
\end{proof}

The coproduct, or topological sum, $\coprod_{i \in I} X_i$ of a family
${(X_i)}_{i \in I}$ of topological spaces consists of pairs $(i, x)$
where $i \in I$ and $x \in X_i$, and with a base of open sets of the
form $\{i\} \times U$ where $i \in I$ and $U \in \Open (X_i)$.  This
is just the special case of the lexicographic sum $\sum_{i \in I} X_i$
where $I$ is given the equality relation $=$ as ordering, namely when
all indices are considered incomparable.
\begin{corollary}
  \label{corl:coprod}
  Let ${(X_i)}_{i \in I}$ be a family of topological spaces.  If every
  $X_i$ is (plainly, resp.\ compactly, resp.\ convergence)
  Choquet-complete, then so is $\coprod_{i \in I} X_i$.  Similarly for
  Markov and stationary variants.
\end{corollary}

\begin{remark}
  \label{rem:coprod}
  $\coprod_{i \in I} X_i$ is compactly (resp.\ convergence)
  Choquet-complete if and only if every $X_i$ is.  One direction is
  Corollary~\ref{corl:coprod}.  The converse follows from
  Theorem~\ref{thm:closed}, since every $X_i$ is closed in
  $\coprod_{i \in I} X_i$.
\end{remark}

The \emph{lift} $X_\bot$ of a space $X$ consists in adding a fresh
element $\bot$, and declaring open in $X_\bot$ all the open subsets of
$X$ plus the whole of $X_\bot$.  Its specialization ordering puts $x$
below $y$ if and only if $x=\bot$ or $x \leq y$ in $X$.  It is easy to
see that $X_\bot$ is the binary lexicographic sum $\{\bot\} + X$, and
that $\{\bot\}$ is (stationary) convergence Choquet-complete, whence
the following.
\begin{corollary}
  \label{corl:lift}
  For every topological space $X$, $X_\bot$ is (plainly, resp.\
  compactly, resp.\ convergence) Choquet-complete if and only if $X$
  is.
\end{corollary}
\begin{proof}
  If $X$ is (plainly, resp.\ compactly, resp.\ convergence)
  Choquet-complete, then so is $X_\bot$ by Theorem~\ref{thm:lex:sum}.
  The converse direction follows from Theorem~\ref{thm:Gdelta}, since
  $X$ is open hence $G_\delta$ in $X_\bot$.
\end{proof}

Dually, let the \emph{colift} $X^\top$ of $X$ be obtained by adding a
fresh element $\top$, and declaring the open subsets of $X^\top$ to be
the sets of the form $U \cup \{\top\}$ where $U$ is open in $X$, plus
the empty set.  Its specialization ordering puts $x$ below $y$ if and
only if $y=\top$ or $x \leq y$ in $X$.  $X^\top$ is the binary
lexicographic sum $X + \{\top\}$, whence the following.
\begin{corollary}
  \label{corl:colift}
  For every topological space $X$, if $X$ is Choquet-complete then
  $X^\top$ is Choquet-complete.  $X$ is (compactly, resp.\
  convergence) Choquet-complete if and only if $X^\top$ is.
\end{corollary}
\begin{proof}
  If $X$ is (plainly, resp.\ compactly, resp.\ convergence)
  Choquet-complete, then so is $X^\top$ by Theorem~\ref{thm:lex:sum}.
  The converse direction follows from Theorem~\ref{thm:closed}, since
  $X$ is closed in $X^\top$.
\end{proof}

\begin{remark}
  \label{rem:colift:no}
  It is not true that the Choquet-completeness of $X^\top$ implies
  that of $X$.  The reason is that every colift $X^\top$ is
  Choquet-complete, for any topological space $X$; then, take any
  non-Choquet-complete space for $X$, such as $\rat$ (see
  Example~\ref{exa:closed}).  In order to see that $X^\top$, and in
  fact every topological space with a largest element $\top$, is
  (stationary) Choquet-complete, we define a stationary strategy by
  $\sigma (x_n, V_n)$ as $V_n$: in a $\sigma$-play, every $V_n$
  contains $\top$, so $\bigcap_{n \in \nat} V_n$ is non-empty.
\end{remark}

\section{Products}
\label{sec:products}

Given a family ${(X_i)}_{i \in I}$ of topological spaces, the product
topology on $X \eqdef \prod_{i \in I} X_i$ has a base that consists of
\emph{open rectangles}, namely sets $R$ of the form
$\prod_{i\in I}V_i$, where each $V_i$ is open in $X_i$ and $V_i=X_i$
for all but finitely many $i$.  Its (finite) \emph{support} is
$\supp(R) \eqdef \{i\in I\mid V_i\neq X_i\}$.  We also say that $R$ is
\emph{supported on} a set $J$ of indices if and only if
$\supp (R) \subseteq J$.
% The notions generalize to \emph{rectangles},
% which are products $\prod_{i \in I} A_i$ of subsets $A_i$ of $X_i$.

In the following, for every open subset $U$ of $X$, we will write
$U (i)$ for its projection onto coordinate $i \in I$.  Then $U (i)$ is
open in $X_i$, and $U \subseteq \prod_{i \in I} U (i)$, with equality
if $U$ is an open rectangle.  We will also write $x (i)$ for the $i$th
component of a point $x \in X$.
  
Our study of products of compactly Choquet-complete spaces will rely
on the following lemma, which extends the following well-known lemma,
sometimes called Wallace's theorem \cite[Chapter~5,
Theorem~12]{Kelley:topology} or the tube lemma: given two compact
subsets $Q_1$ and $Q_2$ of two topological spaces, every open
neighborhood of $Q_1 \times Q_2$ contains an open neighborhood of the
form $U_1 \times U_2$, where $U_1$ is an open neighborhood of $Q_1$
and $U_2$ is an open neighborhood of $Q_2$.
\begin{lemma}
  \label{lem:prod-compact-neighborhood}
  Let $(X_i)_{i\in I}$ be a family of topological spaces, and let
  $Q_i$ be a compact subset of $X_i$, one for each $i\in I$.  For
  every open neighborhood $W$ of $\prod_{i\in I}Q_i$ in
  $\prod_{i\in I}X_i$, there is a family ${(U_i)}_{i\in I}$ of open
  subsets of $X_i$, one for each $i\in I$, such that
  $Q_i\subseteq U_i$ for every $i\in I$, $U_i=X_i$ for all $i$ except
  for finitely many, and $\prod_{i\in I}U_i\subseteq W$.
\end{lemma}
\begin{proof}
  If $Q_{i_0}=\emptyset$ for some $i_0\in I$, then
  $\prod_{i\in I}Q_i=\emptyset$ and the conclusion is immediate: take
  $U_{i_0}=\emptyset$ and $U_i=X_i$ for $i\neq i_0$, so that
  $\prod_{i\in I}U_i=\emptyset\subseteq W$.  Henceforth we will assume
  that every $Q_i$ is nonempty.

  If $I$ is finite, then the result follows from Wallace's theorem by
  an easy induction on the cardinality of $I$.  The base case, when
  $I$ is empty, is trivial, as every product indexed by $I$ is the set
  that just contains one element, the empty tuple.

  Let $Q \eqdef \prod_{i\in I}Q_i$, which is compact by Tychonoff's
  theorem.  Since $W$ is open and contains $Q$, for each $x\in Q$
  there exists an open rectangle $R_x$ such that
  $x\in R_x\subseteq W$.  The family $(R_x)_{x\in Q}$ is an open cover
  of $Q$, hence there are finitely many rectangles
  $R_1,\cdots,R_m\subseteq W$ with $Q\subseteq R_1\cup\cdots\cup R_m$.
  Let:
  \[
    J\eqdef \supp(R_1)\cup\cdots\cup\supp(R_m),
  \]
  so that $J$ is finite and each $R_k$ is supported on $J$.

  Let $\pi \colon \prod_{i\in I}X_i\to\prod_{j\in J}X_j$ be the
  canonical projection.  Using that every $Q_i$ is nonempty, we check
  that:
  \[
    \pi [Q] =\prod_{j\in J}Q_j,
  \]
  where we write $\pi [Q]$ for the image of $Q$ under $\pi$.
  Moreover, for each $k$, the set $\pi [R_k]$ is an open rectangle in
  $\prod_{j\in J} X_j$, hence
  $\pi [R_1\cup\cdots\cup R_m] = \pi [R_1] \cup \cdots \cup \pi [R_m]$
  is open and contains $\prod_{j\in J}Q_j$.  We have seen that the
  Lemma holds for a finite index set, as a consequence of Wallace's
  theorem.  We can therefore apply it to the finitely family
  ${(X_j)}_{j\in J}$, the compact sets ${(Q_j)}_{j\in J}$, and the
  open neighborhood $\pi [R_1\cup\cdots\cup R_m]$, and we obtain open
  subsets $U_j$ of $X_j$  for every $j\in J$ such that:
  \[
    Q_j\subseteq U_j\quad(j\in J),\qquad \prod_{j\in J}U_j\subseteq
    \pi [R_1\cup\cdots\cup R_m].
  \]
  Let us define $U_i\eqdef X_i$ for every $i\in I\diff J$. Then
  $U_i=X_i$ for all but finitely many $i$, and clearly
  $Q_i\subseteq U_i$ for every $i\in I$.

  Finally,
  \[
    \prod_{i\in I}U_i = \pi^{-1} \Bigl(\prod_{j\in J}U_j\Bigr)
    \subseteq \pi^{-1}\bigl(\pi [R_1\cup\cdots\cup R_m]\bigr).
  \]
  For each $k \in \{1, \cdots, m\}$, since $R_k$ is supported on $J$,
  we have $\pi^{-1}(\pi [R_k])=R_k$; hence
  $\pi^{-1}(\pi [R_1\cup\cdots\cup R_m°)=R_1\cup \cdots \cup R_m
  \subseteq W$.  Therefore $\prod_{i\in I}U_i\subseteq W$, as
  required.
\end{proof}

We start with finite products, since we will have a slightly more
general statement in this case, and the argument is simpler.

\begin{theorem}
  \label{thm:prod:fin}
  The class of compactly Choquet-complete spaces is closed under
  finite products.  Similarly for Markov or stationary compactly
  Choquet-complete spaces, and with ``convergence'' or ``plainly'' in
  lieu of ``compactly''.
\end{theorem}
\begin{proof}
  Let $(X_i)_{i\in I}$ be a finite family of compactly
  Choquet-complete spaces, and $X\eqdef\prod_{i\in I} X_i$.  Let
  $\sigma_i$ be a compactly winning strategy for $\alpha$ on $X_i$,
  one for each $i \in I$.  We will define a strategy $\sigma$ on $X$
  by simply playing with each $\sigma_i$ on $X_i$ in parallel.

  % In order to simplify the proof somewhat, for every pair $x \in X$
  % and every open neighborhood $V$ of $x$ in $X$, we choose an open
  % rectangle $\Rect (x, V)$ containing $x$ and included in $V$.  This
  % is possible since open rectangles form a base of the topology on
  % $X$.

  We $\sigma$ as follows.  For every $\alpha$-history
  $x_0, V_0, U_{0},x_1, V_1, U_{1}, \cdots, \allowbreak U_{n-1},
  x_{n}, V_{n}$, % we let $R_k \eqdef \Rect (x_k, V_k)$ for every
  % $k \in \{0, 1, \cdots, n\}$.  Let
  we let $U_n \eqdef \sigma (x_0, V_0, U_{0},x_1, V_1, \allowbreak U_{1},
  \cdots, \allowbreak U_{n-1}, x_{n}, V_{n})$ be the open rectangle
  such that, for each $i\in I$,
  \[
    U_n (i) \eqdef \sigma_i (x_0(i),V_0(i),U_0(i), \cdots,
    x_{n-1}(i),V_{n-1}(i),U_{n-1}(i),x_n(i),V_n(i)).
  \]
  We note that the argument of $\sigma_i$ is always an
  $\alpha$-history on $X_i$.  Then $x_n \in U_n \subseteq V_n$, so
  $\sigma$ is a well-defined strategy for $\alpha$ on $X$.

  For every strategy $\tau$ for $\beta$ on $X$, let
  $x_0, V_0, U_{0},x_1, V_1, \allowbreak U_{1}, \cdots, \allowbreak
  x_{n}, V_{n}, U_n, \cdots$ be the $\sigma$/$\tau$ game on $X$.
  For every $i \in I$,
  \[
    x_0 (i), V_0 (i), U_0 (i), \cdots, x_n (i), V_n (i), U_n (i), \cdots
  \]
  is a $\sigma$-play on $X_i$.

  % ; we
  % define matching strategies $\tau_i$ for $\beta$ on $X_i$, one for
  % each $i \in I$, by defining
  % $(x'_{i,n}, V'_{i,n}) \eqdef \tau_i (x'_{i,0}, V'_{i,0}, U'_{i,0},
  % \cdots, x'_{i, n-1}, V'_{i,n-1}, U'_{i,n-1})$ by:
  % \begin{align*}
  %   x'_{i,n} & \eqdef x_n (i)
  %   & V'_{i,n} & \eqdef V_n (i)
  % \end{align*}
  % under the condition that $V_n (i) \subseteq U'_{i, n-1}$ when
  % $n \geq 1$, otherwise $(x'_{i,n}, V'_{i,n})$ is arbitrary so that
  % $x'_{i,n} \in V'_{i,n}$ and $V'_{i,n} \subseteq U'_{i,n-1}$ when
  % $n \geq 1$.  As usual, $\tau_i$ depends on $\tau$ indirectly,
  % through $x_n$ and $V_n$, defined in the $\sigma$/$\tau$ play.
  
  % For each $i \in I$, let
  % $x'_{i,0}, V'_{i,0}, U'_{i,0}, \cdots, x'_{i, n}, V'_{i,n},
  % U'_{i,n}$ be the $\sigma_i$/$\tau_i$ play on $X_i$.  It is easy to
  % see that:
  % \begin{align*}
  %   x'_{i,n} & = x_n (i)
  %   & V'_{i,n} & = V_n (i)
  %   & U'_{i,n} & = U_n (i)
  % \end{align*}
  % for all $i \in I$ and $k \in \nat$.  This is by course-of-values
  % induction on $n$.  The first two equalities are by definition of
  % $\tau_i$, provided that $V_n (i) \subseteq U'_{i, n-1}$ when
  % $n \geq 1$.  By induction hypothesis, this is equivalent to
  % $V_n (i) \subseteq U_{n-1} (i)$, which follows from
  % $V_n \subseteq U_n$, by definition of the $\sigma$/$\tau$ play.
  % Then, by definition of the $\sigma_i$/$\tau_i$ play,
  % $U'_{i,n} = \sigma_i (x'_{i,0}, V'_{i,0}, U'_{i,0}, \cdots, x'_{i,
  %   n}, V'_{i,n})$, which is equal to
  % $\sigma_i (x_0 (i), V_0 (i), U_0 (i), \cdots, x_n (i), V_n (i))$ by
  % induction hypothesis, hence to $U_n (i)$ by definition of $\sigma$.

  For every $i \in I$, since $\sigma_i$ is compactly winning on $X_i$,
  the family ${(U_n (i))}_{n \in \nat}$ forms a base of open
  neighborhoods of some non-empty compact saturated subset $Q_i$ of
  $X_i$.  We let:
  \begin{align*}
    Q & \eqdef \prod_{i \in I} Q_i,
  \end{align*}
  which is non-empty, compact and saturated in $X$.  It remains to show
  that ${(U_n)}_{n \in \nat}$ is a base of open neighborhoods of $Q$
  in $X$.  Let $W$ be an open neighborhood of $Q$.  By
  Lemma~\ref{lem:prod-compact-neighborhood}, there is an open
  rectangle $U = \prod_{i\in I} U(i)$ such that:
  \begin{align*}
    Q_i & \subseteq U(i) \text{ for every }i\in I,
    & \text{and} && \prod_{i\in I}U(i) & \subseteq W.
  \end{align*}
  For every $i \in I$, ${(U_n (i))}_{n \in \nat}$ is a base of open
  neighborhoods of $Q_i$, so there is an $n_i \in \nat$ such that
  $U_{n_i} (i) \subseteq U (i)$.  Profiting from the fact that $I$ is
  finite, we let $n \in \nat$ be larger than or equal to every $n_i$.
  Then $U_n (i) \subseteq U (i)$ for every $i \in I$, and therefore
  $U_n \subseteq \prod_{i \in I} U_n (i) \subseteq \prod_{i \in I} U
  (i) = U$.  This shows that $\sigma$ is compactly winning.

  If each $\sigma_i$ is Markov, then the definition of $\sigma$
  simplifies to: $U_n (i) \eqdef \sigma_{i\, (n)} (x_n (i), V_n (i))$,
  showing that $U_n$ only depends on $x_n$, $V_n$, and possibly $n$;
  so $\sigma$ is Markov.  Similarly, if every $\sigma_i$ is
  stationary, then $\sigma$ is stationary.

  If each $\sigma_i$ is convergent winning, then we can write each
  $Q_i$ as $\ua x_i$ for some point $x_i$ of $X_i$, and then $Q =
  \prod_{i \in I} \ua x_i = \ua x$ where $x \eqdef {(x_i)}_{i \in
    I}$.  Therefore $\sigma$ is convergent winning.

  If each $\sigma_i$ is plainly winning in the ordinary sense of
  Choquet-completeness, then we only know that
  $\bigcap_{n \in \nat} U'_{i, n}$ is non-empty for every
  $n \in \nat$.  In this case,
  $\bigcap_{n \in \nat} U_n = \bigcap_{n \in \nat} \prod_{i \in I} U_n
  (i) = \bigcap_{n \in \nat} \prod_{i \in I} U_n (i) = \prod_{i \in I}
  \bigcap_{n \in \nat} U_n (i)$ is non-empty; so $\sigma$ is plainly
  winning.
\end{proof}

We turn to countable products.  We cannot take infinite products of
open sets and hope that the result will be open, so we will make sure
that we only simulate the game on $X_i$ for finitely many indices $i$
at any given round.  In order to make sure that every game on every
$X_i$ is eventually simulated, we start the simulation on $X_i$ in a
delayed way, at round $i$.

\begin{theorem}
  \label{countableproduct}
    The class of compactly Choquet-complete spaces is closed under
    countable products.  Similarly for convergence Choquet-complete
    spaces, or with Markov conditions.
\end{theorem}
\begin{proof}
  Let $(X_i)_{i\in I}$ be countably many compactly Choquet-complete
  spaces.  We have dealt with the case where $I$ is finite in
  Theorem~\ref{thm:prod:fin}, hence we will assume that $I$ is
  infinite.  Up to reindexing, we will assume that $I = \nat$.  For
  every $i\in\nat$, let $\sigma_i$ be a compactly winning strategy for
  $\alpha$ on $X_i$.

  We define a strategy $\sigma$ on $X \eqdef \prod_{i \in I} X_i$ as
  follows.  % The memory $J_0, \cdots, J_{n-1}$ will consists in finite
  % subsets $J_i$ of $\nat$; the idea is that we start simulating the
  % game on $X_i$ at round $m$ if $i \in J_m \diff J_{m-1}$ (with the
  % convention that $J_{-1} \eqdef \emptyset$).  We will maintain the
  % invariant that the memory is \emph{consistent}, namely that
  % $J_0 \subseteq J_1 \subseteq \cdots \subseteq J_{n-1}$.
  Formally, we define
  $U_n \eqdef \sigma (x_0, V_0, U_0, \cdots, \allowbreak U_{n-1}, x_n,
  V_n)$ %$; J_0, \cdots, J_{n-1})$
  as the open rectangle $\prod_{i \in I}  U_n (i)$ where:
  \begin{itemize}
  \item if $i \leq n$, % $i \in J_n$
    then % let $s_i \eqdef i$ ($s$ for ``start''), % be the
    % smallest index $k \in \{0, 1, \cdots, n\}$ such that
    % $i \in J_k$, and then we let
    $U_n (i) \eqdef \sigma_i (x_i (i),V_i (i), U_i (i), x_{i+1} (i),
    V_{i+1} (i), U_{i+1} (i), \cdots, x_{n-1}(i), V_{n-1}(i), \allowbreak
    U_{n-1}(i), x_n(i), \allowbreak V_n(i))$ (note how we use
    $\sigma_i$ on a truncated history, starting at round $i$),
  \item if $i > n$, then $U_n (i) \eqdef X_i$.
  \end{itemize}
  For every strategy $\tau$ for $\beta$ on $X$, let
  $x_0, V_0, U_{0},x_1, V_1, \allowbreak U_{1}, \cdots, \allowbreak
  x_{n}, V_{n}, U_n, \cdots$ be the $\sigma$/$\tau$ play on $X$.
  For each $i \in I$, the sequence:
  \[
    x_i (i), V_i (i), U_i (i), \cdots, x_{n+i} (i), V_{n+i} (i),
    U_{n+i} (i), \cdots
  \]
  is a $\sigma_i$-play.
  Since $\sigma_i$ is compactly winning on $X_i$, the sets
  ${(U_{n+i} (i))}_{n \in \nat}$ form a base of open neighborhoods of
  some non-empty compact saturated subset $Q_i$ of $X_i$.  We let:
  \begin{align*}
    Q & \eqdef \prod_{i \in I} Q_i,
  \end{align*}
  which is non-empty, compact and saturated in $X$.  In order to see
  that ${(U_n)}_{n \in \nat}$ is a base of open neighborhoods of $Q$
  in $X$, let $W$ be an open neighborhood of $Q$.  By
  Lemma~\ref{lem:prod-compact-neighborhood}, there is an open
  rectangle $U=\prod_{i\in I} U(i)$, where $U (i) = X_i$ for every
  $i \in I$ except for finitely many, such that:
  \begin{align*}
    Q_i & \subseteq U(i) \text{ for every }i\in I,
    & \text{and} && \prod_{i\in I}U(i) & \subseteq W.
  \end{align*}
  Let $J \eqdef \supp (U)$.  For every $i \in J$,
  ${(U_{n+i} (i))}_{n \in \nat}$ is a reindexing of
  ${(U_n (i))}_{n \in \nat}$, and is therefore a base of open
  neighborhoods of $Q_i$.  Hence there is an $n_i \in \nat$ such that
  $U_{n_i+i} (i) \subseteq U (i)$.  Using the fact that $J$ is finite,
  we find an $n \in \nat$ larger than or equal to every $n_i$.  Then
  $U_{n+i} (i) \subseteq U (i)$ for every $i \in J$.  The same
  inclusion holds for every $i \in I \diff J$, since in that case
  $U (i) = X_i$.  Therefore, $U_{n+i} (i) \subseteq U (i)$ for every
  $i \in I$.  We now have
  $U_n \subseteq \prod_{i \in I} U_{n+i} (i) \subseteq \prod_{i \in I}
  U (i) = U$.  This shows that $\sigma$ is compactly winning.

  If each $\sigma_i$ is Markov, then the definition of $\sigma$
  simplifies to: if $i \leq n$ then
  $U_n (i) \eqdef \sigma_{i\, (n)} (x_n (i), \allowbreak V_n (i))$,
  otherwise $U_n (i) \eqdef X_i$, showing that $U_n$ only depends on
  $x_n$, $V_n$ and $n$.  Therefore $\sigma$ is Markov.

  If each $\sigma_i$ is convergent winning, then then we can write
  each $Q_i$ as $\ua x_i$ for some point $x_i$ of $X_i$, and then
  $Q = \prod_{i \in I} \ua x_i = \ua x$ where
  $x \eqdef {(x_i)}_{i \in I}$.  Therefore $\sigma$ is convergent
  winning.
\end{proof}

Our reason for dealing with countable products only is that neither
compact nor convergence Choquet-completeness is preserved by
uncountable products in general, as the following example shows.
\begin{example}
  \label{exa:RI}
  Let $X \eqdef \real^I$ where $\real$ is the space of real numbers with its
  usual metric topology and $I$ is uncountable, then $X$ is not
  compactly Choquet-complete, although $\real$ is Polish, hence
  (stationary, convergence) Choquet-complete.
\end{example}
\begin{proof}
  Let $X_i \eqdef \real$ for every $i \in I$.  Let us assume that
  $\alpha$ has a compactly winning strategy $\sigma$ on
  $\prod_{i\in I}X_i=\real^I$.  We define a strategy $\tau$ for
  $\beta$ as follows:

  Initially, $\beta$ produces $x_0,V_0$ where $x_0$ is an arbitrary
  point of $\prod_{i\in I}X_i$, and $V_0$ is the open rectangle
  $\prod_{i\in I}X_i$. Given a history
  $x_0,V_0,U_0,x_1,V_1,U_1,...,x_{n-1},V_{n-1},U_{n-1}$ where
  $n \geq 1$, $\beta$ produces $x_n \eqdef x_{n-1}$ and an open
  rectangle $V_n\subseteq U_{n-1}$ containing $x_n$.  Since $\sigma$
  is a compactly winning strategy,
  $Q_{\infty} \eqdef \bigcap_{n\in \nat}U_n$ is compact and non-empty.
  For every $n \in \nat$, let $J_n$ be the support of the open
  rectangle $V_n$.  Since $V_{n+1} \subseteq U_n\subseteq V_n$,
  $J_n\subseteq J_{n+1}$ for every $n\in \nat$. Let
  $J \eqdef \bigcup_{n\in \nat} J_n $.  Every $J_n$ is finite, so $J$
  is countable and therefore $I\diff J$ is uncountable.
  Now $Q_\infty$ is equal to $\bigcap_{n \in \nat} V_n$.  Then:
  \[
    Q_\infty
    = \bigcap_{n \in \nat} V_n \\
    = \bigcap_{n \in \nat} \prod_{i \in I} V_n (i) \\
    = \prod_{i \in I} \bigcap_{n \in \nat} V_n (i)
  \]
  is a product of subsets $Q_i \eqdef \bigcap_{n \in \nat} V_n (i)$,
  and $Q_i = X_i$ for every $i \in I \diff J$.  Since the $i$th
  projection is continuous, and since $Q_i$ is the image of $Q_\infty$
  under the $i$th projection, $Q_i$ is compact.  Picking any
  $i \in I \diff J$, however, we have $Q_i = X_i = \real$, which is
  not compact.
\end{proof}

\begin{example}
  \label{exa:RI:Chc}
  The space $\real^I$ of Example~\ref{exa:RI} is (stationary)
  Choquet-complete for every set $I$, and Hausdorff.  When $I$ is
  uncountable, this shows that there are Hausdorff, Choquet-complete
  spaces that are not compactly Choquet-complete.
\end{example}
\begin{proof}
  We define a stationary strategy $\sigma$ for $\alpha$ on $\real^I$
  by letting $U_n \eqdef \sigma (x_n, V_n)$ be defined as follows.  We
  pick an open rectangle $R_n$ such that $x_n \in R_n \subseteq V_n$.
  We do this for every pair $(x_n, V_n)$ with $V_n$ an open
  neighborhood of $x_n$, implicitly using the Axiom of Choice.  We
  require that for every $i \in \supp (R_n)$, $R_n (i)$ is an interval
  $]x_n (i) - \epsilon_n, x_n (i) + \epsilon_n[$.  We then define
  $U_n$ as the unique open rectangle such that for every
  $i \in \supp (R_n)$,
  $U_n (i) \eqdef {]x_n (i) - \epsilon_n/2, x_n (i) + \epsilon_n/2[}$;
  for every $i \in I \diff \supp (R_n)$, we let
  $U_n (i) \eqdef \real$.  Given any strategy $\tau$ for $\beta$, we
  look at the $\sigma$/$\tau$ play
  $x_0, V_0, U_0, \cdots, x_n, V_n, U_n, \cdots$; we also consider
  $R_n$ and $\epsilon_n$ as defined above.  It is easy to see that
  $\supp (U_{n+1}) = \supp (R_{n+1}) \supseteq \supp (U_n)$ for every
  $n \in \nat$, and that $\epsilon_{n+1} \leq \epsilon_n/2$ for every
  $n \in \nat$.

  Let $J \eqdef \bigcup_{n \in \nat} \supp (R_n)$.  For every
  $i \in J$, there is a least number $n_i$ such that
  $i \in \supp (R_{n_i})$.  For all $j \geq k \geq n_i$,
  $x_j (i) \in {]x_k (i) - \epsilon_k/2, x_k (i) + \epsilon_k/2[}$, an
  interval whose width is at most $\epsilon_{n_i}/2^{k-n_i}$, which
  tends to $0$ as $k$ tends to infinity; it follows that the sequence
  ${(x_j (i))}_{j \in \nat}$ is Cauchy.  Since $\real$ is complete, it
  converges to a limit, which we call $z_i$.  We note that, for every
  $k \geq n_i$, $x_j (i)$ is in the closed set
  $[x_k (i) - \epsilon_k/2, x_k (i) + \epsilon_k/2]$ for every
  $j \geq k$; hence $z_i$ is in that closed set, too.  In particular,
  $z_i \in [x_k (i) - \epsilon_k/2, x_k (i) + \epsilon_k/2] \subseteq
  {]x_k (i) - \epsilon_k, x_k (i) + \epsilon_k[} \subseteq R_k (i)
  \subseteq V_k (i)$ for every $k \geq n_i$, so that
  $z_i \in \bigcap_{n \in \nat} V_n (i)$.

  For every $i \in I \diff J$, we define $z_i$ as an arbitrary point
  of $\real$.  We still have $z_i \in \bigcap_{n \in \nat} V_n (i)$,
  because $V_n (i) \supseteq R_n (i) = \real$ for every $n \in \nat$,
  since $i$ is in no $\supp (R_n)$.  Let $z \in \real^I$ be defined by
  $z (i) \eqdef z_i$ for every $i \in I$.  We have just shown that $z
  \in \prod_{i \in I} \bigcap_{n \in \nat} V_n (i) = \bigcap_{n \in
    \nat} V_n$.  Therefore $\sigma$ is winning.
\end{proof}

\section{Continuous Open Images}
\label{sec:cont-almost-open}

An \emph{open} map is a function $f \colon X \to Y$ between
topological spaces such that $f [U]$ is open for every open subset $U$
of $X$.  We write $f [U]$ for the image of $U$ under $f$.
% We relax
% the notion slightly.
% \begin{definition}
%   A function $f \colon X\to Y$ between topological spaces is
%   \emph{almost open} if and only if $\ua f [U]$ is open in $Y$ for
%   every open subset $U$ of $X$.
% \end{definition}
% Here $\ua$ is upward closure with respect to the specialization
% preordering of $Y$.

\begin{theorem}
  \label{thm:contaopen}
  The image of a compactly (resp.\ convergence, resp.\ plainly)
  Choquet-complete space under a continuous open map is compactly
  (resp.\ convergence, resp.\ plainly) Choquet-complete.
\end{theorem}
\begin{proof}
  We fix a continuous open surjection $f \colon X \to Y$, with $X$
  compactly Choquet-complete, and we wish to show that $Y$ is
  compactly Choquet-complete; later we will vary the assumptions on
  $X$.  For every open subset $U$ of $X$, the restriction $f_{|U}$ is
  surjective onto $f [U]$, hence there must be a (not necessarily
  continuous) functions $s_U \colon f [U] \to U$ such that
  $f_{|U} \circ s_U = \mathrm{id}_{f [U]}$, by the Axiom of Choice.

  Let $\sigma$ be a compactly winning strategy for $\alpha$ on $X$.
  We define a memoryful strategy $\mu$ for $\alpha$ on $Y$ as follows.
  The memory will be a list $U^*_0, \cdots, U^*_{n-1}$ of open subsets
  of $X$.  We agree that $U^*_{-1}$ stands for the whole of $X$.  We define
  $(U_n, U^*_n) \eqdef \mu (y_0, V_0, U_0, \cdots, U_{n-1}, y_n, V_n;
  U^*_0, \cdots, U^*_{n-1})$ by:
  \begin{itemize}
  \item $U_n \eqdef f [U^*_n]$ where
    $U^*_n \eqdef \sigma (s_{U^*_{-1}} (y_0), f^{-1} (V_0) \cap
    U^*_{-1}, U^*_0, \cdots, s_{U^*_{n-1}} (y_n), f^{-1} (V_n) \cap
    U^*_{n-1})$, provided that $y_i \in f [U^*_{i-1}]$ for every
    $i \in \{0, \cdots, n\}$ (so that $s_{U^*_{i-1}} (y_i)$ makes
    sense), and the argument of $\sigma$ is an $\alpha$-history on
    $X$;
  \item otherwise $U_n$ is an arbitrary open neighborhood of
    $y_n$ included in $V_n$, and $U^*_n$ is an arbitrary open subset
    of $X$.
  \end{itemize}
  Let us check that the first case of the definition of $\mu$ above is
  valid, namely that $y_n \in U_n \subseteq V_n$.  We have
  $s_{U^*_{n-1}} (y_n) \in U^*_n \subseteq f^{-1} (V_n) \cap
  U^*_{n-1}$.  In particular,
  $y_n = f (s_{U^*_{n-1}} (y_n)) \in f [U^*_n] = U_n$, and
  $U^*_n \subseteq f^{-1} (V_n)$, so
  $U_n = f [U^*_n] \subseteq f [f^{-1} (V_n)] = V_n$, where the latter
  equality is because $f$ is surjective.

  In order to show that $\mu$ is compactly winning on $Y$, let $\tau$
  be an arbitrary strategy for $\beta$ on $Y$.  Let
  $y_0, V_0, U_0, \cdots, y_n, V_n, U_n, \cdots$ be the $\mu$/$\tau$
  play on $Y$, with associated auxiliary data
  $U^*_0, \cdots, U^*_n, \cdots$.  We claim that:
  \[
    s_{U^*_{-1}} (y_0), f^{-1} (V_0) \cap U^*_{-1}, U^*_0,
    \cdots, s_{U^*_{n-1}} (y_n), f^{-1} (V_n) \cap U^*_{n-1}, U^*_n, \cdots
  \]
  is a $\sigma$-play.  Explicitly, we show that
  $s_{U^*_{-1}} (y_0), f^{-1} (V_0) \cap U^*_{-1}, U^*_0, \cdots,
  s_{U^*_{n-1}} (y_n), f^{-1} (V_n) \cap U^*_{n-1},$ is an
  $\alpha$-history and that $U^*_n$ is the image of that
  $\alpha$-history under $\sigma$, together with the facts that
  $y_n \in f [U^*_{n-1}]$ and $U_n = f [U^*_n]$, by induction on $n$.

  For every $n \in \nat$, we check that
  $s_{U^*_{n-1}} (y_n) \in f^{-1} (V_n) \cap U^*_{n-1} \subseteq
  U^*_{n-1}$.  The inclusion on the right is clear.  As for the
  statement of membership on the left, $s_{U^*_{n-1}} (y_n)$ is well
  defined if $n=0$ since $U^*_{-1} = X$ hence $f [U^*_{-1}] = Y$, and
  it is well defined if $n \geq 1$ since
  $y_n \in U_{n-1} = f [U^*_{n-1}]$, by induction hypothesis.  Then
  $f (s_{U^*_{n-1}} (y_n)) = y_n$ is in $V_n$ by definition of the
  $\mu$/$\tau$ play, and $s_{U^*_{n-1}} (y_n) \in U^*_{n-1}$, by
  definition of $s_{U^*_{n-1}}$.  Hence
  $s_{U^*_{n-1}} (y_n) \in f^{-1} (V_n) \cap U^*_{n-1}$, as claimed.

  When $n=0$, $s_{U^*_{-1}} (y_0) \in f^{-1} (V_0) \cap U^*_{-1}$, so
  $s_{U^*_{-1}} (y_0), f^{-1} (V_0) \cap U^*_{-1}$ is an
  $\alpha$-history.  When $n \geq 1$,
  $s_{U^*_{n-1}} (y_n) \in f^{-1} (V_n) \cap U^*_{n-1} \subseteq
  U^*_{n-1}$, so, using the induction hypothesis,
  $s_{U^*_{-1}} (y_0), f^{-1} (V_0) \cap U^*_{-1}, U^*_0, \cdots,
  s_{U^*_{n-1}} (y_n), f^{-1} (V_n) \cap U^*_{n-1}$ is an
  $\alpha$-history.  It follows from the definition of $\mu$ that
  $U^*_n$ is the image of that $\alpha$-history under $\sigma$.
  Additionally, $U_n = f [U^*_n]$ and
  $y_n \in U_{n-1} = f [U^*_{n-1}]$, by induction hypothesis.  Hence
  $s_{U^*_{-1}} (y_0), f^{-1} (V_0) \cap U^*_{-1}, U^*_0, \cdots,
  s_{U^*_{n-1}} (y_n), f^{-1} (V_n) \cap U^*_{n-1}, U^*_n, \cdots$ is
  a $\sigma$-play, as desired.

  Since $\sigma$ is compactly winning, the intersection
  $Q'_\infty = \bigcap_{n \in \nat} U^*_n$ is a non-empty compact subset
  of $X$.  Then:
  \[
    Q_\infty \eqdef \ua f [Q'_\infty]
  \]
  is non-empty, compact and saturated in $Y$.  For every $n \in \nat$,
  $Q_\infty \subseteq \ua f [U^*_n] = \ua U_n = U_n$.  In order to see
  that ${(U_n)}_{n \in \nat}$ is a base of open neighborhoods of
  $Q_\infty$, let $W$ be an open neighborhood of $Q_\infty$.  Then
  $f [Q'_\infty] \subseteq W$, so $Q'_\infty \subseteq f^{-1} (W)$.
  Since ${(U^*_n)}_{n \in \nat}$ is a base of open neighborhoods of
  $Q'_\infty$, there is an $n \in \nat$ such that
  $U^*_n \subseteq f^{-1} (W)$.  Therefore $f [U^*_n]$ is included in
  $W$.  But $f [U^*_n] = U_n$.

  If $\sigma$ is convergent winning, then $Q'_\infty = \ua x_\infty$
  for some point $x_\infty$ of $X$, and $Q_\infty$ is then equal to
  $\ua f (x_\infty)$.  Since ${(U_n)}_{n \in \nat}$ is a base of open neighborhoods
  of $Q_\infty$, it is also a base of open neighborhoods of $f
  (x_\infty)$, so $\mu$ is convergent winning.

  Is $\sigma$ is plainly winning, then $Q_\infty$ is merely non-empty,
  so $Q'_\infty \eqdef \ua f [Q'_\infty]$ is non-empty.  As above,
  $Q_\infty \subseteq U_n$ for every $n \in \nat$, so $\bigcap_{n \in
    \nat} U_n \neq \emptyset$, hence $\mu$ is plainly winning.
  % If $\sigma$ is Markov, then the definition of $\mu$ yields that
  % $U_n = f [U^*_n]$ where
  % $U^*_n \eqdef \sigma_{(n)} (s (y_n), f^{-1} (V_n))$, which only
  % depends on $(y_n, V_n)$ and $n$; hence $\mu^\circ$ is Markov, and
  % explicitly $\mu^\circ_{(n)} (y_n, V_n)$ is equal to
  % $\ua f [\sigma_{(n)} (s (y_n), f^{-1} (V_n))]$.  If $\sigma$ is
  % stationary, then the latter does not even depend on $n$, so
  % $\mu^\circ$ is stationary.
\end{proof}

\begin{remark}
  \label{rem:DM}
  That continuous open images of Choquet-complete spaces are
  Choquet-complete was already observed by Dorais and Mummert
  \cite[Proposition~3.2]{DM:choquet}.  The case of convergence
  Choquet-complete spaces is part of their proof of their own
  Theorem~3.3.  The latter states that for every $T_1$ space $Y$, $Y$
  is the image of a complete metric space under a continuous open map
  if and only if $Y$ is convergence Choquet-complete.  This extends a
  result of Ponomarev \cite{Ponomarev:fstcountable}, which states that
  a $T_0$ space is first-countable if and only if it is the continuous
  open image of a metric space.  A variant of the just cited
  Theorem~3.3 of \cite{DM:choquet} is Exercise 7.6.20 of
  \cite{goubault13a}, where it is stated that a $T_0$ space $Y$ is the
  continuous open image of a complete metric space if and only if $Y$
  is first-countable and convergence Choquet-complete.
\end{remark}

\begin{example}
  \label{exa:almostopen}
  A function $f \colon X \to Y$ is \emph{almost open} if and only if
  $\ua f [U]$ is open for every open subset $U$ of $X$.  (The name
  originates from \cite[Definition~4.6]{Keimel:topcones2}.)  One may
  wonder whether Theorem~\ref{thm:contaopen} would extend to
  continuous almost open maps.  This is not so: let $X$ be $\nat$ with
  the discrete topology, $Y$ be $\nat$ with the Alexandroff topology
  of its ordering $\leq$ (i.e., its open subsets are the upper subsets
  of $\nat$), and $f$ be the identity map; then $X$ is stationary
  convergence Choquet-complete, $Y$ is not Choquet-complete, although
  $f$ is continuous and almost open.
\end{example}
\begin{proof}
  Considering the stationary strategy $\sigma$ for $\alpha$ on $X$
  defined by $\sigma (x_n, V_n) \eqdef \{x_n\}$, it is clear that $X$
  is stationary convergence Choquet-complete.  In order to see that
  $Y$ is not Choquet-complete, we proceed as in
  Example~\ref{exa:closed}, and we define a strategy $\tau$ for
  $\beta$ by $\tau () \eqdef (0, Y)$, and by
  $\tau (\cdots, x_{n-1}, V_{n-1}, U_{n-1}) \eqdef (m_n, \{m_n, m_n+1,
  \cdots\})$ where $m_n$ is the least element of $U_{n-1}$ larger than
  or equal to $n$.  Given any play $x_0, V_0, U_0, \cdots$ where
  $\beta$ plays with $\tau$,
  $\bigcap_{n \in \nat} V_n = \bigcap_{n \in \nat} \{m_n, m_n+1,
  \cdots\} \subseteq \bigcap_{n \in \nat} \{n, n+1, \cdots\} =
  \emptyset$.  It is easy to see that $f$ is continuous and almost
  open.
\end{proof}

\section{The Smyth Hyperspace}
\label{sec:smyth}

Let us focus on the Smyth hyperspace $\Smyth (X)$ of (compactly,
convergence, plainly) Choquet-complete spaces $X$.

We will work with trees, and a practical definition is as follows: a
\emph{tree} is a triple $(\mathcal T, *, p)$, often abbreviated as
$\mathcal T$, consisting of a set $\mathcal T$ whose elements are
called the \emph{vertices}, a distinguished vertex $*$ called the
\emph{root}, and a map
$p \colon \mathcal T \diff \{*\} \to \mathcal T$ such that for every
$v \in \mathcal T \diff \{*\}$, there is an $n \in \nat$ such that
$p^n (v) = *$.  The map $p$ is the \emph{predecessor} map.  If
$p (v) = v'$, then we say that $v'$ is the predecessor of $v$, that
$v$ is a \emph{successor} of $v'$, and we write $v' \to v$.  A vertex
with no successor is a \emph{leaf} of $\mathcal T$.

We say that $\mathcal T$ is \emph{finitely branching} if and only if
every vertex of $\mathcal T$ has finitely many successors only.  A
\emph{branch} is any path $* \to v_1 \to \cdots \to v_n \to \cdots$ of
maximal length in $\mathcal T$; there are finite and infinite branches
in general.  The vertices \emph{on} the branch are $*$, $v_1$, $v_2$,
etc.  Finite branches are in one-to-one correspondence with vertices,
and notably for every $v \in \mathcal T$ there is a unique finite
branch from $*$ to $v$, namely of the form
$* \to v_1 \to \cdots \to v_n$ with $v=v_n$: each $v_k$ is equal to
$p^{n-k} (v)$.  We write this finite branch $* \to^* v$.  We will also
call the number $n$ the \emph{level} of $v$ in $\mathcal T$, agreeing
that the level of $*$ is $0$, and we will write $L_n (\mathcal T)$ for
the set of vertices at level $n$ in $\mathcal T$.  K\H onig's Lemma
states that every finitely branching tree with finite branches is
finite.  We will use it in the contrapositive as well: every infinite
finitely branching tree has an infinite branch.

Let $\mathcal B (\mathcal T)$ denote the set of branches of a tree
$\mathcal T$, ordered by prefix $\sqsubseteq$, and let
$\mathcal B_\fin (\mathcal T)$ be its subset of finite branches and
$\mathcal B_\infty (\mathcal T)$ be its subset of infinite branches.
The ordering $\sqsubseteq$ is well-founded.  Equating vertices $v$
with the finite branches $* \to^* v$, the prefix ordering
$\sqsubseteq$ gives rise to a corresponding well-founded ordering
$\sqsubseteq$ on $\mathcal T$, which happens to be the reflexive
transitive closure $\to^*$ of the successor relation $\to$.  We equip
$\mathcal B (\mathcal T)$ with the Scott topology of $\sqsubseteq$,
and $\mathcal B_\infty (\mathcal T)$ with the subspace topology.

% A \emph{leaf} of a tree $\mathcal T$ is a vertex with no successor.
% We call $\mathcal T$ \emph{leafless} if and only if it has no leaf,
% equivalently if and only if every vertex has at least one successor.
\begin{lemma}
  \label{lemma:B(T)}
  Let $\mathcal T$ be a tree.  Then:
  \begin{enumerate}
  \item $\mathcal B (\mathcal T)$ is an algebraic dcpo, whose finite
    elements are its finite branches;
  \item $\mathcal B_\infty (\mathcal T)$ is Hausdorff.
  \end{enumerate}
  If $\mathcal T$ is finitely branching, then:
  \begin{enumerate}[resume*]
  \item $\mathcal B_\infty (\mathcal T)$ is compact Hausdorff;
  \item for every $n \in \nat$, $L_n (\mathcal T)$ is finite.
  \end{enumerate}
  % If additionally $\mathcal T$ is leafless, then:
  % \begin{enumerate}[resume*]
  % \item every open neighborhood of $\mathcal B_\infty (\mathcal T)$ in
  %   $\mathcal B (\mathcal T)$ contains open neighborhoods of the form
  %   $\ua L_n (\mathcal T)$ for large enough $n \in \nat$.
  % \end{enumerate}
\end{lemma}
% In item~5, we equate each vertex $v \in L_n (\mathcal T)$ with the
% finite branch $* \to^* v$.

\begin{proof}
  1.  That $\mathcal B (\mathcal T)$ is a dcpo is clear: the only
  directed subsets are chains (non-empty totally ordered sets) of
  branches, and their supremum is their union, seeing branches as sets
  of vertices.  Given a
  finite branch $* \to v_1 \to \cdots \to v_n$ that is a prefix of
  $\sup D$, where $D$ is a directed set of branches, $v_n$ occurs in
  $\sup D$, hence on some branch $b \in D$, showing that $(* \to v_1
  \to \cdots \to v_n) \sqsubseteq b$.  Hence $* \to v_1 \to \cdots \to
  v_n$ is finite in the dcpo sense.  An infinite branch $* \to v_1 \to
  \cdots \to v_n \to \cdots$ is the supremum of the chain of its
  prefixes, showing that it is not finite in the dcpo sense.  Hence
  the finite elements of $\mathcal B (\mathcal T)$ are its finite
  branches.  It is clear that every branch is the supremum of the
  chain of its finite prefixes, showing that $\mathcal B (\mathcal T)$
  is an algebraic dcpo.

  2.  Let $* \to v_1 \to \cdots \to v_n \to \cdots$ and $* \to v'_1
  \to \cdots \to v'_n \to \cdots$ be two distinct infinite branches.
  Let $n$ be the smallest natural number such that $v_n \neq v'_n$,
  and let $b$ be the finite branch $* \to v_1 \to \cdots \to v_n$ and
  $b'$ be the finite branch $* \to v'_1 \to \cdots \to v'_n$.
  Since $b$ and $b'$ are finite, $\ua b$ and $\ua b'$ are Scott-open.
  Additionally, $\ua b$ and $\ua b'$ are neighborhoods of our two
  given infinite branches, and they are disjoint because $v_n \neq
  v'_n$.  Hence $\ua b \cap \mathcal B_\infty (\mathcal T)$ and $\ua
  b' \cap \mathcal B_\infty (\mathcal T)$ are disjoint open
  neighborhoods of the two given infinite branches.

  3.  We now assume that $\mathcal T$ is finitely branching.
  $\mathcal B_\infty (\mathcal T)$ is Hausdorff by item~2.  In order
  to show that it is a compact subspace, we show that it is a compact
  subset of $\mathcal B (\mathcal T)$.  We use Alexander's subbase
  lemma \cite[Theorem 4.4.29]{goubault13a}, which states that a subset
  of a topological space is compact if and only if every open cover
  consisting of subbasic open sets has a finite subcover.  Hence let
  us assume an open cover of $\mathcal B_\infty (\mathcal T)$ by basic
  open sets $\ua b_i$, $i \in I$, where each $b_i$ is finite, namely a
  finite branch by item~1.  Let us write $b_i$ as $* \to^* v_i$.  Each
  infinite branch $b$ of $\mathcal T$ is in some $\ua b_i$, so $v_i$
  lies on $b$ for some $i \in I$.  We cut each of those infinite
  branches $b$ at the corresponding vertex $v_i$.  Explicitly, we form
  the subtree $\mathcal T'$ of $\mathcal T$ whose vertices are the
  vertices $v$ of $\mathcal T$ such that there is no path
  $* \to \cdots \to v_i \to^+ v$, for any $i \in I$, where $\to^+$
  denotes a non-empty path.  The root of $\mathcal T'$ is $*$, and its
  predecessor map is the appropriate restriction of $p$.
  $\mathcal T'$ is finitely branching because $\mathcal T$ is, and we
  have just argued that $\mathcal T'$ has no infinite branch: any
  infinite branch $b$ of $\mathcal T'$ would be an infinite branch of
  $\mathcal T$, hence would contain some $v_i$, and the successor of
  $v_i$ on that branch is not in $\mathcal T'$ by definition.

  By K\H onig's Lemma, $\mathcal T'$ is finite.  Hence the set $A$ of
  vertices $v$ of $\mathcal T'$ that are of the form $v_i$ for some
  $i \in I$ is finite.  We can write $A$ as the set of vertices of the
  form $v_j$, where $j$ ranges over some finite subset $J$ of $I$.
  For every infinite branch $b$ of $\mathcal T$, we can write $b$ as
  $* \to w_1 \to \cdots \to w_m \to \cdots$ where $m$ is the largest
  index such that $w_m$ is a vertex of $\mathcal T'$.  Since $w_{m+1}$
  is not in $\mathcal T'$, there is a path
  $* \to \cdots \to v_i \to \cdots \to w_m \to w_{m+1}$ for some
  $i \in I$.  Since $w_m$ is in $\mathcal T'$, $v_i$ is also a vertex
  in $\mathcal T'$, hence is in $A$.  Therefore we can write it as
  $v_j$ for some $j \in J$.  Since $v_j$ is on the branch $b$,
  $b \in \ua b_j$.  Since $b$ is arbitrary, we have shown that
  $\mathcal B_\infty (\mathcal T) \subseteq \bigcup_{j \in J} \ua
  b_j$.

  4. Let $\mathcal T_n \eqdef \bigcup_{i=0}^n L_n (\mathcal T)$ be the
  collection of vertices at level at most $n$.  $\mathcal T_n$ is a
  subtree of $\mathcal T$, which is finitely branching since $\mathcal
  T$ is, and whose branches are finite by definition.  By K\H onig's
  Lemma, $\mathcal T_n$ is finite.  In particular, $L_n (\mathcal T)$
  is finite.
  %
%   5.  We now assume that $\mathcal T$ is finitely branching and
%   leafless.  Let $U$ be an open neighborhood of
%   $\mathcal B_\infty (\mathcal T)$ in $\mathcal B (\mathcal T)$.  By
%   item~1, $U$ is equal to a union of basic open sets $\ua v$, where
%   $v$ ranges over some set $A$ of finite branches, equivalently
%   vertices $v$.  By item~3, $\mathcal B_\infty (\mathcal T)$ is
%   compact, so there is a finite subset $B$ of $A$ such that
%   $\mathcal B_\infty (\mathcal T) \subseteq \bigcup_{v \in B} \ua v
%   \subseteq U$.  Let $n$ be any number larger than or equal to the levels of
%   the finitely many vertices in $B$.
  %
%   For every $v' \in L_n (\mathcal T)$, there is an infinite branch $b$
%   of $\mathcal T$ that contains $v'$, since $\mathcal T$ is leafless.
%   Then $b \in \bigcup_{v \in B} \ua v$, so some $v \in B$ lies on the
%   branch $b$.  Since $n$ is larger than or equal to the level $m$ of
%   $v$, we can write $b$ as
%   $*=v_0 \to v_1 \to \cdots \to v_n \to \cdots$ where $v_n=v'$ and
%   $v = v_m$, with $m \leq n$.  In particular $v' \in \ua v$, hence
%   $v' \in U$.  Since $v'$ is arbitrary in $L_n (\mathcal T)$,
%   $L_n (\mathcal T) \subseteq U$, and therefore
%   $\ua L_n (\mathcal T) \subseteq U$, since $U$ is upper.
%
%   It remains to show that
%   $\mathcal B_\infty (\mathcal T) \subseteq \ua L_n (\mathcal T)$.
%   This is easy: given any infinite branch $b$ in $\mathcal T$, and
%   writing $b$ as $*=v_0 \to v_1 \to \cdots \to v_n \to \cdots$, $v_n$
%   is in $L_n (\mathcal T)$ and $b \in \ua v_n$.
%
\end{proof}

\begin{remark}
  \label{rem:B(T)}
  Another way of proving Lemma~\ref{lemma:B(T)}, item~3, is to observe
  that $\mathcal B_\infty (\mathcal T)$ arises as a closed subspace of
  $\prod_{n \in \nat} L_n (\mathcal T)$; we give $L_n (\mathcal T)$
  the discrete topology, which makes it a compact Hausdorff space
  because it is finite, under the assumption that $\mathcal T$ is
  finitely branching.  We omit the details.
\end{remark}

Andrea Schalk proved that there is a monad $(\Smyth, {\ua}, \bigcup)$ on
the category of topological spaces
\cite[Proposition~7.21]{schalk93a}.  This entails the following.
\begin{fact}
  \label{fact:Q:monad}
  For every topological space $X$,
  \begin{enumerate}
  \item the map $\ua \colon x \mapsto \ua x$ is a continuous map from
    $X$ to $\Smyth (X)$;
  \item the map $\bigcup \colon \mathcal Q \mapsto \bigcup_{Q \in
      \mathcal Q} Q$ is a continuous map from $\Smyth (\Smyth (X))$ to
    $\Smyth (X)$.
  \end{enumerate}
  Additionally,
  \begin{enumerate}[resume*]
  \item $\Smyth$ is a functor; for every continuous map
    $f \colon X \to Y$, $\Smyth (f)$ maps every $Q \in \Smyth (X)$ to
    $\ua f [Q]$.
  \end{enumerate}
\end{fact}

% The short proof is that $\Smyth$ defines a monad on the category
%   of topological spaces, with multiplication
%   $\mu_X \colon \Smyth (\Smyth (X)) \to \Smyth (X)$ given by
%   $\mu_X (\mathcal Q) \eqdef \bigcup_{Q \in \mathcal Q} Q$

\begin{lemma}
  \label{lemma:B(T):f}
  Let $\mathcal T$ be a tree, $X$ be a topological space, and let
  $f \colon \mathcal T \to \Open (X)$ be a map such that for all
  vertices $v$ and $v'$ of $\mathcal T$, $v \to v'$ implies
  $f (v) \supseteq f (v')$.  Let us assume that for every infinite
  branch $b \eqdef (*=v_0 \to v_1 \to \cdots \to v_n \to \cdots)$ in
  $\mathcal T$, ${(f (v_n))}_{n \in \nat}$ is a base of open
  neighborhoods of a non-empty compact saturated subset of $X$, which
  we write as $\hat f (b)$.  Then:
  \begin{enumerate}
  \item the map $\hat f$ is continuous from $\mathcal B_\infty
    (\mathcal T)$ to $\Smyth (X)$.
  \end{enumerate}
  If in addition $\mathcal T$ is finitely branching, then:
  \begin{enumerate}[resume*]
  \item $\bigcup_{b \in \mathcal B_\infty (\mathcal T)} \hat f (b)$ is
    compact saturated in $X$,
  % \end{enumerate}
  % and if additionally $\mathcal T$ is leafless, then:
  % \begin{enumerate}[resume*]
  \item and the sets $\bigcup_{v \in L_n (\mathcal T)} f (v)$
    ($n \in \nat$) form a base of open neighborhoods of
    $\bigcup_{b \in \mathcal B_\infty (\mathcal T)} \hat f (b)$.
  \end{enumerate}
\end{lemma}
\begin{proof}
  1.  Let $b \eqdef (*=v_0 \to v_1 \to \cdots \to v_n \to \cdots)$ be
  an infinite branch of $\mathcal T$, and $\Box U$ be a basic open
  neighborhood of $\hat f (b)$ in $\mathcal B_\infty (\mathcal T)$.
  In other words, $\hat f (b) \subseteq U$.  By our assumption on
  $\hat f$, there is an $n \in \nat$ such that
  $\hat f (b) \subseteq f (v_n) \subseteq U$.  Let $b_0$ be the finite
  branch $*=v_0 \to v_1 \to \cdots \to v_n$.  The set
  $\ua b_0 \cap \mathcal B_\infty (\mathcal T)$ is an open
  neighborhood of $b$, and it remains to see that every infinite
  branch $b'$ in it is mapped by $\hat f$ to an element of $\Box U$:
  by definition, $\hat f (b') \subseteq f (v_n)$, and we have seen
  that $f (v_n) \subseteq U$, which proves the claim.

  2.  If $\mathcal B_\infty (\mathcal T)$ is empty, this is clear.
  Otherwise, $\mathcal B_\infty (\mathcal T)$ is an element of
  $\Smyth (\mathcal B_\infty (\mathcal T))$ by Lemma~\ref{lemma:B(T)},
  item~3, since $\mathcal T$ is finitely branching.  Also,
  $\bigcup \circ \Smyth (\hat f)$ is a continuous map from
  $\Smyth (\mathcal B_\infty (\mathcal T))$ to $\Smyth (X)$ by item~1
  and Fact~\ref{fact:Q:monad}.  Hence
  $\bigcup (\Smyth (\hat f) (\mathcal B_\infty (\mathcal T)))$ is in
  $\Smyth (X)$.  We now check that for
  $Q \eqdef \mathcal B_\infty (\mathcal T)$,
  $\bigcup (\Smyth (\hat f) (Q)) = \bigcup (\ua \{\hat f (b) \mid b
  \in Q\}) = \bigcup \{Q \in \Smyth (X) \mid \text{for some } b \in Q,
  \hat f (b) \supseteq Q\}$ (because the specialization ordering on
  $\Smyth (X)$ is \emph{reverse} inclusion)
  $= \bigcup_{b \in Q} \hat f (b)$.

  3.  Let
  $Q \eqdef \bigcup_{b \in \mathcal B_\infty (\mathcal T)} \hat f (b)$
  and $U$ be an open neighborhood of $Q$ in $X$.  For every infinite
  branch $b$ of $\mathcal T$, $\hat f (b) \in U$, so by our assumption
  on $f$, there is a vertex $w_b$ on $b$ such that
  $f (w_b) \subseteq U$.  (The map $b \mapsto w_b$ is obtained by the
  Axiom of Choice, or without it by letting $w_b$ be the prefix-least
  vertex on $b$ such that $f (w_b) \subseteq U$.)  We cut all the
  infinite branches $b$ of $\mathcal T$ at $w_b$, and what remains is
  a finitely branching tree $\mathcal T'$ whose branches are all
  finite.  Formally, the vertices of $\mathcal T'$ are the vertices
  $w$ of $\mathcal T$ such that there is no path
  $* \to \cdots \to w_b \to^+ w$ for any infinite branch $b$ of
  $\mathcal T$.  We note that the leaves of $\mathcal T'$ are of two
  kinds: some are leaves of $\mathcal T$, the others are vertices of
  the form $w_b$.

  By K\H onig's Lemma, $\mathcal T'$ is finite, hence there is a
  natural number $n$ that is larger than all the levels of vertices of
  $\mathcal T'$.  For every $v \in L_n (\mathcal T)$, the unique path
  $* \to \cdots \to v$ in $\mathcal T$ cannot be a path in
  $\mathcal T'$, by definition of $n$.  We can write it as
  $* \to v_1 \to \cdots \to v_m \to \cdots \to v_n = v$ where $m$ is
  the largest index such that $v_m$ is a vertex of $\mathcal T'$, and
  necessarily $m < n$.  Therefore $v_m$ has a successor $v_{m+1}$ in
  $\mathcal T$, so $v_m$ is not a leaf of $\mathcal T$.  It follows
  that $v_m = w_b$ for some infinite branch $b$ of $\mathcal T$.  Now,
  from $v_m \to \cdots \to v_n=v$, we deduce that
  $f (v) = f (v_n) \subseteq \cdots \subseteq f (v_m) = f (w_b)$, and
  we recall that $f (w_b) \subseteq U$.  We have show that
  $f (v) \subseteq U$ for every $v \in L_n (\mathcal T)$, proving
  item~3.
  % The family
  % ${(\ua (* \to^* w_b))}_{b \in \mathcal B_\infty (\mathcal T)}$ is an
  % open cover of $\mathcal B_\infty (\mathcal T)$, which is compact by
  % Lemma~\ref{lemma:B(T)}, item~3.  Hence there is a finite set $A$ of
  % vertices (among those that we can write as $w_b$) of $\mathcal T$
  % such that
  % $\mathcal B_\infty (\mathcal T) \subseteq \bigcup_{w \in A} \ua (*
  % \to^* w)$, and for every $w \in A$, $f (w) \subseteq U$.
%
  % Let $n$ be any natural number larger than or equal to the levels of
  % the vertices in $A$.  For every $v \in L_n (\mathcal T)$, and since
  % $\mathcal T$ is leafless, we can extend the finite branch
  % $* \to^* v$ into an infinite branch
  % $b \eqdef (*=v_0 \to v_1 \to \cdots \to v=v_n \to \cdots)$.  Hence
  % $b \in \ua (* \to^* w)$ for some $w \in A$.  This means that
  % $w$ lies on $b$, say $w=v_m$, and by definition of
  % $n$, we have $m \leq n$.  We then have $f (w) = f (v_m) \supseteq
  % f (v_{m+1}) \supseteq \cdots \supseteq f (v_n) = f (v)$.  We
  % remember that $w \in A$, so $f (w) \subseteq U$.  Therefore $f (v)
  % \subseteq U$.  Since $v$ is arbitrary in $L_n (\mathcal T)$,
  % $\bigcup_{v \in L_n (\mathcal T)} f (v) \subseteq U$.
%
  % It remains to show that
  % $\bigcup_{b \in \mathcal B_\infty (\mathcal T)} \hat f (v) \subseteq
  % \bigcup_{v \in L_n (\mathcal T)} f (v)$.  For every infinite branch
  % $b \eqdef (*=v_0 \to v_1 \to \cdots \to v_n \to \cdots)$ on
  % $\mathcal T$, $\hat f (b)$ is included in $f (v_n)$, which is
  % included in $\bigcup_{v \in L_n (\mathcal T)} f (v)$.
\end{proof}

Let us say that a $\beta$-history
$x_0, V_0, U_{0}, \cdots, \allowbreak, x_{n}, V_{n}, U_n$ on a space
$X$ is \emph{at round $n$}.  We also say that the empty
$\beta$-history is at round $-1$, for convenience.  We will write
$\last (x_0, V_0, U_{0}, \cdots, \allowbreak U_{n-1}, x_{n}, V_{n},
U_n)$ for $U_n$ (or $X$ if the $\beta$-history is empty, namely
$\last () \eqdef X$).  For short, we will use the letter $\beta$ for
$\beta$-histories, and $\alpha$ for $\alpha$-histories, possibly with
subscripts.  Given a set $F^*$ of $\beta$-histories, we will write
$\last (F^*)$ for $\bigcup_{\beta \in F^*} \last (\beta)$.  There is
an infinite tree whose vertices are $\beta$-histories, whose root is
the empty $\beta$-history, and whose predecessor map $p$ is defined by
letting
$p (x_0, V_0, U_{0}, \cdots, \allowbreak U_{n-1}, x_{n}, V_{n}, U_n)$
be equal to
$x_0, V_0, U_{0}, \cdots, \allowbreak U_{n-1}, x_{n-1}, V_{n-1},
U_{n-1}$, where $n \geq 1$.

\begin{proposition}
  \label{prop:Chc:Q}
  For every Choquet-complete space $X$, $\Smyth (X)$ %and $\Smythz (X)$
  is Choquet-complete.  If $X$ is compactly Choquet-complete, then
  $\Smyth (X)$ is convergence Choquet-complete.
\end{proposition}
\begin{proof}
  Let us note that the sets $\Box U$ with $U \in \Open (X)$ form a
  base, not just a subbase of the upper Vietoris topology on $\Smyth
  (X)$; this is due to the fact that $\Box$ commutes with finite
  intersections.  Hence every open subset $\mathcal U$ of $\Smyth (X)$
  is a union of such sets.
  
  Let $\sigma$ be a winning strategy for $\alpha$ on $X$.  We define a
  memoryful strategy $\mu$ for $\alpha$ on $\Smyth (X)$ as follows.
  The auxiliary data will consist of a list
  $F^*_0, F^*_1, \cdots, F^*_{n-1}$ where each $F^*_i$ is a non-empty
  finite set of $\beta$-histories at round $i$ on $X$, namely of
  length $3i+3$.  The idea is what we will simulate a finite but
  variable number of plays on $X$, and the memory will be used to keep
  track of them.  For every $\alpha$-history
  $Q_0, \mathcal V_0, \mathcal U_0, \cdots, \mathcal U_{n-1}, Q_n,
  \mathcal V_n$ on $\Smyth (X)$, we first pick a basic open
  neighborhood $\Box V_n$ of $Q_n$ (namely, $Q_n \in \Box V_n$,
  equivalently $Q_n \subseteq V_n$) included in $\mathcal V_n$.  Then:
  \begin{itemize}
  \item If $n=0$, then for every $x \in Q_0$, since
    $Q_0 \subseteq V_0$, we can form the $\alpha$-history $x, V_0$.
    We let $U_0 (x) \eqdef \sigma (x, V_0)$.  (We are implicitly using
    the Axiom of Choice here in order to define $U_0 (\_)$ as a
    function.  There will be many other implicit uses of the Axiom of
    Choice in our proof, which we will not flag.)  Then the sequence
    $x, V_0, U_0 (x)$ is a $\beta$-history at round $0$, which we will
    write as $\beta_0 (x)$.  Varying $x \in Q_0$ now, we observe that
    ${(U_0 (x))}_{x \in Q_0}$ is an open cover of $Q_0$.  Since $Q_0$
    is compact, there is a finite subset $E_0$ of $Q_0$ such that
    ${(U_n (x))}_{x \in E_0}$ already covers $Q_0$.  Since
    $Q_0 \in \Smyth (X)$, $Q_0$ is non-empty, so $E_0$ is non-empty.
    Then we let:
    \begin{align*}
      F^*_0 & \eqdef \{\beta_0 (x) \mid x \in E_0\} \\
      \mathcal U_0 & \eqdef \Box \left(\bigcup_{x \in E_0} U_0 (x)\right),
    \end{align*}
    and we define $\mu (Q_0, \mathcal V_0; )$ as
    $(\mathcal U_0, F^*_0)$.  This is legal: $Q_0 \in \mathcal U_0$
    since $Q_0 \subseteq \bigcup_{x \in E_0} U_0 (x)$, and
    $\mathcal U_0 \subseteq \mathcal V_0$ since for every $x \in E_0$,
    $U_0 (x) \subseteq V_0$ and $\Box V_0 \subseteq \mathcal V_0$.  We
    also note that $F^*_0$ is a non-empty finite set of
    $\beta$-histories of length $1$.
  \item If $n \geq 1$ and $Q_n \subseteq \last (F^*_{n-1})$,
    % and $Q_n$ intersects $\last (\beta)$ for every $\beta \in \last
    % (F^*_{n-1})$,
    then for every $x \in Q_n$, we pick a $\beta$-history
    $\beta_{n-1} (x)$ in $F^*_{n-1}$ such that
    $U_{n-1} (x) \eqdef \last (\beta_{n-1} (x))$ contains $x$.  Since
    $Q_n \subseteq V_n$, $x$ is in $U_{n-1} (x) \cap V_n$, and we form
    an $\alpha$-history $\alpha_n (x)$ by adding
    $x, U_{n-1} (x) \cap V_n$ to the end of $\beta_{n-1} (x)$; namely,
    $\alpha_n (x)$ is $\beta_{n-1} (x), x, U_{n-1} (x) \cap V_n$.  We
    now compute $\sigma$ applied to $\alpha_n (x)$, and we obtain an
    open neighborhood $U_n (x)$ of $x$ included in
    $U_{n-1} (x) \cap V_n$.  The sequence $\alpha_n (x), U_n (x)$
    obtained by adding $U_n (x)$ to the end of $\alpha_n (x)$ is a
    $\beta$-history $\beta_n (x)$ of length $n$.  Varying $x \in Q_n$
    now, we observe that ${(U_n (x))}_{x \in Q_n}$ is an open cover of
    $Q_n$.  Since $Q_n$ is compact, there is a finite subset $E_n$ of
    $Q_n$ such that ${(U_n (x))}_{x \in E_n}$ already covers $Q_n$.
    % For every $\beta \in F^*_{n-1}$, $\last (\beta)$ intersects $Q_n$
    % by assumption: we pick a point $x_\beta$ in the intersection, and
    % we add $x_\beta$ to $E_n$ if necessary.  Doing so, $E_n$ remains
    % finite, and we obtain that every $\beta \in \last (F^*_{n-1})$ is
    % a prefix of $\beta_n (x)$ for some $x \in F^*_{n-1}$, namely
    % $x_\beta$.
    Then we let:
    \begin{align}
      \label{eq:F*n}
      F^*_n & \eqdef \{\beta_n (x) \mid x \in E_n\} \\
      \label{eq:calUn:Q}
      \mathcal U_n & \eqdef \Box \left(\bigcup_{x \in E_n} U_n (x)\right)
    \end{align}
    and
    $\mu (Q_0, \mathcal V_0, \mathcal U_0, \cdots, \mathcal U_{n-1},
    Q_n, \mathcal V_n; F^*_0, F^*_1, \cdots, F^*_{n-1})$ be
    $(\mathcal U_n, F^*_n)$.  We note that $Q_n \in \mathcal U_n$, and
    that $\mathcal U_n \subseteq \mathcal V_n$ (since for every
    $x \in E_n$,
    $U_n (x) \subseteq U_{n-1} (x) \cap V_n \subseteq V_n$ and
    $\Box V_n \subseteq \mathcal V_n$), so this is a valid definition
    for the value of $\mu$ on the given $\alpha$-history and memory.
  \item Otherwise we let $\mathcal U_n$ be any open neighborhood of
    $Q_n$ in $\Smyth (X)$ that is included in $\mathcal V_n$, we let
    $F^*_n$ be arbitrary, and we let
    $\mu (Q_0, \mathcal V_0, \mathcal U_0, \cdots, \mathcal U_{n-1},
    Q_n, \mathcal V_n; F^*_0, F^*_1, \cdots, F^*_{n-1})$ be
    $(\mathcal U_n, F^*_n)$.
  \end{itemize}

  Let $\tau$ be any strategy for $\beta$ on $\Smyth (X)$.  Let us
  write the $\mu$/$\tau$ play as
  $Q_0, \mathcal V_0, \mathcal U_0, \cdots, Q_n, \mathcal V_n,
  \mathcal U_n, \cdots$ and the associated auxiliary data as
  $F^*_0, \cdots, F^*_n, \cdots$.  By induction on $n \in \nat$, we
  see that:
  \begin{enumerate}[label=(\alph*)]
  \item $\mathcal U_n = \Box {\last (F^*_n)}$;
  \item $Q_n \in \mathcal U_n$;
  \item $F^*_n$ is non-empty;
  \item $Q_n \subseteq \last (F^*_{n-1})$ if $n \geq 1$;
  \item equations (\ref{eq:F*n}) and (\ref{eq:calUn:Q}) hold (even when
    $n=0$);
  \item if $n \geq 1$ then for every $\beta \in F^*_n$, $p (\beta)$ is
    in $F^*_{n-1}$.
  \end{enumerate}
  Claim~(b) was proved while we defined $\mu$.  Claim~(c) follows from
  the fact that $Q_n$, hence $E_n$, hence $F^*_n$ is non-empty.  When
  $n=0$,
  $\mathcal U_0 = \Box \left(\bigcup_{x \in E_0} U_0 (x)\right)$ and
  $\bigcup_{x \in E_0} U_0 (x) = \last (F^*_0)$, proving~(a);
  Claims~(d) and~(f) are vacuously true since $n=0$; and Claim~(e)
  holds by inspection.  When $n \geq 1$, we have
  $Q_n \in \mathcal V_n \subseteq \mathcal U_{n-1}$ by definition of
  the $\mu$/$\tau$ play, and
  $\mathcal U_{n-1} = \Box {\last (F^*_{n-1})}$ by induction
  hypothesis~(a).  Therefore Claim~(d) holds, and $F_n^*$ and
  $\mathcal U_n$ are defined as in the second case of the definition
  of $\mu$.  In particular, Claim~(e) holds.  Additionally, by
  (\ref{eq:F*n})
  $\last (F_n^*) = \bigcup_{x \in E_n} \last (\beta_n (x)) =
  \bigcup_{x \in E_n} U_n (x)$ and by (\ref{eq:calUn:Q})
  $\mathcal U_n = \Box (\bigcup_{x \in E_n} U_n (x))$, showing~(a).
  As for Claim~(f), every $\beta$-history $\beta_n (x)$ ($x \in E_n$)
  in $F^*_n$ has a predecessor $\beta_{n-1} (x)$ that is in
  $F^*_{n-1}$.

  Let $F^*_\infty \eqdef \bigcup_{n \in \nat} F^*_n$.  We organize
  $F^*_\infty$ as a finitely branching tree $\mathcal T$: there is a
  root $*$ (not in $F^*_\infty$), which is the empty $\beta$-history,
  the non-root vertices are exactly the elements of $F^*_\infty$, and
  $p$ is the predecessor map.  Since $F^*_n$ is non-empty for every
  $n \in \nat$, $\mathcal T_\infty$ has vertices of arbitrary high
  level, and is therefore an infinite tree.  By K\H onig's Lemma,
  $\mathcal T$ must have an infinite branch.

  Figure~\ref{fig:smyth-history-tree} illustrates the construction of
  $\mathcal T$: (a) $\beta_k^{(j)}$ denotes the $j$th history in $F_k^*$;
  (b) $x_1,x_2,x_3\in E_n$ are points selected at round $n$.
  For $(i,j)\in\{(1,1),(2,1),(3,2)\}$,
  $\beta_n(x_i)=(\beta_{n-1}^{(j)},x_i,
  \last(\beta_{n-1}^{(j)})\cap V_n,U_n(x_i))$,
  where $U_n(x_i)$ is $\sigma$'s response.
  Open sets are drawn above the parabolic arcs.

  \begin{figure}[H]
  \centering
  \begingroup
  \resizebox{\linewidth}{!}{%
  \begin{tikzpicture}[
    x=1cm,y=1cm,font=\small,text=black,
    history/.style={
      draw=black,fill=white,rounded corners=1.2pt,
      minimum width=1.16cm,minimum height=.50cm,
      inner xsep=4pt,inner ysep=2pt,line width=.45pt
    },
    new history/.style={
      history,draw=black,fill=black!8,
      line width=.85pt,text=black
    },
    edge/.style={
      -{Stealth[length=1.7mm,width=1.15mm]},
      draw=black,line width=.5pt
    },
    new edge/.style={edge,draw=black,line width=.9pt},
    row label/.style={anchor=east,inner sep=0pt},
    note/.style={font=\footnotesize,text=black,inner sep=1pt},
    formula/.style={anchor=west,inner sep=0pt}
  ]
    \path[use as bounding box] (0,.23) rectangle (16,-13.28);

    % (a) A possible finite prefix, with the root at the top.
    \node[anchor=west,font=\small\bfseries,inner sep=0pt]
      at (0,0) {(a) A possible finite prefix of $\mathcal T$};

    \foreach \yy in {-1.72,-2.92,-4.12}
      \draw[black,line width=.2pt,densely dotted] (2.88,\yy)--(15.95,\yy);
    \node[row label] at (2.64,-.58) {$L_0(\mathcal T)$};
    \node[row label] at (2.64,-1.72) {$F_0^*=L_1(\mathcal T)$};
    \node[row label] at (2.64,-2.92) {$F_1^*=L_2(\mathcal T)$};
    \node[row label,text=black]
      at (2.64,-4.12) {$F_2^*=L_3(\mathcal T)$};

    \node[inner sep=2pt] (root) at (9,-.58) {$*$};

    \node[history] (a1) at (5.25,-1.72) {$\beta_0^{(1)}$};
    \node[history] (a2) at (9,-1.72) {$\beta_0^{(2)}$};
    \node[history] (a3) at (13.35,-1.72) {$\beta_0^{(3)}$};
    \draw[edge] (root)--(a1);
    \draw[edge] (root)--(a2);
    \draw[edge] (root)--(a3);

    \node[history] (b1) at (4.30,-2.92) {$\beta_1^{(1)}$};
    \node[history] (b2) at (6.80,-2.92) {$\beta_1^{(2)}$};
    \node[history] (b3) at (11.70,-2.92) {$\beta_1^{(3)}$};
    \node[history] (b4) at (14.20,-2.92) {$\beta_1^{(4)}$};
    \draw[edge] (a1)--(b1);
    \draw[edge] (a1)--(b2);
    \draw[edge] (a3)--(b3);
    \draw[edge] (a3)--(b4);

    \node[history] (c1) at (3.52,-4.12) {$\beta_2^{(1)}$};
    \node[history] (c2) at (5.08,-4.12) {$\beta_2^{(2)}$};
    \node[history] (c3) at (7.00,-4.12) {$\beta_2^{(3)}$};
    \node[history] (c4) at (13.25,-4.12) {$\beta_2^{(4)}$};
    \node[history] (c5) at (15.02,-4.12) {$\beta_2^{(5)}$};
    \draw[edge] (b1)--(c1);
    \draw[edge] (b1)--(c2);
    \draw[edge] (b2)--(c3);
    \draw[edge] (b4)--(c4);
    \draw[edge] (b4)--(c5);
    \node at (9,-4.73) {$\vdots$};

    \draw[black,line width=.4pt] (0,-5.18)--(16,-5.18);

    % (b) One integrated diagram: the history tree on the left,
    % the same open-set configuration before/after sigma on the right.
    \node[anchor=west,font=\small\bfseries,inner sep=0pt]
      at (0,-5.58) {(b)};
    \node[formula] at (.82,-5.58) {$n\geq1,\quad x_1,x_2,x_3\in E_n$};

    % The selected predecessor relation. No history is expanded here.
    \node[history,minimum width=1.85cm] (parentone)
      at (2.15,-7.58) {$\beta_{n-1}^{(1)}$};
    \node[history,minimum width=1.85cm] (parenttwo)
      at (6.12,-7.58) {$\beta_{n-1}^{(2)}$};
    \node[new history,minimum width=1.85cm] (childone)
      at (1.00,-11.20) {$\beta_n(x_1)$};
    \node[new history,minimum width=1.85cm] (childtwo)
      at (3.40,-11.20) {$\beta_n(x_2)$};
    \node[new history,minimum width=1.85cm] (childthree)
      at (6.12,-11.20) {$\beta_n(x_3)$};
    \draw[new edge] (parentone)--(childone);
    \draw[new edge] (parentone)--(childtwo);
    \draw[new edge] (parenttwo)--(childthree);

    % Upper right: old last-open sets, the current V_n, and selected points.
    \begin{scope}[shift={(12,-8.85)},x=.80cm,y=.58cm]
      \begin{scope}
        \clip (-4.6,-.20) rectangle (4.6,4.45);
        \draw[black,line width=.65pt]
          plot[domain=-4.6:4.6,samples=120]
          (\x,{.4*(\x+1.2)^2});
        \draw[black,line width=.65pt]
          plot[domain=-4.6:4.6,samples=120]
          (\x,{.4*(\x-1.2)^2});
        \draw[black,densely dashed,line width=.65pt]
          plot[domain=-4.6:4.6,samples=120]
          (\x,{.25*(\x)^2+1.2});
      \end{scope}
      \node[font=\footnotesize,inner sep=0pt]
        at (-2.25,-.62) {$\last(\beta_{n-1}^{(1)})$};
      \node[font=\footnotesize,inner sep=0pt]
        at (2.25,-.62) {$\last(\beta_{n-1}^{(2)})$};
      \node[font=\footnotesize,inner sep=1pt]
        at (-3.65,4.95) {$V_n$};
      \fill (-1.4,2.4) circle[radius=1.35pt];
      \fill (-.35,2.55) circle[radius=1.35pt];
      \fill (1.25,2.25) circle[radius=1.35pt];
      \node[font=\footnotesize,anchor=north east,inner sep=2pt]
        at (-1.4,2.4) {$x_1$};
      \node[font=\footnotesize,anchor=south,inner sep=2pt]
        at (-.35,2.55) {$x_2$};
      \node[font=\footnotesize,anchor=north west,inner sep=2pt]
        at (1.25,2.25) {$x_3$};
    \end{scope}

    \draw[-{Stealth[length=2.3mm,width=1.6mm]},
      line width=.9pt,draw=black] (12,-9.23)--(12,-9.70)
      node[midway,right=5pt,text=black] {$\sigma$};

    \begin{scope}[shift={(12,-12.65)},x=.80cm,y=.58cm]
      \begin{scope}
        \clip (-4.6,-.20) rectangle (4.6,4.45);
        \foreach \centre in {-1.4,-.35,1.25} {
          \path[fill=black!12]
            (-4.6,4.45)
            -- plot[domain=-4.6:4.6,samples=140]
               (\x,{2*(\x-\centre)^2+2})
            -- (4.6,4.45)--cycle;
        }
        \draw[black,line width=.5pt]
          plot[domain=-4.6:4.6,samples=120]
          (\x,{.4*(\x+1.2)^2});
        \draw[black,line width=.5pt]
          plot[domain=-4.6:4.6,samples=120]
          (\x,{.4*(\x-1.2)^2});
        \draw[black,densely dashed,line width=.5pt]
          plot[domain=-4.6:4.6,samples=120]
          (\x,{.25*(\x)^2+1.2});
        \foreach \centre in {-1.4,-.35,1.25} {
          \draw[black,line width=.85pt]
            plot[domain=-4.6:4.6,samples=140]
            (\x,{2*(\x-\centre)^2+2});
        }
      \end{scope}
      \node[font=\footnotesize,text=black,inner sep=0pt]
        at (-2.25,-.62) {$\last(\beta_{n-1}^{(1)})$};
      \node[font=\footnotesize,text=black,inner sep=0pt]
        at (2.25,-.62) {$\last(\beta_{n-1}^{(2)})$};
      \node[font=\footnotesize,inner sep=1pt]
        at (-3.65,4.95) {$V_n$};
      \node[font=\footnotesize,text=black,fill=white,inner sep=1.5pt]
        at (-2.25,4.04) {$U_n(x_1)$};
      \node[font=\footnotesize,text=black,fill=white,inner sep=1.5pt]
        at (-.20,4.52) {$U_n(x_2)$};
      \node[font=\footnotesize,text=black,fill=white,inner sep=1.5pt]
        at (2.10,4.04) {$U_n(x_3)$};
      \fill[black] (-1.4,2.4) circle[radius=1.35pt];
      \fill[black] (-.35,2.55) circle[radius=1.35pt];
      \fill[black] (1.25,2.25) circle[radius=1.35pt];
      \node[font=\footnotesize,inner sep=1pt]
        at (-1.4,2.98) {$x_1$};
      \node[font=\footnotesize,inner sep=1pt]
        at (-.35,3.10) {$x_2$};
      \node[font=\footnotesize,inner sep=1pt]
        at (1.25,2.86) {$x_3$};
    \end{scope}
  \end{tikzpicture}%
  }
  \endgroup
  \caption[Construction of $\mathcal T$: (a) a finite prefix;
    (b) the extension from $\beta_{n-1}$ to $\beta_n$.]{%
    Construction of $\mathcal T$: (a) a finite prefix;
    (b) the extension from $\beta_{n-1}$ to $\beta_n$.%
    }
  \label{fig:smyth-history-tree}
\end{figure}
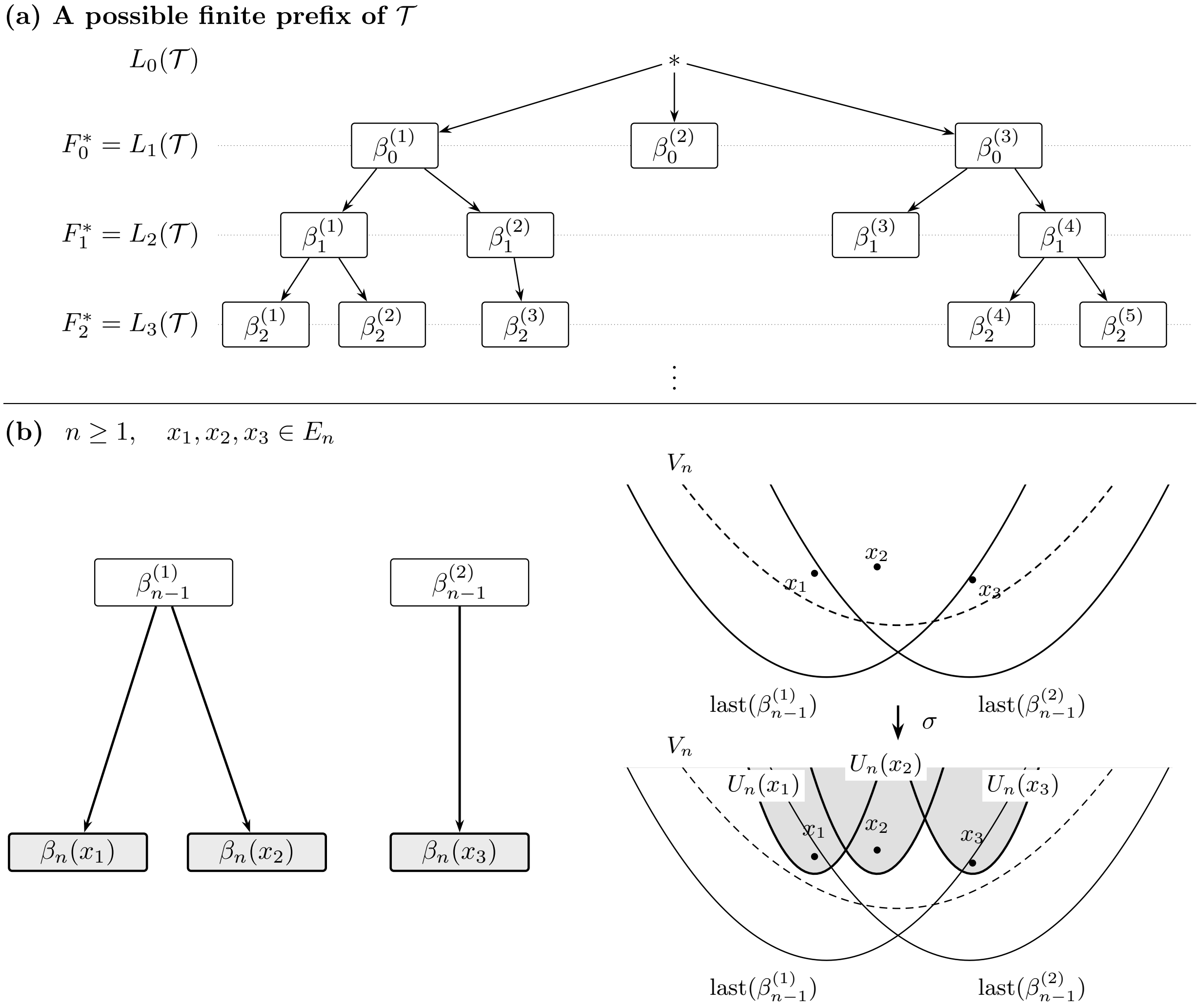

  An infinite branch in the tree $\mathcal T$ is of the form
  $* \to \beta_0 \to \cdots \to \beta_n \to \cdots$, and then there is
  a unique infinite sequence
  $x_0, V_0, U_0, \cdots, x_n, V_n, U_n, \cdots$ of which every
  $\beta_n$ is a prefix (its prefix of length $3n+3$).  We will equate
  the infinite branch with that infinite sequence.  For each
  $n \in \nat$, $\beta_n$, which is a $\beta$-history of the form
  $\beta_n (x)$ is obtained by letting $U_n = U_n (x)$ be the image of
  $x_0, V_0, U_0, \cdots, x_n, V_n$ under $\sigma$, so every infinite
  branch of $\mathcal T$ is a $\sigma$-play.
%   It follows from the construction
%   that this
% infinite sequence is a $\sigma$-play.
%   Given
%   such an infinite sequence $\varsigma$, we can reverse engineer a
%   strategy $\tau (\varsigma)$ for $\beta$ on $X$ in such a way that
%   the sequence is exactly the $\sigma$/$\tau (\varsigma)$ play.
%   Indeed, we note that, because every $\beta_n$ is a $\beta$-history,
%   we have
%   $V_0\supseteq U_0\supseteq \cdots \supseteq V_n \supseteq U_n
%   \cdots$ and $x_n \in U_n$ for every $n \in \nat$.  Hence we can
%   define
%   $\tau (\varsigma) (x_0, V_0, U_0, \cdots, x_{n-1}, V_{n-1},
%   U_{n-1})$ as $(x_n, V_n)$ for every $n \in \nat$, and we define the
%   value of $\tau (\varsigma)$ on all other $\beta$-histories
%   arbitrarily.

  We recall that $\mathcal T$ has an infinite branch $\varsigma$, say
  $x_0, V_0, U_0, \cdots, x_n, V_n, U_n, \cdots$.  Since $\varsigma$
  is a $\sigma$-play and $\sigma$ is winning on $X$,
  $\bigcap_{n \in \nat} V_n$ is non-empty.  Let $x_\infty$ be a point
  in that intersection and
  $Q_\infty \eqdef \ua x_\infty \in \Smyth (X)$.  Then $Q_\infty$ is
  included in every $V_n$, so
  $Q_\infty \in \Box {V_n} \subseteq \mathcal V_n$ for every
  $n \in \nat$.  Hence $\bigcap_{n \in \nat} \mathcal V_n$ contains
  $Q_\infty$ and is therefore non-empty.

  If $\sigma$ is compactly winning, we can say more.  Let
  $f \colon \mathcal T \to \Open (X)$ map every $\beta \in F^*_\infty$
  to $\last (\beta)$ and the root $*$ to $X$.  It is easy to see that
  $\beta \to \beta'$ implies $f (\beta) \supseteq f (\beta')$.  Since
  every infinite branch
  $\varsigma \eqdef (x_0, V_0, U_0, \cdots, x_n, V_n, U_n, \cdots)$ in
  $\mathcal T$ is a $\sigma$-play, and since $\sigma$ is compactly
  winning, the family ${(U_n)}_{n \in \nat}$ is a base of open
  neighborhoods of a non-empty compact saturated subset
  $\hat f (\varsigma)$ of $X$.  By Lemma~\ref{lemma:B(T):f}, item~2,
  $Q \eqdef \bigcup_{\varsigma \in \mathcal B_\infty (\mathcal T)}
  \hat f (\varsigma)$ is a compact saturated subset of $X$.  We have
  seen that $\mathcal T$ has at least one infinite branch $\varsigma$,
  and then $\hat f (\varsigma)$, which is non-empty, is included in
  $Q$, so $Q$ is non-empty.  By Lemma~\ref{lemma:B(T):f}, item~3, the
  sets
  $\bigcup_{\beta \in L_n (\mathcal T)} f (\beta) = \bigcup_{\beta \in
    F^*_n} \last (\beta_n) = \last (F^*_n)$ form a base of open
  neighborhoods of $Q$ in $X$.  From $Q \subseteq \last (F^*_n)$ and
  using (a), $Q \in \mathcal U_n$ for every $n \in \nat$.  Let
  $\mathcal W$ be any open neighborhood of $Q$ in $\Smyth (X)$.  By
  definition of the upper Vietoris topology, there is an open subset
  $W$ of $X$ such that $Q \in \Box W \subseteq \mathcal W$.  Then
  $\last (F^*_n) \subseteq W$ for some $n \in \nat$, from which it
  follows that
  $\mathcal U_n = \Box {\last (F^*_n)} \subseteq \Box W \subseteq
  \mathcal W$.  Therefore the sets $\mathcal U_n$ form a base of open
  neighborhoods of the point $Q$ in $\Smyth (X)$.  This shows that
  $\mu$ is convergence winning.
\end{proof}

Let us state the following without proof.
\begin{fact}
  \label{fact:iso}
  Given two homeomorphic topological spaces, if one is (plainly,
  resp.\ compactly, resp.\ convergence) Choquet-complete, then so is
  the other one.
\end{fact}

\begin{lemma}
  \label{lemma:Q->Q0}
  For every topological space $X$, $\Smythz (X)$ is homeomorphic to
  the colift $\Smyth (X)^\top$.  Therefore, if $\Smyth (X)$ is
  Choquet-complete then so is $\Smythz (X)$, and $\Smyth (X)$ is
  compactly (resp.\ convergence) Choquet-complete if and only if
  $\Smythz (X)$ is.
\end{lemma}
\begin{proof}
  Let $f \colon \Smythz (X) \to \Smyth (X)^\top$ map every non-empty
  $Q \in \Smythz (X)$ to itself and the empty set to $\top$.  This is
  a bijection.  Let us reserve the notation $\Box U$ for the usual
  basic open subset in $\Smyth (X)$, and let us write $\Box_0 U$ for
  the corresponding basic open subset in $\Smythz (X)$, we see that
  $\Box_0 U = \Box U \cup \{\emptyset\}$ for every open subset $U$ of
  $X$.  Hence
  $f^{-1} (\Box U \cup \{\top\}) = \Box U \cup \{\emptyset\} = \Box_0
  U$, from which we see that $f$ is continuous.  The inverse image of
  $\Box_0 U$ under the inverse map $f^{-1}$ is $\Box U \cup \{\top\}$,
  so $f^{-1}$ is continuous, too.  Therefore $f$ is a homeomorphism.
  The result follows from Corollary~\ref{corl:colift} and
  Fact~\ref{fact:iso}.
\end{proof}

\begin{proposition}
  \label{prop:QX:Chc:rev}
  Let $X$ be a topological space such that $\Smyth (X)$ is (plainly,
  resp.\ compactly) Choquet-complete.  Then so is $X$.
\end{proposition}
\begin{proof}
  For every $x \in X$, $\ua x$ is non-empty and compact saturated, hence in
  $\Smyth (X)$.  % The map $x \mapsto \ua x$ is in fact continuous, and
  % the unit of the $\Smyth$ monad on the category of topological
  % spaces \cite[Proposition~7.21]{schalk93a}.
  We note that $\ua x \in \Box U$ if and only if $x \in U$, for every
  open subset $U$ of $X$.
  
  Let $\sigma$ be a winning strategy for $\alpha$ on $\Smyth (X)$.
  We define a memoryful strategy $\mu$ for $\alpha$ on $X$ as follows.
  The auxiliary data $\mathcal U^*_0, \cdots, \mathcal U^*_{n-1}$ will
  be open subsets of $\Smyth (X)$.  Given an $\alpha$-history
  $x_0, V_0, U_0, \cdots, x_n, V_n$ on $X$,
  \begin{itemize}
  \item if
    $\ua x_0, \Box {V_0}, \mathcal U^*_0, \cdots, \mathcal U^*_{n-1},
    \ua x_n, \Box {V_n}$ is an $\alpha$-history on $\Smyth (X)$, then
    we let
    $\mathcal U^*_n \eqdef \sigma (\ua x_0, \Box {V_0}, \allowbreak
    \mathcal U^*_0, \cdots, \mathcal U^*_{n-1}, \ua x_n, \Box {V_n})$.
    Since $\ua x_n \in \mathcal U^*_n$, there is a basic open subset
    $\Box U_n$ such that
    $\ua x_n \in \Box U_n \subseteq \mathcal U^*_n$; in particular,
    $x_n \in U_n$.  We pick one (using the Axiom of Choice), and we
    define
    $\mu (x_0, V_0, U_0, \cdots, x_n, V_n; \mathcal U^*_0, \cdots,
    \mathcal U^*_{n-1})$ as $(U_n, \mathcal U^*_n)$.
  \item Otherwise, we let
    $\mu (x_0, V_0, U_0, \cdots, x_n, V_n; \mathcal U^*_0, \cdots,
    \mathcal U^*_{n-1})$ be an arbitrary pair satisfying the obvious
    requirements.
  \end{itemize}
  Let $\tau$ be any strategy for $\beta$ on $X$, and let
  $x_0, V_0, U_0, \cdots, x_n, V_n, U_n, \cdots$ be the $\mu$/$\tau$
  play on $X$.  Then:
  \[
    \ua x_0, \Box {V_0}, \mathcal U^*_0, \cdots, \ua x_n, \Box {V_n},
    \mathcal U^*_n, \cdots
  \]
  is a $\sigma$-play, as an easy induction on $n$ shows.
%  
  % We define a strategy $\tau'$ for $\beta$ on
  % $\Smyth (X)$ by letting it map every $\beta$-history of the form
  % $\ua x_0, \Box {V_0}, \mathcal U^*_0, \cdots, \ua x_{n-1}, \Box
  % {V_{n-1}}, \mathcal U^*_{n-1}$ to $\ua x_n, \Box {V_n}$; any other
  % $\beta$-history is mapped to an arbitrary pair satisfying the
  % appropriate requirements.  Writing
  % $Q_0, \mathcal V_0, \mathcal U_0, \cdots, \mathcal Q_n, \mathcal
  % V_n, \mathcal U_n, \cdots$ for the $\sigma$/$\tau'$ play, we see
  % that:
  % \begin{align*}
  %   Q_n & = \ua x_n
  %   & \mathcal V_n & = \Box {V_n}
  %   & \mathcal U_n & = \mathcal U^*_n
  % \end{align*}
  % for every $n \in \nat$.  This is by course-of-values induction on
  % $n$, and the key step is that
  % $\ua x_0, \Box {V_0}, \mathcal U^*_0, \allowbreak \cdots, \mathcal
  % U^*_{n-1}, \ua x_n, \Box {V_n}$ is equal to
  % $Q_0, \mathcal V_0, \mathcal U_0, \cdots, \mathcal U_{n-1}, Q_n,
  % \mathcal V_n$ and is an $\alpha$-history, so
  % $\mathcal U^*_n = \sigma (\ua x_0, \allowbreak \Box {V_0},
  % \allowbreak \mathcal U^*_0, \cdots, \mathcal U^*_{n-1}, \ua x_n,
  % \Box {V_n}) = \sigma (Q_0, \mathcal V_0, \mathcal U_0, \cdots,
  % \mathcal U_{n-1}, Q_n, \mathcal V_n) = \mathcal U_n$, by definition
  % of $\mu$ and of the $\sigma$/$\tau'$ play.

  Since $\sigma$ is winning, $\bigcap_{n \in \nat} \Box {V_n}$ is
  non-empty, so there is an element $Q \in \Smyth (X)$ such that
  $Q \in \Box {V_n}$ for every $n \in \nat$.  We pick a point $x$ from
  the non-empty set $Q$.  Then $x \in V_n$ for every $n \in \nat$,
  showing that $\mu$ is winning.

  If $\sigma$ is compactly winning, then ${(\Box {V_n})}_{n \in \nat}$
  is a base of open neighborhoods of some non-empty compact saturated
  subset $\mathcal Q_\infty$ of $\Smyth X$.  Let
  $Q_\infty \eqdef \bigcup \mathcal Q_\infty$, an element of
  $\Smyth X$ by Fact~\ref{fact:Q:monad}, item~2.  For every
  $n \in \nat$, $\mathcal Q_\infty \subseteq \Box {V_n}$, so
  $Q_\infty \subseteq V_n$.  In order to see that the sets $V_n$ form
  a base of open neighborhoods of $Q_\infty$, let $W$ be an open
  neighborhood of $Q_\infty$ in $X$.  Then $\Box W$ is an open
  neighborhood of $\mathcal Q_\infty$ in $\Smyth (X)$, so
  $\Box {V_n} \subseteq \Box W$ for some $n \in \nat$.  This entails
  that $V_n \subseteq W$: for every $x \in V_n$, $\ua x$ is in
  $\mathcal V_n$, hence in $\Box W$, from which we obtain that
  $x \in W$.
\end{proof}

We summarize Proposition~\ref{prop:Chc:Q}, Lemma~\ref{lemma:Q->Q0} and
Proposition~\ref{prop:QX:Chc:rev} in the following two theorems.
\begin{theorem}
  \label{thm:Smyth:Chc}
  Given a topological space $X$, the following are equivalent:
  \begin{enumerate*}[label=(\alph*)]
  \item $X$ is Choquet-complete;
  \item $\Smyth (X)$ is Choquet-complete.
  %\item $\Smythz (X)$ is Choquet-complete,
  \end{enumerate*}
\end{theorem}

\begin{remark}
  \label{rem:Smyth:Chc}
  We have not mentioned $\Smythz (X)$ in Theorem~\ref{thm:Smyth:Chc}:
  whatever $X$ is, $\Smythz (X)$ is Choquet-complete, because it has a
  largest element $\emptyset$, see Remark~\ref{rem:colift:no}.  This
  holds even when $X$ is not Choquet-complete, such as $\rat$ (see
  Example~\ref{exa:closed}), in which case $\Smyth (X)$ is not
  Choquet-complete.
\end{remark}

\begin{theorem}
  \label{thm:Smyth:comp:Chc}
  Given a topological space $X$, the following are equivalent:
  \begin{enumerate*}[label=(\alph*)]
  \item $X$ is compactly Choquet-complete;
  \item $\Smyth (X)$ is compactly Choquet-complete;
  \item $\Smythz (X)$ is compactly Choquet-complete;
  \item $\Smyth (X)$ is convergence Choquet-complete;
  \item $\Smythz (X)$ is convergence Choquet-complete.
  \end{enumerate*}
\end{theorem}

\begin{remark}
  \label{rem:Q:conv:Chc}
  In particular, the implication $X$ convergence Choquet-complete
  $\limp$ $\Smyth (X)$ convergence Choquet-complete holds.  The
  converse implication fails: let $X$ be any compactly
  Choquet-complete space that is not convergence Choquet-complete,
  such as the one of Remark~\ref{rem:compact:conv}; then $\Smyth (X)$
  is convergence Choquet-complete, but $X$ is not.
\end{remark}

A $T_0$ space $X$ is second-countable if and only if $\Smyth (X)$ is
second-countable \cite[Proposition 4.1]{xu2021coincidence}.  We have
already mentioned that the quasi-Polish spaces are exactly the $T_0$
spaces that are second-countable and compactly Choquet-complete
\cite[Theorem~9.5]{DGJL-isdt19}.  With
Theorem~\ref{thm:Smyth:comp:Chc}, we obtain the following.
\begin{corollary}
  \label{corl:quasipolishsmyth}
  A space $X$ is quasi-Polish if and only if $\Smyth(X)$ is quasi-Polish.
\end{corollary}
This is a minor improvement over Theorem 4.5 of
\cite{de2019Commutativity}, which states the only if direction.

\section{Retracts, Quasi-Retracts and Proper Images}
\label{sec:retr}

A \emph{retraction} $r \colon X \to Y$ is a continuous map between
topological spaces such that there is continuous map
$s \colon Y \to X$ (the \emph{section}) with $r (s (y)) = y$ for every
$y \in Y$.  $Y$ is then a \emph{retract} of $X$.

The notion generalizes as follows.  In the context of spaces that are
not necessarily Hausdorff, it is appropriate to define a \emph{proper}
map as a closed perfect map $f \colon X \to Y$ between topological
spaces \cite[Definition~VI-6.20]{gierz03}, where $f$ is called
\emph{closed} if and only if $\da f [C]$ is closed for every closed
subset $C$ of $X$ \cite[paragraph after Lemma~V-5.19]{gierz03}, and
$f$ is \emph{perfect} if and only if $f$ is continuous and
$f^{-1} (Q)$ is compact saturated for every compact saturated subset
$Q$ of $Y$.

It is shown in \cite[Theorem~3.2]{JGL:qadj} that for a continuous map
$r \colon X \to Y$, $r$ is proper if and only if $r$ has a
\emph{quasi-adjoint} $\varsigma \colon Y \to \Smythz (X)$, namely a
continuous map $\varsigma$ from $Y$ to $\Smythz (X)$ such that:
\begin{enumerate}[label=(\alph*)]
\item $\ua y \supseteq \ua r [\varsigma (y)]$ for every $y \in Y$, and
\item $x \in \varsigma (r (x))$ for every $x \in X$.
\end{enumerate}
Then $\varsigma$ is uniquely determined by $\varsigma (y) \eqdef
r^{-1} (\ua y)$ for every $y \in Y$.

In particular, every retraction $r \colon X \to Y$ is proper: take
$\varsigma (y) \eqdef \ua s (y)$ for every $y \in Y$, where $s$ is the
associated section.  The proper \emph{surjective} maps $r$ are exactly
those such that condition~(a) can be reinforced to:
$\ua y = \ua r [\varsigma (y)]$ for every $y \in Y$
\cite[Remark~4.6]{JGL:qadj}, and were called \emph{quasi-retractions}
in \cite[Lemma 4.11]{goubault12}.  Accordingly, we will call
\emph{quasi-retract} of a space $X$ any image of $X$ under a
surjective proper map.  In that case, $\varsigma (y) = r^{-1} (\ua y)$
is non-empty for every $y \in Y$, so $\varsigma$ is a map from $Y$ to
$\Smyth (X)$, not just to $\Smythz (X)$.
\begin{lemma}
  \label{lemma:qretr:basic}
  Let $r \colon X \to Y$ be a proper surjective map, with
  quasi-adjoint $\varsigma \colon Y\to \Smyth (X)$.  For every open
  subset $V$ of $Y$,
  \[
    \varsigma^{-1}(\Box r^{-1}(V))=V.
  \]
\end{lemma}
\begin{proof}
  For every $y\in V$, $\ua y\subseteq V$, since $V$ is open hence
  saturated. Since $\ua y=\ua r[\varsigma(y)]$, we obtain that
  $\ua r[\varsigma(y)]\subseteq V$, so $r[\varsigma(y)]\subseteq V$,
  equivalently $\varsigma(y)\subseteq r^{-1}(V)$, namely
  $y \in \varsigma^{-1}(\Box r^{-1}(V))$. Conversely, if
  $\varsigma(y)\subseteq r^{-1}(V)$, then
  $r[\varsigma(y)]\subseteq V$, whence
  $\ua y=\ua r[\varsigma(y)]\subseteq V$, and therefore $y\in V$.
\end{proof}

\begin{theorem}
  \label{thm:quasi-retracts}
  The classes of Choquet-complete spaces and compactly
  Choquet-complete spaces are closed under quasi-retracts.
\end{theorem}
\begin{proof}
  Let $X$ be Choquet-complete, resp.\ compactly Choquet-complete.  Let
  $r \colon X \to Y$ be a surjective proper map, and let
  $\varsigma \colon Y\to \Smyth (X)$ be its quasi-adjoint.  By
  Proposition~\ref{prop:Chc:Q}, $\Smyth (X)$ is Choquet-complete,
  resp.\ convergence Choquet-complete, so there is a winning (resp.\
  compactly winning) strategy $\sigma$ for $\alpha$ on $\Smyth (X)$.
  We define a memoryful strategy $\mu$ for $\alpha$ on $Y$ as follows.
  The memory will be a list
  $\mathcal U^*_0, \cdots, \mathcal U^*_{n-1}$ of open subsets of
  $\Smyth (X)$.  We agree that $\mathcal U^*_{-1}$ stands for the
  whole of $\Smyth (X)$.  We define
  $(U_n, \mathcal U^*_n) \eqdef \mu (y_0, V_0, U_0, \cdots, U_{n-1},
  y_n, V_n; \mathcal U^*_0, \cdots, \mathcal U^*_{n-1})$ by:
  \begin{itemize}
  \item
    $\mathcal U^*_n \eqdef \sigma (\varsigma (y_0), \Box r^{-1} (V_0)
    \cap \mathcal U^*_{-1}, \mathcal U^*_0, \cdots, \mathcal
    U^*_{n-1}, \varsigma (y_n), \Box r^{-1} (V_n) \cap \mathcal
    U^*_{n-1})$ and $U_n \eqdef \varsigma^{-1} (\mathcal U^*_n)$,
    provided that
    $\varsigma (y_0), \Box r^{-1} (V_0) \cap \mathcal U^*_{-1},
    \mathcal U^*_0, \cdots, \mathcal U^*_{n-1}, \varsigma (y_n), \Box
    r^{-1} (V_n) \cap \mathcal U^*_{n-1}$ is an $\alpha$-history on
    $\Smyth (X)$;
  \item otherwise $U_n$ is an arbitrary open neighborhood of $y_n$
    included in $V_n$ and $\mathcal U^*_n$ is an arbitrary open subset
    of $\Smyth (X)$.
    % !!!
    % Q_0 = \varsigma (y_0)  [QX]
    % \mathcal V_0 = Box r^{-1} (V_0)  [OQX]
    % on obtient \mathcal U_0 = \sigma (Q_0, \mathcal V_0)  [OQX]
    % on répond U_0 = \varsigma^{-1} (\mathcal U_0)  [OY]
    % ensuite beta joue y_1, V_1 dans Y
    % Q_1 = \varsigma (y_1) [QX]
    % \mathcal V_1 = Box r^{-1} (V_1) [OQX]
  \end{itemize}
  The first case of the definition of $\mu$ is valid, namely
  $y_n \in U_n \subseteq V_n$: we have
  $\varsigma (y_n) \in \mathcal U^*_n \subseteq \Box r^{-1} (V_n)$, so
  $y_n \in \varsigma^{-1} (\mathcal U^*_n) = U_n$ and
  $U_n = \varsigma^{-1} (\mathcal U^*_n) \subseteq \varsigma^{-1}
  (\Box r^{-1} (V_n)) = V_n$ by Lemma~\ref{lemma:qretr:basic}.

  In order to show that $\mu$ is winning (resp.\ compactly winning) on
  $Y$, let $\tau$ be an arbitrary strategy for $\beta$ on $Y$.  Let
  $y_0, V_0, U_0, \cdots, y_n, V_n, U_n, \cdots$ be the $\mu$/$\tau$
  play on $Y$, with associated auxiliary data
  $\mathcal U^*_0, \cdots, \mathcal U^*_n, \cdots$.  We claim that:
  \[
    \varsigma (y_0), \Box {r^{-1} (V_0)} \cap \mathcal U^*_{-1},
    \mathcal U^*_0, \cdots,
    \varsigma (y_n), \Box {r^{-1} (V_n)} \cap \mathcal U^*_{n-1},
    \mathcal U^*_n, \cdots,
  \]
  is a $\sigma$-play.  In other words, we show that for every
  $n \in \nat$,
  $\varsigma (y_0), \Box {r^{-1} (V_0)} \cap \mathcal U^*_{-1}, \mathcal U^*_0, \cdots,
  \varsigma (y_n), \Box {r^{-1} (V_n)} \cap \mathcal U^*_{n-1}$ is an
  $\alpha$-history that is mapped to $\mathcal U^*_n$ by $\sigma$.
  We show this by induction on $n$, together with $\mathcal U_n =
  \varsigma^{-1} (\mathcal U^*_n)$.

  For every $n \in \nat$, it is clear that
  $\Box {r^{-1} (V_n)} \cap \mathcal U^*_{n-1} \subseteq \mathcal
  U^*_{n-1}$.  We verify that
  $\varsigma (y_n) \in \Box {r^{-1} (V_n)} \cap \mathcal U^*_{n-1}$.
  By definition of the $\mu$/$\tau$ play, $y_n \in V_n$, and
  $V_n = \varsigma^{-1} (\Box {r^{-1} (V_n)})$ by
  Lemma~\ref{lemma:qretr:basic}, so
  $\varsigma (y_n) \in \Box {r^{-1} (V_n)}$.  We have
  $\varsigma (y_n) \in \mathcal U^*_{n-1}$, either because $n=0$ and
  $\mathcal U^*_{-1} = \Smyth (X)$, or because $n \geq 1$,
  $y_n \in \mathcal U_{n-1}$ by definition of the $\mu$/$\tau$ play
  and $\mathcal U_{n-1} = \varsigma^{-1} (\mathcal U^*_{n-1})$ by
  induction hypothesis.

  When $n=0$,
  $\varsigma (y_0) \in \Box {r^{-1} (V_0)} \cap \mathcal U^*_{-1}$, so
  $\varsigma (y_0), \Box {r^{-1} (V_0)} \cap \mathcal U^*_{-1}$ is an
  $\alpha$-history.  When $n \geq 1$,
  $\varsigma (y_n) \in \Box {r^{-1} (V_n)} \cap \mathcal U^*_{n-1}$,
  and using the induction hypothesis, we obtain that
  $\varsigma (y_0), \Box {r^{-1} (V_0)} \cap \mathcal U^*_{-1},
  \mathcal U^*_0, \cdots, \varsigma (y_n), \Box {r^{-1} (V_n)} \cap
  \mathcal U^*_{n-1}$ is an $\alpha$-history.  By definition of $\mu$,
  its image under $\sigma$ is $\mathcal U^*_n$, and
  $U_n = \varsigma^{-1} (\mathcal U^*_n)$.

  Since $\sigma$ is winning,
  $\bigcap_{n \in \nat} (\Box {r^{-1} (V_n)} \cap \mathcal U^*_{n-1})$
  is non-empty.  Let $Q$ be in that intersection.  Since
  $Q \in \Smyth (X)$, $Q$ is itself non-empty, so let $x$ be an
  element of $Q$.  For every $n \in \nat$, $Q \subseteq r^{-1} (V_n)$,
  so $r (x) \in V_n$.  Therefore $\bigcap_{n \in \nat} V_n$ contains
  $r (x)$, hence is non-empty.

  If $\sigma$ is convergent winning, then
  ${(\Box {r^{-1} (V_n)} \cap \mathcal U^*_{n-1})}_{n \in \nat}$, and
  also ${(\mathcal U^*_n)}_{n \in \nat}$, is a base of open
  neighborhoods of a point $Q_\infty$ in $\Smyth (X)$.  For every
  $n \in \nat$,
  $Q_\infty \in \Box {r^{-1} (V_n)} \cap \mathcal U^*_{n-1} \subseteq
  \Box {r^{-1} (V_n)}$, so $Q_\infty \subseteq r^{-1} (V_n)$.  It
  follows that
  $Q_\infty \subseteq r^{-1} (V_{n+1}) \subseteq r^{-1} (U_n)$.  Let
  $Q'_\infty \eqdef \ua r [Q_\infty]$: $Q'_\infty$ is non-empty,
  compact saturated in $Y$, and $Q'_\infty \subseteq U_n$ for every
  $n \in \nat$.  We claim that ${(U_n)}_{n \in \nat}$ is a base of
  open neighborhoods of $Q'_\infty$ in $Y$.  For every open
  neighborhood $W$ of $Q'_\infty$ in $Y$, we have
  $Q'_\infty = \ua r [Q_\infty] \subseteq W$, so
  $Q_\infty \subseteq r^{-1} (W)$, namely
  $Q_\infty \in \Box {r^{-1} (W)}$.  Since
  ${(\mathcal U'_n)}_{n \in \nat}$ is a base of open neighborhoods of
  $Q_\infty$, there is an $n \in \nat$ such that
  $\mathcal U^*_n \subseteq \Box {r^{-1} (W)}$.  Then
  $\mathcal U_n = \varsigma^{-1} (\mathcal U^*_n) \subseteq
  \varsigma^{-1} (\Box {r^{-1} (W)}) = W$, by
  Lemma~\ref{lemma:qretr:basic}.  Therefore $\mu$ is compactly
  winning.
\end{proof}

The following example shows that Theorem~\ref{thm:quasi-retracts} does
not extend to convergence Choquet-completeness.  We also deal with
quotients en passant.

\begin{example}
  \label{ex:quasi-retracts-not-convergence}
  The class of convergence Choquet-complete spaces is not closed under
  quasi-retracts, nor under topological quotients.  Indeed, let
  $\omega_1$ be the first uncountable ordinal, $L \eqdef \omega_1+1$
  with the usual ordering on ordinals.  We give $L$ the Scott
  topology, and we form the coproduct $X \eqdef L \coprod L$ of two
  copies of $L$.  Then $X$ is convergence Choquet-complete.  Let
  $\equiv$ be the equivalence relation that equates $(0, \omega_1)$
  and $(1, \omega_1)$, and nothing else.  We form the quotient
  $Y \eqdef X / \equiv$.  Then the quotient map $q \colon X \to Y$ is
  proper and surjective, but $Y$ is not convergence Choquet-complete.
\end{example}
\begin{proof}
  The points of $L$ are the ordinals $\xi\leq\omega_1$, and $\omega_1$
  is the largest point of $L$.  Given any non-empty closed subset $C$
  of $L$, $C$ is directed since totally ordered, hence has a largest
  element.  This shows that the closed subsets of $L$ are the empty
  set and the sets $[0, \gamma]$ with $\gamma \in L$.  Hence its open
  subsets are $L$ and the sets $(\gamma, \omega_1]$, $\gamma \in L$;
  in other words, its non-empty open subsets are the sets
  $[\gamma^+, \omega_1]$, where $\gamma^*$ is a non-limit (i.e., $0$
  or a successor $\gamma+1$) ordinal strictly less than $\omega_1$.

  We claim that $L$ is convergence Choquet-complete.  Let $\alpha$ use
  the strategy $\sigma$ which replies to each move $\xi_n,V_n$ of
  $\beta$ by $U_n \eqdef V_n$. Along any $\sigma$-play, the open sets
  $U_n$ form a decreasing sequence of non-empty Scott-open subsets
  $[\gamma_n^+, \omega_1]$ of $L$.  We must have
  $\gamma_0^+ \leq \cdots \leq \gamma_n^+ \leq \cdots$, and we let
  $\lambda$ be their supremum.  Then
  $\bigcap_{n \in \nat} U_n = [\lambda, \omega_1]$.
  % Each $\gamma_n^+$
  % is strictly less than $\omega_1$, hence is countable.  Since
  % $\lambda$ is the supremum of countably many countable ordinals, it
  % is itself countable.
  For every open neighborhood $[\gamma^+, \omega_1]$ of $\lambda$ in
  $L$, where $\gamma^+$ is a non-limit ordinal, we have
  $\gamma^+ \leq \lambda$.  We claim that $\gamma^+ \leq \gamma_n^+$
  for some $n \in \nat$.  Otherwise we would have
  $\gamma_n^+ < \gamma^+$ for every $n \in \nat$.  In particular,
  $\gamma^+$ would have to be a successor ordinal $\gamma+1$, and
  $\gamma_n^+ \leq \gamma$ for every $n \in \nat$, so
  $\lambda \leq \gamma$, which would contradict
  $\gamma^+ \leq \lambda$.  Now that we know that
  $\gamma^+ \leq \gamma_n^+$ for some $n \in \nat$, we obtain that
  $U_n = [\gamma_n^+, \omega_1]$ is included in
  $[\gamma^+, \omega_1]$.  Therefore ${(U_n)}_{n \in \nat}$ is a base
  of open neighborhoods of $\lambda$, showing that $L$ is convergence
  Choquet-complete.

  We write the points of $X$ as $(i,\xi)$, where $i\in\{0,1\}$ and
  $\xi\leq\omega_1$. $X$ is convergence Choquet-complete by
  Corollary~\ref{corl:coprod}.

  Let us write $\ast$ to the $\equiv$-equivalence class
  $\{(0, \omega_1), (1, \omega_1)\}$.  We see $Y$ as the (disjoint)
  union of the two \emph{branches} $\{0\} \times \omega_1$ and
  $\{1\} \times \omega_1$, plus $\{\ast\}$.  The open subsets of $Y$
  are the subsets $V$ of $Y$ such that $q^{-1} (V)$ is open in $X$.
  The non-empty open subsets $V$ of $Y$ must be such that $q^{-1} (V)$
  is non-empty, hence must contain $(0, \omega_1)$ or $(1, \omega_1)$.
  Then $V$ must contain $\ast$, so $q^{-1} (V)$ must contain both
  $(0, \omega_1)$ and $(1, \omega_1)$, and must therefore be of the
  form
  $(\{0\} \times [\gamma^+, \omega_1]) \cup (\{1\} \times [\delta^+,
  \omega_1])$ for some non-limit ordinals
  $\gamma^+, \delta^+ < \omega_1$.  It follows the non-empty open
  subsets of $Y$ are the sets
  $V_{\gamma^+, \delta^+} \eqdef (\{0\} \times [\gamma^+, \omega_1))
  \cup (\{1\} \times [\delta^+, \omega_1)) \cup \{\ast\}$, where
  $\gamma^+$ and $\delta^+$ range over the non-limit ordinals strictly
  less than $\omega_1$.  In particular, the specialization ordering of
  $Y$ is given by $y \leq y'$ if and only if $y' = \ast$, or
  $y=(i, \xi)$, $y'=(i', \xi')$, $i=i'$ and $\xi \leq \xi'$.

  It is easy to see that $Y$ is not convergence Choquet-complete.  In
  any play $x_0, V_0, U_0, \cdots, x_n, V_n, \allowbreak U_n, \cdots$
  of the strong Choquet game on $Y$, each $V_n$ will be of the form
  $V_{\gamma_n^+, \delta_n^+}$ where
  $\gamma_n^+, \delta_n^+ < \omega_1$ form non-increasing sequences
  non-limit ordinals.  Let
  $\lambda \eqdef \sup_{n \in \nat} \gamma_n^+$ and
  $\mu \eqdef \sup_{n \in \nat} \delta_n^+$.  Since each $\gamma_n^+$
  is strictly less than $\omega_1$, hence countable, and since
  $\lambda$ is the supremum of countably many countable ordinals,
  $\lambda$ is a countable ordinal, so $\lambda < \omega_1$.
  Similarly, $\mu < \omega_1$.  Then
  $\bigcap_{n \in \nat} V_n = (\{0\} \times [\lambda, \omega_1)) \cup
  (\{1\} \times [\mu, \omega_1)) \cup \{\ast\}$.
  $\bigcap_{n \in \nat} V_n$ is compact saturated and non-empty, being
  the upward closure of two points, $(0, \lambda)$ and $(1, \nu)$;
  this is as predicted by Theorem~\ref{thm:quasi-retracts}.  But it
  cannot be written as the upward closure of one point, so $Y$ is not
  convergence Choquet-complete.

  Finally we claim that the quotient map $q$ is proper.  The
  specialization ordering of $X$ is the coproduct ordering:
  $(i, \xi) \leq (j, \eta)$ if and only if $i=j$ and $\xi \leq \eta$.
  $X$ is well-founded, so every upper subset of $Y$ is the upward
  closure of its minimal points.  There can be none, one of the form
  $(0, \xi)$, one of the form $(1, \eta)$, or both.  In particular,
  every upper subset of $X$ is the upward closure of at most two
  points, and is therefore compact.  For every compact saturated
  subset $Q$ of $Y$, $q^{-1} (Q)$ is upper since $q$ is continuous
  hence monotonic with respect to the specialization orderings.  We
  have just seen that this implies that $q^{-1} (Q)$ is compact.
  Therefore $q$ is perfect.  It remains to see that $q$ is closed.
  Given any closed subset $C$ of $X$, $C$ can be empty, of the form
  $\{0\} \times [0, \gamma]$ or $\{1\} \times [0, \delta]$ or a union
  of the latter two, where $\gamma, \delta \in L$.  In order to see
  that $\da q [C]$ is closed in $Y$, and since the operator
  $\da q [\_]$ commutes with unions, it is enough to check this for
  closed sets $C$ of the second or third form.  We only deal with the
  second form $\{0\} \times [0, \gamma]$, as the third form
  $\{1\} \times [0, \delta]$ is similar: letting
  $C \eqdef \{0\} \times [0, \gamma]$, $\da q [C]$ is equal to
  $\{0\} \times [0, \gamma]$ if $\gamma < \omega_1$, to the whole of
  $Y$ if $\gamma = \omega_1$.
\end{proof}

The following is proved in a very similar way as
Theorem~\ref{thm:quasi-retracts}, hence we go faster.
\begin{theorem}
  \label{thm:retract}
  The classes of Choquet-complete spaces, compactly Choquet-complete
  spaces and convergence Choquet-complete spaces are closed under retracts.
\end{theorem}
\begin{proof}
  Since retracts are quasi-retracts, two of the three claims follow
  from Theorem~\ref{thm:quasi-retracts}; they could also be proved by
  the construction to come.  Let $X$ be convergence Choquet-complete,
  with convergent winning strategy $\sigma$ for $\alpha$ and
  $r \colon X \to Y$ be a retraction with section $s \colon Y \to X$.
  Let $U^*_{-1} \eqdef X$.  We define
  $\mu (y_0, V_0, U_0, \cdots, U_{n-1}, y_n, V_n; U^*_0, \cdots,
  U^*_{n-1})$ as $(U_n, U^*_n)$ where
  $U^*_n \eqdef \sigma (s (y_0), r^{-1} (V_0) \cap U^*_{-1}, U^*_0,
  \cdots, U^*_{n-1}, s (y_n), r^{-1} (V_n) \cap U^*_{n-1})$ if the
  argument of $\sigma$ is an $\alpha$-history on $\Smyth (X)$.  Given
  any strategy $\tau$ for $\beta$ on $Y$, we form the $\mu$/$\tau$
  play $y_0, V_0, U_0, \cdots, y_n, V_n, U_n, \cdots$ on $Y$, and
  then:
  \[
    s (y_0), r^{-1} (V_0) \cap  U^*_{-1},
    U^*_0, \cdots,
    s (y_n), r^{-1} (V_n) \cap U^*_{n-1},
    U^*_n, \cdots,
  \]
  is a $\sigma$-play and $U_n = s^{-1} (U^*_n)$ for every
  $n \in \nat$.  Since $\sigma$ is convergent winning,
  ${(r^{-1} (V_n) \cap U^*_{n-1})}_{n \in \nat}$, and also
  ${(U^*_n)}_{n \in \nat}$, is a base of open neighborhoods of some
  point $x_\infty$ in $X$.  For every $n \in \nat$,
  $x_\infty \in r^{-1} (V_n) \cap U^*_{n-1} \subseteq r^{-1} (V_n)$,
  so $r (x_\infty) \in V_n$.  In particular,
  $y_\infty \eqdef r (x_\infty)$ is in every $V_{n+1}$, hence in every
  $U_n$.  We claim that ${(U_n)}_{n \in \nat}$ is a base of open
  neighborhoods of $y_\infty$ in $Y$.  For every open neighborhood $W$
  of $y_\infty$ in $Y$, we have $y_\infty = r (x_\infty) \in W$, so
  $x_\infty \in r^{-1} (W)$.  Since ${(U^*_n)}_{n \in \nat}$ is a base
  of open neighborhoods of $x_\infty$, there is an $n \in \nat$ such
  that $U^*_n \subseteq r^{-1} (W)$.  Then
  $U_n = s^{-1} (U^*_n) \subseteq s^{-1} (r^{-1} (W)) = W$, since
  $r \circ s = \mathrm{id}_Y$.  Therefore $\mu$ is convergent winning.
\end{proof}

We have briefly touched upon the question of quotients in
Example~\ref{ex:quasi-retracts-not-convergence}, and we return to it.
\begin{example}
  \label{exa:quotients-not-compactly}
  The class of compactly Choquet-complete spaces is not closed under
  quotients.  Let $L \eqdef \omega_1+1$ with its usual ordering the
  Scott topology, and let $X \eqdef \coprod_{n \in \nat} L$ be the
  coproduct of infinitely many copies of $L$.  Let $\equiv$ be the
  equivalence relation that equates all the points $(n, \omega_1)$,
  $n \in \nat$, and nothing else.  $X$ is convergence
  Choquet-complete, but its quotient $Y \eqdef X / \equiv$ is not
  compactly Choquet-complete.  (Up to the use of $\omega_1$ instead of
  $\omega$, $Y$ is an example due to Xu, Shen, Xi and Zhao
  \cite[Example 4.8]{xu-shen-xi-zhao-2020}, which was rediscovered
  independently by Chen, Kou and Lyu \cite[Example~4.9]{CKL:Hoare} and
  by Hertling \cite[Example 4.7]{Hertling:sup}.)
\end{example}
\begin{proof}
  As in Example~\ref{ex:quasi-retracts-not-convergence}, $L$ is
  convergence Choquet-complete, so $X$ is, too, by
  Corollary~\ref{corl:coprod}.  The open subsets of $X$ that contain
  every point $(n, \omega_1)$, $n \in \nat$ are exactly the sets
  $O_f \eqdef \{(n , \xi) \in \nat \times L \mid f (n) \leq \xi\}$,
  where $f$ ranges over the set $F$ of functions from $\nat$ to the
  set of non-limit ordinals strictly less than $\omega_1$.  Let us
  write $\ast$ for the equivalence class
  $\{(n, \omega_1) \mid n \in \nat\}$ in $Y$, let $q \colon X \to Y$
  be the quotient map, and let us equate $Y$ with
  $\{\ast\} \cup \bigcup_{n \in \nat} \{n\} \times \omega_1$.  The
  non-empty open subsets of $Y$, or equivalently the open subsets of
  $Y$ that contain $\ast$, are the images
  $q [O_f] = \{\ast\} \cup \{(n , \xi) \in \nat \times \omega_1 \mid f
  (n) \leq \xi\}$, where $f \in F$.  It follows in particular that the
  specialization ordering on $Y$ is given by $y \leq y'$ if and only
  if $y'=\ast$ or $y$ is of the form $(n,\xi)$, $y'$ is of the form
  $(n',\xi')$, $n=n'$ and $\xi \leq \xi'$.

  We claim that the compact saturated subsets of $Y$ are the upward
  closures of finitely many points.  Given a saturated subset $Q$ of
  $Y$, let
  $N \eqdef \{n \in \nat \mid \exists \xi < \omega_1, (n, \xi) \in
  Q\}$.  For every $n \in N$, there is a least ordinal
  $\xi_n < \omega_1$ such that $(n, \xi_n) \in Q$ since $L$ is
  well-founded, and then $Q = \ua \{(n, \xi_n) \mid n \in \nat\}$ if
  $N \neq \emptyset$, otherwise $Q = \{\ast\}$ or $Q$ is empty.  Let
  us assume that $N$ is infinite.  For every $n$, let $f_n$ map every
  $m \in N \diff \{n\}$ to $\xi_m+1$, $n$ to $\xi_n$, and every
  $m \in \nat \diff N$ to an arbitrary ordinal, say $0$.  Then
  ${(O_{f_n)})}_{n \in N}$ is an open cover of $Q$ that has no proper
  subcover, in particular no finite subcover.  In particular $Q$ is
  not compact, which proves our claim.

  In any play $y_0, V_0, U_0, \cdots, y_n, V_n, U_n, \cdots$ on $Y$,
  the sets $V_n$ form a non-increasing sequence of non-empty open
  subsets, necessarily of the form $q [O_{f_n}]$ for certain functions
  $f_n \in F$, and $f_0 \leq f_1 \leq \cdots \leq f_n \leq \cdots$.
  Since there are only countably many such functions, the function
  $f_\infty$ defined by
  $f_\infty (m) \eqdef \sup_{n \in \nat} f_n (m)$ for each
  $m \in \nat$ takes its values in $\omega_1$.  Then
  $\bigcap_{n \in \nat} V_n = \{\ast\} \cup \{(m, \xi) \mid m \in
  \nat, f_\infty (m) \leq \xi\}$, and we have just seen that such a
  set cannot be compact in $Y$.  Therefore $Y$ is not compactly
  Choquet-complete.
\end{proof}
% The following
% example shows that quotients of compactly Choquet-complete spaces may
% fail to be compactly Choquet-

% Fact~\ref{fact:iso} is an immediate special case of Theorem~\ref{thm:retract}.
% The following is an immediate consequence, since homeomorphisms are
% retractions.  The result was probably obvious from the start, but
% deserves being mentioned.
% \begin{corollary}
%   \label{corl:iso}
%   Given two homeomorphic topological spaces, if one is (plainly,
%   resp.\ compactly, resp.\ convergence) Choquet-complete, then so is
%   the other one.
% \end{corollary}

\section{The Hoare Hyperspace}
\label{sec:hoare}

We turn to the Hoare hyperspace $\Hoare (X)$ of non-empty closed
subsets of a (compactly, convergence, plainly) Choquet-complete space
$X$.

We will extend the notation $\Diamond U$ to cases where $U$ is not
necessarily open.  We keep the same definition: for every subset $U$
of $X$,
$\Diamond U \eqdef \{C \in \Hoare (X) \mid C \cap U \neq \emptyset\}$.
We will use this when $U$ is saturated, typically open or compact
saturated, for example in the following lemma.
% We write $\cl (A)$ for
% the closure of a subset $A$ of a space $X$.
\begin{lemma}
  \label{lemma:H:Dia:cap}
  Let $X$ be a topological space.  For every subset $A$ (resp.\
  non-empty subset) of $X$, $\bigcap_{x \in A} \Diamond {\ua x}$ is
  the upward closure of the point $cl (A)$ in $\Hoarez (X)$ (resp.\
  $\Hoare (X)$).
\end{lemma}
\begin{proof}
  Let $C \in \Hoarez (X)$ (resp.\ $\Hoare (X)$) be in the upward
  closure of $\cl (A)$, namely $\cl (A) \subseteq C$.  For every
  $x \in A$, $x$ is in $C$ and in $\ua x$, showing that
  $C \in \Diamond {\ua x}$.  Hence
  $C \in \bigcap_{x \in A} \Diamond {\ua x}$.  Conversely, if
  $C \in \bigcap_{x \in A} \Diamond {\ua x}$, then for every
  $x \in A$, there is a point $y \in C$ such that $x \leq y$.  But $C$
  is closed hence lower, so $x$ itself is in $C$.  This shows that
  $A \subseteq C$, hence $\cl (A) \subseteq C$, since $C$ is closed.
\end{proof}

Our most useful lemma is the following.
\begin{lemma}
  \label{lem:hoare-basic-inclusion}
  Let
  $X$ be a topological space, ${(U_i)}_{i \in I}$ be a family of open
  subsets of $X$ and ${(V_j)}_{j \in J}$ be a family of subsets of $X$.
  % subsets of a topological space $X$, and let us assume that one of
  % the following conditions is satisfied:
  % \begin{enumerate*}[label=(\alph*)]
  % \item every $U_i$ is open, or
  % \item every $U_i$ is saturated and $J$ is finite.
  % \end{enumerate*}
  Then
  $\bigcap_{j \in J} \Diamond V_j \subseteq \bigcap_{i \in I} \Diamond
  U_i$ if and only if for every $i \in I$, there exists a $j \in J$
  such that $V_j \subseteq U_i$.
  % Given any two finite lists $U_1, \cdots, U_m$ and $V_1, \cdots, V_n$
  % of subsets of a topological space $X$, with $m, n \in \nat$ and
  % $U_1, \cdots, U_m$ saturated,
  % $\bigcap_{j=1}^n \Diamond V_j \subseteq \bigcap_{i=1}^m \Diamond
  % U_i$ if and only if for every $i\in\{1,\cdots,m\}$ there exists
  % $j\in\{1,\cdots,n\}$ such that $V_j\subseteq U_i$.
\end{lemma}
\begin{proof}
  If.  For every $C \in \bigcap_{j \in J} \Diamond V_j$, for every
  $i \in I$, by assumption $V_j \subseteq U_i$ for some $j \in J$.
  Since $C$ intersects $V_j$, it intersects $U_i$.  Therefore
  $C \in \bigcap_{i \in I} \Diamond U_i$.

  Only if.  Let us assume, by contraposition, that there is an
  $i \in I$ such that for every $j \in J$, $V_j \not\subseteq U_i$.
  Let us pick $x_j$ from $V_j \diff U_i$ for each $j \in J$, and let
  $C$ be the closure of $\{x_j \mid j \in J\}$.  Then
  $C \in \bigcap_{j \in J} \Diamond V_j$.  We now use the fact that an
  open set intersects the closure of a set $A$ if and only if it
  intersects $A$.  Hence, if $C \in \Diamond {U_i}$, then $U_i$ would
  intersect $\{x_j \mid j \in J\}$, which is impossible by definition
  of $x_j$.  Therefore $C \not\in \bigcap_{i \in I} \Diamond U_i$, so
  $\bigcap_{j \in J} \Diamond V_j \not\subseteq \bigcap_{i \in I}
  \Diamond U_i$.
\end{proof}
% This lemma is implicit in \cite[Lemma 5.2]{GLK-mscs10}, where
% it is shown that the collection $L \eqdef \{\Diamond U \mid U \in
% \Open X\}$ is a $\cap$-irredundant $\cup$-semilattice.
% That $L$ is a $\cup$-semilattice means that it is closed under finite
% unions, and this follows from the fact that $\Diamond$ commutes with
% finite, and in fact with arbitrary unions.  That $L$ is
% $\cap$-irredundant means that no element of $L$ can be written as a
% finite union of strictly smaller elements of $L$.  And indeed, if
% $\Diamond U$ can be written as $\bigcup_{i=1}^m \Diamond {U_i}$, then
% Lemma~\ref{lem:hoare-basic-inclusion} implies that

\begin{lemma}
  \label{lemma:H:base}
  For every topological space $X$, a base of open subsets of $\Hoare
  (X)$ is given by the finite intersections $\bigcap_{i=1}^m \Diamond
  {U_i}$ where $m \geq 1$ and each $U_i$ is open in $X$.
\end{lemma}
\begin{proof}
  That finite intersections of subbasic open sets form a base is
  trivial.  The important point of the lemma is the requirement that
  $m \geq 1$.  If $m=0$, then the finite intersection
  $\bigcap_{i=1}^m \Diamond {U_i}$ is the whole of $\Hoare (X)$, which
  we can rewrite as $\Diamond X$.  This is because every element $C$
  of $\Hoare (X)$ is non-empty by definition, hence intersects $X$,
  namely belongs to $\Diamond X$.
\end{proof}

\begin{lemma}
  \label{lemma:H:base:Q}
  For every topological space $X$, for every compact subset
  $\mathcal Q$ of $\Hoare (X)$, every open neighborhood $\mathcal W$
  of $\mathcal Q$ in $\Hoare (X)$ contains a finite intersection
  $\bigcap_{i=1}^m \Diamond {U_i}$ that contains $\mathcal Q$, where
  $m \geq 1$ and each $U_i$ is open in $X$.
\end{lemma}
\begin{proof}
  For each $C \in \mathcal Q$, there is a finite intersection
  $\bigcap_{i \in I_C} \Diamond {U_{C,i}}$ such that
  $C \in \bigcap_{i \in I_C} \Diamond {U_{C,i}} \subseteq \mathcal W$,
  where $I_C$ is finite and non-empty and each $U_{C, i}$ is open in
  $X$, by Lemma~\ref{lemma:H:base}.  Since $\mathcal Q$ is compact,
  finitely many cover $\mathcal Q$.  In other words, there is a finite
  subset $\mathcal E$ of $\mathcal Q$ such that
  $\mathcal Q \subseteq \bigcup_{C \in \mathcal E} \bigcap_{i \in I_C}
  \Diamond {U_{C,i}}$ ($\subseteq \mathcal W$).  Now
  $\bigcup_{C \in \mathcal E} \bigcap_{i \in I_C} \Diamond {U_{C,i}} =
  \bigcap_f \bigcup_{C \in \mathcal E} \Diamond U_{C,f(C)}$, where $f$
  ranges over the set $\mathcal F$ of choice functions mapping each
  $C \in \mathcal E$ to an index in $I_C$; and
  $\bigcup_{C \in \mathcal E} \Diamond U_{C,f(C)} = \Diamond
  {\bigcup_{C \in \mathcal E}} U_{C,f(C)}$.  This expresses
  $\bigcup_{C \in \mathcal E} \bigcap_{i \in I_C} \Diamond {U_{C,i}}$
  as a finite intersection of the required form
  $\bigcap_{i=1}^m \Diamond {U_i}$, except that $m$ may be equal to
  $0$.  If so, we add a term $\Diamond X$ to the intersection, as in
  the proof of Lemma~\ref{lemma:H:base}.
\end{proof}

% We now observe that $\Diamond Q$ is compact saturated in $\Hoare (X)$,
% and in $\Hoarez (X)$, for every compact saturated subset $Q$ of $X$.
% In fact, any intersection of a non-empty family of such sets is
% compact saturated.
\begin{lemma}
  \label{lemma:H:diaQ}
  Let $X$ be a topological space.  For every family
  ${(Q_j)}_{j \in J}$ of compact saturated subsets,
  $\bigcap_{j \in J} \Diamond {Q_j}$ is a compact saturated subset of
  $\Hoarez (X)$.  If $J$ is non-empty, it is compact saturated in
  $\Hoare (X)$.
\end{lemma}
\begin{proof}
  We start with $\Hoarez (X)$.  The set
  $\bigcap_{j \in J} \Diamond {Q_j}$ is clearly saturated in
  $\Hoarez (X)$, namely upper with respect to inclusion.  We use
  Alexander's subbase lemma in order to show compactness.  Let
  ${(\Diamond U_i)}_{i \in I}$ be a cover of
  $\bigcap_{j \in J} \Diamond {Q_j}$ by subbasic open sets.  Let $C_0$
  be the complement of $\bigcup_{i \in I} U_i$.  $C_0$ is a closed
  set, hence an element of $\Hoarez (X)$.  $C_0$ is not in
  $\bigcup_{i \in I} \Diamond {U_i}$, so $C_0$ is not in
  $\bigcap_{j \in J} \Diamond {Q_j}$ either.  Hence $C_0$ does not
  intersect $Q_j$ for some $j \in J$.  This $Q_j$ must then be
  included in the complement of $C_0$, which is
  $\bigcup_{i \in I} U_i$.  Since $Q_j$ is compact, there is a finite
  subset $I'$ of $I$ such that $Q_j \subseteq \bigcup_{i \in I'} U_i$.
  Every element $C$ of $\bigcap_{j \in J} \Diamond {Q_j}$ intersects
  $Q_j$, hence $U_i$ for some $i \in I'$.  Therefore
  $\bigcap_{j \in J} \Diamond {Q_j} \subseteq \bigcup_{i \in I'}
  \Diamond {U_i}$.

  In the case of $\Hoare (X)$, we assume $J$ non-empty, and therefore
  we can pick an index $j_0 \in J$.  The closed sets $C$ in
  $\bigcap_{j \in J} \Diamond {Q_j}$ intersect $Q_{j_0}$, in
  particular they are non-empty.  This shows that
  $\bigcap_{j \in J} \Diamond {Q_j}$ is a subset of $\Hoare (X)$.
  % $\bigcap_{j=1}^n \Diamond {Q_j}$ must intersect $Q_1$, and in
  % particular be non-empty.  Hence $\bigcap_{j=1}^n \Diamond {Q_j}$ is
  % a subset of $\HV X$.
  Since compactness is an absolute property, and we already know that
  $\bigcap_{j \in J} \Diamond {Q_j}$ is compact in $\Hoarez (X)$, it
  is compact in $\Hoare (X)$ as well.  It is clear that
  $\bigcap_{j \in J} \Diamond {Q_j}$ is saturated in $\Hoare (X)$.
\end{proof}

% \begin{lemma}
%   \label{lemma:H:diaQ:wf}
%   Let $X$ be a topological space.  For every family
%   ${(Q_j)}_{j \in J}$ of compact saturated subsets and every open
%   neighborhood $\mathcal U$ of $\bigcap_{j \in J} \Diamond {Q_j}$ in
%   $\Hoarez (X)$ (resp.\ $\Hoare (X)$), there is a finite subset $J'$
%   of $J$ such that
%   $\bigcap_{j \in J'} \Diamond {Q_j} \subseteq \mathcal U$.
% \end{lemma}
% \begin{proof}
%   $\Hoarez (X)$ and $\Hoare (X)$ are sober because every poset in
%   which every non-empty family has a supremum is sober in its upper
%   topology \cite[Proposition~1.7]{schalk93a}, and the lower Vietoris
%   topology coincides with the upper topology.  Hence $\Hoarez (X)$ and
%   $\Hoare (X)$ are well-filtered, and the conclusion follows from the
%   fact that each $\Diamond {Q_j}$ is compact saturated in $\Hoare (X)$
%   by Lemma~\ref{lemma:H:diaQ}.  The following alternative argument is
%   equally short, and elementary.  Using Lemma~\ref{lemma:H:base},
%   there is a basic open set $\bigcap_{i=1}^m \Diamond {U_i}$, with
%   $m \geq 1$ and $U_i$ open in $X$, that is included in $\mathcal U$
%   and contains $\bigcap_{j \in J} \Diamond {Q_j}$.  By
%   Lemma~\ref{lem:hoare-basic-inclusion}, for every
%   $i \in \{1, \cdots, m\}$, there is an index $j_i \in J$ such that
%   $Q_j \subseteq U_i$.  Let $J' \eqdef \{j_1, \cdots, j_m\}$.  Then
%   $\bigcap_{j \in J'} \Diamond {Q_j} \subseteq \bigcap_{i=1}^m
%   \Diamond {U_i}$ by Lemma~\ref{lem:hoare-basic-inclusion}, whence the
%   claim.
% \end{proof}

Contrarily to the case of Smyth hyperspaces, the important properties
we will need of trees is not finite branching, rather leaflessness.
We call a tree $\mathcal T$ \emph{leafless} if and only if it has no
leaf, equivalently if and only if every vertex has at least one
successor.  All the branches in a leafless tree are infinite, and in
particular every leafless tree is infinite.

\begin{theorem}
  \label{thm:Chc:H}
  For every (plainly, resp.\ compactly, resp.\ convergence)
  Choquet-complete space $X$, so is $\Hoare (X)$.
\end{theorem}
\begin{proof}
  If $X$ is empty, then so is $\Hoare (X)$, and then the claim is
  trivial.  We will therefore assume $X$ non-empty.
  
  Let $\sigma$ be a winning strategy for $\alpha$ on $X$.  We define a
  memoryful strategy $\mu$ for $\alpha$ on $\Hoare (X)$ as follows.
  The auxiliary data will consist of a list
  $F^*_0, F^*_1, \cdots, F^*_{n-1}$ where each $F^*_i$ is a non-empty
  finite set of $\beta$-histories at round $i$ on $X$.  Contrarily to
  the case of the Smyth hyperspace, the histories in each $F^*_i$ will
  not all be at round $i$, namely of length $3i+3$, rather of lengths
  among $\{3, 6, \cdots, 3i+3\}$.  For every $\alpha$-history
  $C_0, \mathcal V_0, \mathcal U_0, \cdots, \mathcal U_{n-1}, C_n,
  \mathcal V_n$ on $\Hoare (X)$, since $C_n \in \mathcal V_n$, there
  is a basic open set $\bigcap_{j=1}^{m_n} \Diamond {V_{nj}}$, with
  $m_n \geq 1$ by Lemma~\ref{lemma:H:base}, that contains $C_n$ as a
  point and is included in $\mathcal V_n$.  (We pick one such finite
  intersection using the Axiom of Choice.)  Then, using the fact that
  $C_n \in \Diamond {V_{nj}}$ for every $j \in \{1, \cdots, m_n\}$, we
  pick a point $x_{nj}$ in $C_n \cap V_{nj}$ for each $j$, and:
  \begin{itemize}
  \item If $n=0$, then each pair $x_{0j}, V_{0j}$ is a
    $\alpha$-history, and we let
    $U_{0j} \eqdef \sigma (x_{0j}, V_{0j})$.  Then
    $x_{0j}, V_{0j}, U_{0j}$ is a $\beta$-history, we let:
    \begin{align*}
      F^*_0 & \eqdef \{x_{0j}, V_{0j}, U_{0j} \mid 1\leq j\leq m_0\} \\
      \mathcal U_0 & \eqdef \bigcap_{j=1}^{m_0} \Diamond {U_{0j}},
    \end{align*}
    and we define $\mu (C_0, \mathcal V_0; )$ as $(\mathcal U_0,
    F^*_0)$.  This is legal: $C_0 \in \mathcal U_0$ since $C_0$
    intersects every $U_{0j}$ at $x_{0j}$, and $\mathcal U_0 \subseteq
    \mathcal V_0$ because $U_{0j} \subseteq V_{0j}$ for every $j$.
  \item If $n \geq 1$ and
    $\mathcal U_{n-1} = \bigcap_{\beta \in F^*_{n-1}} \Diamond \last
    (\beta)$, then since
    $\bigcap_{j=1}^{m_n} \Diamond {V_{nj}} \subseteq \mathcal V_n
    \subseteq \mathcal U_{n-1} = \bigcap_{\beta \in F^*_{n-1}} \Diamond
    \last (\beta)$, Lemma~\ref{lem:hoare-basic-inclusion} tells us
    that for every $\beta \in F^*_{n-1}$, there is a
    $j \in \{1, \cdots, m_n\}$ such that
    $V_{nj} \subseteq \last (\beta)$.  For each $\beta \in F^*_{n-1}$,
    we pick one such $j$, which we call $j_\beta$.  Let
    $J_n \eqdef \{j_\beta \mid \beta \in F^*_{n-1}\}$.  By
    definition, $J_n \subseteq \{1, \cdots, m_n\}$, but the
    inclusion may be strict.  Let $\overline J_n$ be its
    complement $\{1, \cdots, m_n\} \diff J_n$.  For every
    $j \in \overline J_n$, the pair $x_{nj}, V_{nj}$ is a
    $\alpha$-history, and we let
    $U_{nj} \eqdef \sigma (x_{nj}, V_{nj})$: we start a new
    $\beta$-history $x_{nj}, V_{nj}, U_{nj}$ from scratch in this
    situation, as in the $n=0$ case.  For every $\beta \in F^*_{n-1}$,
    adding $x_{nj_\beta}, V_{nj_\beta}$ to the end of $\beta$ yields
    an $\alpha$-history $\beta, x_{nj_\beta}, V_{nj_\beta}$.  We let
    $U_{nj_\beta} \eqdef \sigma (\beta, x_{nj_\beta}, V_{nj_\beta})$,
    so that $x_{nj_\beta} \in U_{nj_\beta} \subseteq V_{nj_\beta}$.
    Then adding $U_{nj_\beta}$ to the end of the $\alpha$-history
    $\beta, x_{nj_\beta}, V_{nj_\beta}$ gives us a $\beta$-history
    $\beta, x_{nj_\beta}, V_{nj_\beta}, U_{nj_\beta}$.  We then
    define:
    \begin{align}
      \label{eq:F*n:}
      F^*_n & \eqdef \{x_{nj}, V_{nj}, U_{nj} \mid j \in \overline
              J_n\} \cup \{\beta, x_{nj_\beta}, V_{nj_\beta}, U_{nj_\beta} \mid \beta \in F^*_{n-1}\} \\
      \label{eq:calUn:H}
      \mathcal U_n & \eqdef \bigcap_{j=1}^{m_n} \Diamond {U_{nj}}
                     = \bigcap_{j \in \overline J_n}
                     \Diamond {U_{nj}} \mskip15mu\cap \bigcap_{\beta \in F^*_{n-1}} \Diamond U_{nj_\beta},
    \end{align}
    and we let
    $\mu (C_0, \mathcal V_0, \mathcal U_0, \cdots, \mathcal U_{n-1},
    C_n, \mathcal V_n; F^*_0, F^*_1, \cdots, F^*_{n-1})$ be
    $(\mathcal U_n, F^*_n)$.  We note that $C_n \in \mathcal U_n$,
    because for every $\beta \in F^*_{n-1}$, $x_{nj_\beta}$ is in
    $C_n$ and in $U_{nj_\beta}$.  We also have
    $\mathcal U_n \subseteq \mathcal V_n$: for every $j$,
    $U_{nj} \subseteq V_{nj}$, so
    $\mathcal U_n = \bigcap_{j=1}^{m_n} \Diamond {U_{nj}} \subseteq
    \bigcap_{j=1}^{m_n} \Diamond {V_{nj}} \subseteq \mathcal V_n$.
  \item Otherwise, we let $\mathcal U_n$ be any open neighborhood of
    $C_n$ in $\Hoare (X)$ that is included in $\mathcal V_n$, $F^*_n$
    be arbitrary, and we let
    $\mu (C_0, \mathcal V_0, \mathcal U_0, \cdots, \mathcal U_{n-1},
    C_n, \mathcal V_n; F^*_0, F^*_1, \cdots, F^*_{n-1})$ be
    $(\mathcal U_n, F^*_n)$.
  \end{itemize}

  Let $\tau$ be any strategy for $\beta$ on $\Hoare (X)$.  Let us
  write the $\mu$/$\tau$ play as
  $C_0, \mathcal V_0, \mathcal U_0, \cdots, C_n, \mathcal V_n,
  \mathcal U_n, \cdots$ and the associated auxiliary data as
  $F^*_0, \cdots, F^*_n, \cdots$.  We define
  $p (x_0, V_0, U_{0}, \cdots, \allowbreak U_{n-1}, x_{n}, V_{n},
  U_n)$ as
  $x_0, V_0, U_{0}, \cdots, \allowbreak U_{n-1}, x_{n-1}, V_{n-1},
  U_{n-1}$, when $n \geq 1$, as in the case of the Smyth hyperspace.
  By induction on $n \in \nat$, we see that:
  \begin{enumerate}[label=(\alph*)]
  \item $\mathcal U_n = \bigcap_{\beta \in F^*_n} \Diamond {\last
      (\beta)}$;
  \item $C_n \in \mathcal U_n$;
  \item $F^*_n$ is non-empty;
  \item if $n \geq 1$, then for every $\beta \in F^*_n$, $p (\beta)$
    is in $F^*_{n-1}$ or is equal to the empty $\beta$-history;
  \item if $n \geq 1$, then for every $\beta \in F^*_{n-1}$, there is
    a $\beta' \in F^*_n$ such that $\beta = p (\beta')$.
  \end{enumerate}
  Claim~(a) is clear, and allows us to claim that the third case of
  the definition of $\mu$ is never used.  Claim~(b) was proved when we
  defined $\mu$.  Claim~(c) follows from the fact that $m_0 \neq 0$
  when $n=0$, and from the fact that $F^*_n$ contains at least one
  element of the form
  $\beta, x_{nj_\beta}, V_{nj_\beta}, U_{nj_\beta}$ with
  $\beta \in F^*_{n-1}$ otherwise.  Claim~(d) is by construction.  As
  for Claim~(e), $\beta'$ is
  $\beta, x_{nj_\beta}, V_{nj_\beta}, U_{nj_\beta}$, as obtained in
  the second case of the definition of $\mu$.

  $X$ is a closed subset (of itself), we have assumed that it is
  non-empty, and it intersects $\last (\beta)$ for every
  $\beta \in F^*_n$, for every $n \in \nat$, because
  $\last (\beta) \neq \emptyset$.  Using Claim~(a), we obtain that
  $X \in \bigcap_{n \in \nat} \mathcal U_n$, showing that $\mu$ is
  winning.

  Let us now assume that $\sigma$ is compactly winning on $X$.  Let
  $F^*_\infty \eqdef \bigcup_{n \in \nat} F^*_n$.  We organize
  $F^*_\infty$ as a tree $\mathcal T$: the root $*$ (outside
  $F^*_\infty$) is the empty $\beta$-history, and the usual function
  $p$ that removes the last three entries of a $\beta$-history is the
  predecessor function.  The $\beta$-histories in each $F^*_n$ are of
  length of the form $3m+3$ for some $m \in \{0, 1, \cdots, n\}$, and
  are therefore at level $m$, not necessarily $n$ as with the tree
  built in the proof of Proposition~\ref{prop:Chc:Q}.  Note also that
  $\mathcal T$ is not in general finitely branching, since each
  $F^*_n$ may contain new $\beta$-histories of length $3$, possibly
  forming infinitely many successors to the root $*$.  However, by
  Claim~(e), $\mathcal T$ is leafless.

  % !!! make a lemma about \tau(\varsigma)
  Let $f \colon \mathcal T \to \Open (X)$ map every
  $\beta \in F^*_\infty$ to $\last (\beta)$, and the root $*$ to $X$.
  It is easy to see that $\beta \to \beta'$ implies
  $f (\beta) \supseteq f (\beta')$.  Since every infinite branch
  $\varsigma \eqdef (x_0, V_0, U_0, \cdots, x_n, V_n, U_n, \cdots)$ in
  $\mathcal T$ is a $\sigma$-play, and since $\sigma$ is compactly
  winning, the family ${(U_n)}_{n \in \nat}$ is a base of open
  neighborhoods of a non-empty compact saturated subset
  $\hat f (\varsigma)$ of $X$.

  By Lemma~\ref{lemma:H:diaQ},
  % By Lemma~\ref{lemma:B(T):f:H}, item~1,
  $\mathcal Q_\infty \eqdef \bigcap_{\varsigma \in \mathcal B_\infty
    (\mathcal T)} \Diamond {\hat f (\varsigma)}$ is compact saturated
  in $\Hoare (X)$.  We note that $\mathcal B_\infty (\mathcal T)$ is
  non-empty because $\mathcal T$ is leafless.

  $\mathcal Q_\infty$ is non-empty, because $X \in \mathcal Q_\infty$:
  it intersects every $\hat f (b)$, because each $\hat f (b)$ is
  non-empty.

  We claim that ${(\mathcal U_n)}_{n \in \nat}$ is a base of open
  neighborhoods of $\mathcal Q_\infty$.  For every $n \in \nat$, every
  $\beta \in F^*_n$ is a prefix of some infinite branch $\varsigma$ of
  $\mathcal T$, since $\mathcal T$ is leafless, and then
  $\hat f (\varsigma) \subseteq f (\beta) = \last (\beta)$.  By
  Claim~(a) and Lemma~\ref{lem:hoare-basic-inclusion},
  $\mathcal Q_\infty \subseteq \mathcal U_n$.  Let $\mathcal W$ be an
  open neighborhood of $\mathcal Q_\infty$ in $\Hoare (X)$.  By
  Lemma~\ref{lemma:H:base:Q}, there is a basic open set
  $\bigcap_{i=1}^m \Diamond {W_i}$, with $m \geq 1$ and each $W_i$
  open in $X$, that is included in $\mathcal W$ and contains
  $\mathcal Q_\infty$.  By Lemma~\ref{lem:hoare-basic-inclusion}
  applied to the inclusion
  $\mathcal Q_\infty \subseteq \bigcap_{i=1}^m \Diamond {W_i}$, for
  every $i \in \{1, \cdots, m\}$, there is an infinite branch
  $\varsigma_i \in \mathcal B_\infty (\mathcal T)$ such that
  $\hat f (\varsigma_i) \subseteq W_i$.  Since the open sets $f (\beta)$ where
  $\beta$ ranges over the vertices (which are $\beta$-histories) on
  the branch $\varsigma_i$ form a base of open neighborhoods of
  $\hat f (\varsigma_i)$, there is a vertex $\beta_i$ on branch $\varsigma_i$ such
  that $f (\beta_i) \subseteq W_i$.  Each such vertex $\beta_i$ is a
  $\beta$-history that occurs in $F^*_n$ for some $n$, which we write
  as $n_i$; namely, $\beta_i \in F^*_{n_i}$.  Let $n \in \nat$ be
  larger than or equal to all of $n_1$, \ldots, $n_m$.  For every
  $i \in \{1, \cdots, m\}$, since $\mathcal T$ is leafless, or by
  repeated use of Claim~(e), there is a path $\beta_i \to \cdots \to \beta$
  in $\mathcal T$ where $\beta \in F^*_n$.  Then
  $\last (\beta) = f (\beta) \subseteq \cdots \subseteq f (\beta_i)
  \subseteq W_i$.  We have shown that for every
  $i \in \{1, \cdots, m\}$, there is a $\beta \in F^*_n$ such that
  $\last (\beta) \subseteq W_i$, so by Claim~(a) and
  Lemma~\ref{lem:hoare-basic-inclusion},
  $\mathcal U_n = \bigcap_{\beta \in F^*_n} \Diamond {\last (\beta)}
  \subseteq \bigcap_{i=1}^m \Diamond {W_i} \subseteq \mathcal W$.
  Therefore ${(\mathcal U_n)}_{n \in \nat}$ is a base of open
  neighborhoods of $\mathcal Q_\infty$, as claimed, and hence $\mu$ is
  compactly winning on $\Hoare (X)$.

  If $\sigma$ is convergence winning, then for every infinite branch
  $\varsigma$ of $\mathcal T$, $\hat f (\varsigma)$ can be written as
  $\ua x_\varsigma$ for some point $x_\varsigma \in X$.  By
  Lemma~\ref{lemma:H:Dia:cap}, $\mathcal Q_\infty$ is therefore equal
  to the upward closure of
  $C_\infty \eqdef \cl (\{x_\varsigma \mid \varsigma \in \mathcal
  B_\infty (\mathcal T)\})$ in $\Hoare (X)$.  Since
  ${(\mathcal U_n)}_{n \in \nat}$ is a base of open neighborhoods of
  $\mathcal Q_\infty$, it is a base of open neighborhoods of the point
  $C_\infty$ of $\Hoare (X)$, showing that $\mu$ is convergent
  winning.
\end{proof} 

\begin{proposition}
  \label{prop:H:lift}
  For every topological space $X$, $\Hoarez (X)$ is homeomorphic to
  the lift of $\Hoare (X)$.  In particular, $\Hoarez (X)$ is (plainly,
  resp.\ compactly, resp.\ convergence) Choquet-complete if and only
  if $\Hoare (X)$ is, and this happens notably when $X$ is.
\end{proposition}
\begin{proof}
  Let $f \colon \Hoarez (X) \to \Hoare (X)_\bot$ be the bijection that
  maps every non-empty closed subset of $X$ to itself and $\emptyset$
  to $\bot$.  Let us reserve the notation $\Diamond U$ for the usual
  subbasic open subset in $\Hoare (X)$, and let us write
  $\Diamond_0 U$ for the corresponding subbasic open subset in
  $\Hoarez (X)$, although they are the same sets.  We have
  $f^{-1} (\Diamond U) = \Diamond_0 U$, so $f$ is continuous, and its
  inverse is, too.  Then $\Hoarez (X)$ is (plainly, resp.\ compactly,
  resp.\ convergence) Choquet-complete if and only if $\Hoare (X)$ is,
  by Corollary~\ref{corl:lift} and Fact~\ref{fact:iso}, and this
  happens if $X$ is (plainly, resp.\ compactly, resp.\ convergence)
  Choquet-complete, by Theorem~\ref{thm:Chc:H}.
\end{proof}

The following example shows that the converse of
Theorem~\ref{thm:Chc:H} does not hold.
\begin{example}
  \label{ex:Xnotccc-HXccc}
  Let $X$ be $\nat$ with the cofinite topology: its closed subsets are
  the finite sets, plus $\nat$ itself.  Then $X$ is not
  Choquet-complete, whereas $\Hoare (X)$ is convergence
  Choquet-complete (and even sober Noetherian).
\end{example}
\begin{proof}
  Let $\tau$ be the following $\beta$-strategy; it is very similar to
  the one of Example~\ref{exa:almostopen}: given that $U_{n-1}$ is the
  last open set played by $\alpha$, and agreeing that
  $U_{-1} \eqdef \nat$, we note that $U_{n-1}$ must be infinite since
  it is non-empty and open, then $\tau$ returns the least element
  $m_n$ for $x_n$ of $U_{n-1}$ and $U_{n-1} \diff \{m_n\}$ for $V_n$.
  Whatever strategy $\sigma$ player $\alpha$ relies on, $V_n$ will
  miss $0$, $1$, \ldots, $n-1$, and therefore $\bigcap_{n \in \nat}
  V_n$ will be empty.  Hence $X$ is not Choquet-complete.

  There is a high-level argument showing that $\Hoare (X)$ is
  convergence Choquet-complete, and which goes as follows.  A
  \emph{Noetherian space} is a topological space in which every open
  subset is compact, or equivalently in which every increasing
  sequence of open sets is stationary, or equivalently in which every
  decreasing sequence of closed sets is stationary, see
  \cite[Section~9.7]{goubault13a}.  The latter characterization shows
  that $X$ is Noetherian.  By Exercise 9.7.14 of \cite{goubault13a},
  $\Hoare$ preserves Noetherianness, so $\Hoare (X)$ is Noetherian.
  Every Hoare hyperspace is sober, as noted by Schalk \cite[paragraph
  before Lemma~6.8]{schalk93a}.  Hence $\Hoare (X)$ is sober
  Noetherian, in particular locally compact and sober, in particular
  LCS-complete.  It has a subbase of open sets of the form
  $\Diamond U$, where $U$ ranges over the countably many open subsets
  of $X$, so $\Hoare (X)$ is second-countable.  For a second-countable
  space, we recall that LCS-completeness is equivalent to
  quasi-Polishness and to convergence Choquet-completeness
  \cite[Theorem~9.5]{DGJL-isdt19}, so $\Hoare (X)$ is convergence
  Choquet-complete.
\end{proof}

\begin{remark}
  \label{rem:qPolish:H}
  De Brecht and Kawai show that $\Hoare (X)$ is quasi-Polish if $X$ is
  quasi-Polish \cite[Theorem~3.5]{de2019Commutativity}.
  Theorem~\ref{thm:Chc:H} gives an alternative proof of this: if $X$
  is quasi-Polish, then $X$ is second-countable and convergence
  Choquet-complete, so $\Hoare (X)$ is second-countable (as we have
  noted in the proof of Example~\ref{ex:Xnotccc-HXccc}) and
  convergence Choquet-complete by Theorem~\ref{thm:Chc:H}, hence
  quasi-Polish.  Example~\ref{ex:Xnotccc-HXccc} shows that the
  converse implication fails: there are non-quasi-Polish spaces whose
  Hoare hyperspace is quasi-Polish.
\end{remark}

For every locally compact space $X$, $\Hoare (X)$ is locally compact,
too \cite[Proposition~6.11]{schalk93a}.  It is sober, as we have noted
above.  In particular, it is LCS-complete, hence compactly
Choquet-complete.  We show that it is not convergence Choquet-complete
in general, giving another proof that the implication convergence
Choquet-complete $\limp$ compactly Choquet-complete is strict (see
Remark~\ref{rem:compact:conv}).

A \emph{stably compact} space is one that is locally compact, sober,
compact, and \emph{coherent}, meaning that the intersection of any two
compact saturated subsets is compact (and saturated).  Every Hausdorff
space is coherent, but that property may fail for non-Hausdorff
spaces.  When $X$ is stably compact, so is $\Hoare (X)$
\cite[Corollary 3.2]{GL:duality}.  The assumption that $X$ is stably
compact is not necessary, but will suffice for our goals.
\begin{example}
  \label{exa:H:boolI}
  Let $X$ be $\{0,1\}^{I}$, where $\{0,1\}$ is given the discrete
  topology and $I$ is uncountable. Then $\Hoare (X)$ is stably compact
  hence compactly Choquet-complete, but fails to be convergence
  Choquet-complete.
\end{example}
\begin{proof}
  $X$ is compact Hausdorff, in particular stably compact.  We have
  just seen that $\Hoare (X)$ is stably compact in this case.  In
  order to show that $\Hoare (X)$ is not convergence Choquet-complete,
  we show that no element $C$ of $\Hoare (X)$ has any countable base
  of open neighborhoods.  Working toward a contradiction, we assume
  that $C$ has a countable base ${(\mathcal U_n)}_{n \in \nat}$ of
  open neighborhoods in $\Hoare (X)$.  By Lemma~\ref{lemma:H:base},
  each $\mathcal U_n$ contains an intersection of finitely many, and
  at least one, subbasic open set.  Hence, without loss of generality,
  we will assume that $\mathcal U_n$ can be written as
  $\bigcap_{j=1}^{m_n} \Diamond {U_{nj}}$ for every $n \in \nat$,
  where $m_n \geq 1$ and each $U_{nj}$ is open in $X$.  We note that
  no $U_{nj}$ is empty, since otherwise $\Diamond {U_{nj}}$ and hece
  $\mathcal U_n$ would be empty.

  Since $C$ is non-empty, we pick an element
  $\vec x \eqdef {(x_i)}_{i \in I}$ in $C$.  For every $i \in I$, let
  $V_i$ be the open subset of $X$ consisting of all tuples in $X$
  whose $i$ component is equal to $x_i$.  Then $C \in \Diamond {V_i}$,
  and therefore $\mathcal U_n \subseteq \Diamond {V_i}$ for some
  $n \in \nat$.  By Lemma~\ref{lem:hoare-basic-inclusion},
  $U_{nj} \subseteq V_i$ for some $j \in \{1, \cdots, m_n\}$.  There
  are only countably many possibles values of pairs $(n, j)$ with
  $n \in \nat$ and $j \in \{1, \cdots, m_n\}$, but uncountably many
  values of $i \in I$.  Hence there is a pair $(n, j)$ such that
  $U_{nj} \subseteq V_i$ for uncountably many values of $i \in I$.
  Let $J$ be the corresponding uncountable set of indices $i \in I$.
  Since $U_{nj}$ is non-empty, we pick an element
  $\vec y \eqdef {(y_i)}_{i \in I}$ in it.  By definition of the
  product topology, $\vec y$ must lie in a product
  $\prod_{i \in I} O_i$ of open subset of $\{0, 1\}$ such that every
  $O_i$ except finitely many are equal to $\{0, 1\}$, and such that
  $\prod_{i \in I} O_i \subseteq U_{nj}$.  In particular,
  $O_i = \{0, 1\}$ for some $i \in J$; in fact, for uncountably many.
  It follows that there is a point $\vec z \eqdef {(z_i)}_{i \in I}$
  in $\prod_{i \in I} O_i$ such that $z_i \neq x_i$.  This is
  impossible since
  $\vec z \in \prod_{i \in I} O_i \subseteq U_{nj} \subseteq V_i$.
\end{proof}

\section{Spaces of Quasi-Lenses}
\label{sec:spaces-lenses-quasi}

In addition to the Smyth and Hoare hyperspaces, there is a third
classical hyperspace on a space $X$ that one usually considers in
domain theory: the Plotkin powerdomain, also called the convex
powerdomain \cite[Definition~IV-8.11]{gierz03}.  However, there are
different possible definitions, which agree in many situations, but
not always.

One of the most popular versions is the space $\Plotkinn (X)$ of all
lenses, with the Vietoris topology.  A \emph{lens} is a non-empty set
of the form $Q \cap C$ where $Q$ is compact saturated and $C$ is
closed in $X$.  The \emph{Vietoris topology} is the familiar one on
hyperspaces, and has subbasic open subsets of the form $\Box U$ (the
set of lenses included in $U$) and $\Diamond U$ (the set of lenses
that intersect $U$), for each open subset $U$ of $X$.  When $X$ is
Hausdorff, $\Plotkinn (X)$ is the familiar Vietoris hyperspace of
non-empty compact subsets of $X$.

We will use quasi-lenses instead, because they tend to have better
mathematical properties in general, although their definition looks
more complicated.  They originate from Reinhold Heckmann's work
\cite[Theorem~9.6]{heckmann93a}.  A \emph{quasi-lens} is a pair
$(Q, C)$ where $Q$ is compact saturated, $C$ is closed, and the
following three conditions are met:
\begin{enumerate}
\item $Q$ intersects $C$;
\item $Q \subseteq \ua (Q \cap C)$;
\item for every open neighborhood $U$ of $Q$, $C \subseteq \cl (U
  \cap C)$.
\end{enumerate}
We write $\QLV (X)$ for the space of all quasi-lenses on $X$, with a
topology which we will again call the Vietoris topology, and whose
subbasic open sets are:
\begin{itemize}
\item $\Box^\quasi U \eqdef \{(Q, C) \in \QLV X \mid Q \subseteq U\}$,
\item $\Diamond^\quasi U \eqdef \{(Q, C) \in \QLV X \mid C \cap U \neq
  \emptyset\}$,
\end{itemize}
where $U$ ranges over the open subsets of $X$.  The specialization
ordering is $\supseteq \times \subseteq$, namely $(Q, C)$ is below
$(Q', C')$ if and only if $Q \supseteq Q'$ and $C \subseteq C'$.

There are two maps $\iota \colon \Plotkinn (X) \to \QLV (X)$ and
$\varrho \colon \QLV (X) \to \Plotkinn (X)$ defined by
$\iota (L) \eqdef (\ua L, \cl (L))$ and
$\varrho (Q, C) \eqdef Q \cap C$.  The map $\iota$ is a topological
embedding---explicitly, $\iota^{-1} (\Box^\quasi U) = \Box U$ and
$\iota^{-1} (\Diamond^\quasi U) = \Diamond U$ for every
$U \in \Open (X)$---and $\varrho \circ \iota$ is the identity map on
$\Plotkinn (X)$.  They form a homeomorphism when $X$ is weakly
Hausdorff \cite[Theorem 6.3]{GL:hal-04018812}, in particular when $X$
is Hausdorff (this had been found by Heckmann
\cite[Theorem~5.1]{Heckmann:absval}), or when $X$ is stably compact
(this had been found in \cite[Proposition~5.3]{GL:duality}).

With this presentation, it should be no surprise that our treatment of
$\QLV (X)$ will be a mix of our arguments for $\Smyth (X)$ and for
$\Hoare (X)$.  Up to homeomorphism, $\QLV (X)$ occurs as a subspace of
$\Smyth (X) \times \Hoare (X)$, however not one that is closed or
$G_\delta$ or an intersection of one of each kind, which prevents us
from using the results of Section~\ref{sec:subspaces}, and $\QLV (X)$
is not known to be a retract or a quasi-retract of
$\Smyth (X) \times \Hoare (X)$ either, preventing us from using the
results of Section~\ref{sec:retr}.  Hence we will have to reuse
techniques, not results, from the Smyth and Hoare cases.

The following is a standard construction of quasi-lenses.
\begin{lemma}
  \label{lemma:QL:cons}
  Let $X$ be a topological space.
  % \begin{enumerate}
  % \item
  For every non-empty finite family $x_1, \cdots, x_n$ of points of
  $X$ ($n \geq 1$),
  $(\ua \{x_1, \cdots, x_n\}, \da \{x_1, \allowbreak \cdots,
  \allowbreak x_n\})$ is a quasi-lens on $X$.
  % \item Given any two quasi-lenses $(Q_1, C_1)$ and $(Q_2, C_2)$ on
  %   $X$, $(Q_1 \cup Q_2, C_1 \cup C_2)$ is a quasi-lens on $X$.
  % \end{enumerate}
\end{lemma}
\begin{proof}
  % 1.
  Let $Q \eqdef \ua \{x_1, \cdots, x_n\}$ and
  $C \eqdef \da \{x_1, \cdots, x_n\}$.  $Q$ is compact saturated, $C$ is
  closed, $Q$ intersects $C$ because $n \geq 1$, condition~2 of the
  definition of quasi-lenses is trivial, and condition~3 follows from
  the stronger property that $C \subseteq \cl (Q \cap C)$.  Hence
  $(Q, C)$ is a quasi-lens.
%
  % 2.  Let $Q \eqdef Q_1 \cup Q_2$ and $C \eqdef C_1 \cup C_2$.
  % $Q$ is compact saturated and $C$ is closed, condition~1 of the
  % definition of quasi-lenses is trivial.  As for condition~2, for
  % every $Q \subseteq \ua (Q_1 \cap C_1) \cup \ua (Q_2 \cap C_2)
  % \subseteq \ua (Q \cap C)$.  In order to check condition~3, let $U$
  % be an open neighborhood of $Q$.  It is in particular an open
  % neighborhood of $Q_1$, so $C_1 \subseteq \cl (U \cap C_1) \subseteq
  % \cl (U \cap C)$.  Similarly, $C_2 \subseteq \cl (U \cap C)$, so $C
  % \subseteq \cl (U \cap C)$.
\end{proof}

As in the case of $\Hoare (X)$, we extend the notations
$\Box^\quasi U$ and $\Diamond^\quasi U$ to the case of arbitrary
subsets $U$ of $X$, with the same definitions as above.
\begin{definition}
  \label{defn:normalform}
  Given a topological space $X$, a \emph{normal form} is any subset of
  $\QLV (X)$ of the form
  $\Box^\quasi U \cap \bigcap_{i \in I} \Diamond^\quasi {U_i}$ where
  $I$ is non-empty, no $U_i$ is empty, and every $U_i$ is included in
  $U$.

  A \emph{compact normal form} is one where $U$ and every $U_i$ is
  compact saturated.

  An \emph{open normal form} is such that $I$ is finite and $U$,
  $U_1$, \ldots, $U_m$ are open in $X$.
\end{definition}
Clearly, every open normal form is open in $\QLV X$.

\begin{lemma}
  \label{lemma:QL:base}
  Let $X$ be a topological space.  Then:
  \begin{enumerate}
  \item every non-empty basic open subset
    $\bigcap_{j=1}^n \Box^\quasi V_j \cap \bigcap_{i=1}^m
    \Diamond^\quasi {U_i}$, where each $V_j$ and each $U_i$ is open in
    $X$, can be rewritten as an open normal form;
  \item the open normal forms constitute a base of the topology on
    $\QLV (X)$;
  \item for every $(Q, C) \in \QLV (X)$, for every open neighborhood
    $\mathcal V$ of $(Q, C)$ in $\QLV (X)$, for every open
    neighborhood $W$ of $Q$ in $X$, there is an open normal form
    $\Box^\quasi V\cap\bigcap_{j=1}^m\Diamond^\quasi V_j$ containing
    $(Q,C)$ and included in $\mathcal V$, with $V\subseteq W$.
  \end{enumerate}
  % Let $X$ be a topological space. The open normal forms constitute a
  % base of the topology on $\QLV (X)$. More precisely, given a
  % quasi-lens $(Q,C)$, an open neighborhood $\mathcal V$ of $(Q,C)$ in
  % $\QLV (X)$, and an open neighborhood $W$ of $Q$ in $X$, there is an
  % open normal form
  % $\Box^\quasi V\cap\bigcap_{j=1}^m\Diamond^\quasi V_j$ containing
  % $(Q,C)$ and included in $\mathcal V$, with $V\subseteq W$.
\end{lemma}
\begin{proof}
  % Since $\Box^\quasi$ commutes with finite intersections, including
  % the empty intersection, there are open subsets $U$, $U_1$, \ldots,
  % $U_n$ of $X$, with $n \in \nat$, such that
  % $(Q,C)\in\Box^\quasi U\cap\bigcap_{j=1}^n \Diamond^\quasi
  % U_j\subseteq\mathcal V$.  Let $V \eqdef U \cap W$. Then
  % $Q\subseteq V$, so condition~3 of the definition of quasi-lenses
  % gives $C \subseteq \cl (V\cap C)$.  If $n \geq1$, let $m \eqdef n$
  % and $V_j=V\cap U_j$. Since $U_j$ is open and intersects $C$, it
  % intersects $V\cap C$, hence $C\cap V_j = (V \cap C) \cap U_j$ is
  % non-empty. If $n=0$, let $m \eqdef 1$ and $V_1 \eqdef V$; then
  % $C\cap V_1\neq \emptyset$, since
  % $\emptyset\neq Q\cap C\subseteq V \cap C$. In either case, every
  % $V_j$ is non-empty and included in $V$, and
  % $(Q,C)\in\Box^\quasi V\cap\bigcap_{j=1}^m\Diamond^\quasi
  % V_j\subseteq\mathcal V$.  Taking $W \eqdef X$ proves the base
  % assertion.
  1.  $\Box^\quasi$ commutes with finite intersections (including the
  empty intersection), so we can simplify
  $\bigcap_{j=1}^n \Box^\quasi V_j$ to $\Box^\quasi U$ where
  $U \eqdef \bigcap_{j=1}^n V_j$.
  $\Box^\quasi U \cap \bigcap_{i=1}^m \Diamond^\quasi {U_i}$ is equal
  to
  $\Box^\quasi U \cap \bigcap_{i=1}^m \Diamond^\quasi {(U \cap U_i)}$:
  the latter is included in the former, and conversely, for every
  quasi-lens
  $(Q, C) \in \Box^\quasi U \cap \bigcap_{i=1}^m \Diamond^\quasi
  {U_i}$, $Q \subseteq U$, so by condition~3 of the definition of
  quasi-lenses, $C \subseteq \cl (U \cap C)$; since $C$ intersects each
  $U_i$, $U \cap C \cap U_i \neq \emptyset$, so
  $(Q,C) \in \Diamond^\quasi {(U \cap U_i)}$.

  $\Box^\quasi U \cap \bigcap_{i=1}^m \Diamond^\quasi {(U \cap U_i)}$
  is non-empty, so every set $\Diamond^\quasi {(U \cap U_i)}$ is
  non-empty, and therefore $U \cap U_i$ is non-empty.
  Finally, if $m=0$, then we can rewrite $\Box^\quasi U$ as
  $\Box^\quasi U \cap \Diamond^\quasi U$, with $U$ non-empty (since
  otherwise $\Box^\quasi U$ would be empty).

  2.  Immediate consequence of item~1.

  3.  By item~2, there is an open normal form
  $\Box^\quasi U\cap\bigcap_{j=1}^m\Diamond^\quasi V_j$ containing
  $(Q,C)$ and included in $\mathcal V$.  We then let
  $V \eqdef U \cap W$.
\end{proof}

The following justifies the name ``compact normal form''.
\begin{lemma}
  \label{lemma:QL:BoxDiaQ}
  Let $X$ be a topological space.  Every compact normal form
  $\Box^\quasi Q \cap \bigcap_{j \in J} \Diamond^\quasi {Q_j}$ (with
  $J$ non-empty, $Q$, $Q_j$ non-empty compact saturated in $X$ and
  $Q_j \subseteq Q$ for every $j \in J$) is a non-empty compact
  saturated subset of $\QLV (X)$.
\end{lemma}
\begin{proof}
  Let
  $\mathcal K \eqdef \Box^\quasi Q \cap \bigcap_{j \in J}
  \Diamond^\quasi {Q_j}$.  It is easy to see that $\mathcal K$ is
  saturated, namely upper with respect to
  $\supseteq \times \subseteq$.  For every $j \in J$, let us pick a
  point $x_j$ in $Q_j$, and let us define
  $C \eqdef \cl (\{x_j \mid j \in J\})$, then $L \eqdef Q \cap C$.
  Since $J$ is non-empty, $L$ is a lens.  We have
  $\ua L = \ua (Q \cap C) \subseteq \ua Q = Q$.  For every $j \in J$,
  $x_j \in Q_j \subseteq Q$ and $x_j \in C$, so
  $x_j \in Q \cap C = L \subseteq \cl (L)$, and therefore $\cl (L)$
  intersects $Q_j$ at $x_j$.  This shows that
  $\iota (L) \in \mathcal K$, so $\mathcal K$ is non-empty.
  
  As for compactness, we use Alexander's subbase lemma.  We assume
  that we are given an open cover of $\mathcal K$ by subbasic open
  subsets $\Box^\quasi U_i$, $i \in I$ and $\Diamond^\quasi V_k$, $k
  \in K$.

  If $Q \subseteq \bigcup_{k \in K} V_k$, then
  $Q \subseteq \bigcup_{k \in K'} V_k$ for some finite subset $K'$ of
  $K$, because $Q$ is compact.  For every quasi-lens
  $(Q', C') \in \mathcal K$,
  $Q' \subseteq Q \subseteq \bigcup_{k \in K'} V_k$.  By condition~3
  of the definition of quasi-lenses,
  $C' \subseteq \cl (\bigcup_{k \in K'} V_k \cap C')$.  Since $C'$
  intersects $Q'$ and is in particular non-empty, it follows that
  $\bigcup_{k \in K'} V_k \cap C' \neq \emptyset$, hence that $C'$
  intersect $V_k$ for some $k \in K'$.  Hence
  $(Q', C') \in \bigcup_{k \in K'} \Diamond^\quasi V_k$.  Since
  $(Q', C')$ is arbitrary in $\mathcal K$, the sets
  $\Diamond^\quasi V_k$ with $k \in K'$ form a finite subcover of
  $\mathcal K$.

  Otherwise, $Q$ is not included in $\bigcup_{k \in K} V_k$, so
  $L \eqdef Q \diff \bigcup_{k \in K} V_k$ is a lens.  Then
  $\iota (L) = (\ua L, \cl (L))$ is a quasi-lens.  We make two cases,
  depending on whether $\iota (L)$ is in $\mathcal K$ or not.

  If $\iota (L) \in \mathcal K$, and since $L$, and therefore
  $\cl (L)$, does not intersect $V_k$ for any $k \in K$ by definition,
  $\iota (L)$ is in $\Diamond^\quasi V_k$ for no $k \in K$, so it must
  be in $\bigcup_{i \in I} \Box^\quasi U_i$.  In other words,
  $\ua L \subseteq U_i$ for some $i \in I$.  In particular,
  $L \subseteq U_i$.  By definition of $L$,
  $Q \subseteq U_i \cup \bigcup_{k \in K} V_k$.  Since $Q$ is compact,
  there is a finite subset $K'$ of $K$ such that
  $Q \subseteq U_i \cup \bigcup_{k \in K'} V_k$.  It remains to see
  that the sets $\Box^\quasi U_i$ and $\Diamond^\quasi V_k$ with
  $k \in K'$ form a finite subcover of $\mathcal K$.  For every
  $(Q', C') \in \mathcal K$, $Q' \subseteq Q$.  If $Q' \subseteq U_i$,
  then $(Q', C') \in \Box^\quasi U_i$.  Otherwise, by property~2 of
  the definition of quasi-lenses, $Q' \subseteq \ua (Q' \cap C')$, so
  $\ua (Q' \cap C')$ is not included in $U_i$.  Since $U_i$ is upper,
  $Q' \cap C'$ is not included in $U_i$ either.  Let $x$ be a point of
  $Q' \cap C' \diff U_i$.  We have
  $x \in Q' \subseteq Q \subseteq U_i \cup \bigcup_{k \in K'} V_k$,
  and since $x \not\in U_i$, $x$ is in $V_k$ for some $k \in K'$.
  Since $x \in C'$, $C'$ intersects $V_k$, and therefore
  $(Q', C') \in \Diamond^\quasi V_k$.

  If ($Q$ is not included in $\bigcup_{k \in K} V_k$ and)
  $\iota (L) \not\in \mathcal K$, then since
  $L = Q \diff \bigcup_{k \in K} V_k \subseteq Q$ and since $Q$ is
  saturated, $\ua L \subseteq Q$, and therefore
  $\iota (L) = (\ua L, \cl (L))$ is in $\Box^\quasi Q$.  Since it is
  not in $\mathcal K$, it must fail to be in $\Diamond^\quasi Q_j$ for
  some $j \in J$.  In other words, there is a $j \in J$ such that
  $\cl (L)$ does not intersect $Q_j$.  Hence $L$ is disjoint from
  $Q_j$, and therefore, by definition of $L$,
  $Q \cap Q_j \subseteq \bigcup_{k \in K} V_k$.  Since $\mathcal K$ is
  a normal form, $Q_j$ is included in $Q$, so
  $Q_j \subseteq \bigcup_{k \in K} V_k$.  Since $Q_j$ is compact,
  there is a finite subset $K'$ of $K$ such that
  $Q_j \subseteq \bigcup_{k \in K'} V_k$.  We verify that the sets
  $\Diamond^\quasi V_k$ with $k \in K'$ form a finite subcover of
  $\mathcal K$.  For every $(Q', C') \in \mathcal K$, $C'$ intersects
  $Q_j$, hence also the larger set $\bigcup_{k \in K'} V_k$, hence
  $V_k$ for some $k \in K'$; therefore
  $(Q', C') \in \bigcup_{k \in K'} \Diamond^\quasi V_k$.
\end{proof}

\begin{lemma}
  \label{lemma:QL:basic:inclusion}
  Let $X$ be a topological space,
  $\mathcal V \eqdef \Box^\quasi V \cap \bigcap_{j \in J}
  \Diamond^\quasi V_j$ be a normal form and
  $\mathcal U \eqdef \Box^\quasi U \cap \bigcap_{i=1}^m
  \Diamond^\quasi U_i$ be an open normal form.  If $V \subseteq U$ and
  for every $i \in \{1, \cdots, m\}$, there exists a $j \in J$ such
  that $V_j \subseteq U_i$, then $\mathcal V \subseteq \mathcal U$.
  The converse holds if $J$ is finite and $V$ is saturated, or if $V$ is compact saturated.
\end{lemma}
\begin{proof}
x  The if direction is clear.  In the only if direction, we assume that
  $\mathcal V \subseteq \mathcal U$ and that $J$ is finite or $V$ is compact saturated.
  % We will
  % use the fact that for every non-empty finite family of points
  % $x_1, \cdots, x_n$ of $X$,
  % $(\ua \{x_1, \cdots, x_n\}, \da \{x_1, \cdots, x_n\})$ is a
  % quasi-lens.  Conditions~1 and~2 of the definition are easily
  % checked, while for condition~3, we check the stronger condition
  % $C \subseteq \cl (Q \cap C)$, with
  % $Q \eqdef \ua \{x_1, \cdots, x_n\}$ and
  % $C \eqdef \da \{x_1, \cdots, x_n\}$.

  We first show that $V \subseteq U$.  We reason by contradiction and
  we assume that $V \not\subseteq U$.

  If $J$ is finite and $V$ is saturated, then we pick a point $x \in V \diff U$, and we
  pick a point $x_j \in V_j$ for each $j \in J$. This is possible
  since $V_j$ is non-empty, because $\mathcal V$ is a normal form.
  Let
  $(Q, C) \eqdef (\ua (\{x\} \cup \{x_j \mid j \in J\}), \da (\{x\}
  \cup \{x_j \mid j \in J\}))$. This is a quasi-lens by
  Lemma~\ref{lemma:QL:cons}. $(Q, C)$ is in every
  $\Diamond^\quasi V_j$ by definition, and in $\Box^\quasi V$ because
  every $V_j$ is included in $V$ and $x \in V$, so
  $(Q, C) \in \mathcal V \subseteq \mathcal U$. This is impossible
  since $Q$ is not included in $U$, because $x \in Q \diff U$.

  If $V$ is compact saturated, then $V$ is a lens, because $V$ is
  non-empty (it contains a point that is not in $U$) and can be
  written as $V \cap X$, with $V$ compact saturated and $X$ closed.
  Then $\iota (V) = (V, \cl (V))$ is a quasi-lens.  This quasi-lens is
  in $\Box^\quasi V$, and also in every $\Diamond^\quasi V_j$, because
  $V_j$ is non-empty and included in $V$, since $\mathcal V$ is a
  normal form.  Therefore
  $\iota (V) \in \mathcal V \subseteq \mathcal U$.  But this is
  impossible, since that would imply $\iota (V) \in \Box^\quasi U$,
  namely $V \subseteq U$.

  Next, we show that for every $i \in \{1, \cdots, m\}$, some $V_j$ is
  included in $U_i$.  To this end, we fix $i$, and we assume that no
  $V_j$ is included in $U_i$.

  If $J$ is finite and $V$ is saturated, we pick a point $x_j$ from $V_j \diff U_i$ for
  each $j \in J$. Let $Q \eqdef \ua \{x_j \mid j \in J\}$ and
  $C \eqdef \da \{x_j \mid j \in J\}$.  $(Q, C)$ is a quasi-lens by
  Lemma~\ref{lemma:QL:cons}; we recall that $J$ is non-empty,
  by definition of normal forms. Since every $x_j$ is in
  $V_j \subseteq V$, $Q$ is included in $V$, so
  $(Q, C) \in \Box^\quasi V$.  $C$ intersects every $V_j$ (at $x_j$),
  so $(Q, C) \in \Diamond^\quasi V_j$ for every $j \in J$.  Hence
  $(Q, C) \in \mathcal V$.  It remains to see that
  $(Q, C) \not\in \mathcal U$, and we do this by showing that $C$ does
  not intersect $U_i$. Otherwise, let $x \in C \cap U_i$. By
  definition of $C$, $x \leq x_j$ for some $j \in J$. Since $U_i$ is
  upper, this entails that $x_j \in U_i$, which is impossible.

  If $V$ is compact saturated, then we claim that $V \diff U_i$ is a
  lens.  It is the intersection of the compact saturated set $V$ with
  the (closed) complement of $U_i$.  Also, $J$ is non-empty since
  $\mathcal V$ is a normal form, so we can pick an index $j \in J$.
  Then $V_j$ contains a point $x$ that is not in $U_i$.  Since
  $V_j \subseteq V$, $x$ is in $V \diff U_i$, so $V \diff U_i$ is
  non-empty, and therefore, a lens.  Let
  $(Q, C) \eqdef \iota (V \diff U_i) = (\ua (V \diff U_i), \cl (V
  \diff U_i))$.  We have $(Q, C) \in \Box^\quasi V$ since
  $\ua (V \diff U_i) \subseteq \ua V = V$.  Also,
  $(Q, C) \in \Diamond^\quasi V_j$ for every $j \in J$: since there is
  a point $x_j$ in $V_j \diff U_i$ for each $j \in J$, $x_j$ is in
  $V \diff U_i$ (recall that $V_j \subseteq V$), hence in
  $\cl (V \diff U_i) = C$, and $x_j$ is also in $V_j$.  Therefore
  $(Q, C) \in \mathcal V$.  It remains to see that
  $(Q, C) \not\in \mathcal U$, and we do this by showing that $C$ does
  not intersect $U_i$: if $C = \cl (V \diff U_i)$ intersected the open
  set $U_i$, then $V \diff U_i$ would also intersect $U_i$, which is
  impossible.
\end{proof}

\begin{lemma}
  \label{lemma:QL:base:Q}
  For every topological space $X$, for every compact normal form
  $\mathcal Q$ and every open neighborhood $\mathcal W$ of $\mathcal
  Q$ in $\QLV (X)$, there is an open normal form $\mathcal U$ such
  that $\mathcal Q \subseteq \mathcal U \subseteq \mathcal W$.
\end{lemma}
\begin{proof}
  For every $(Q, C) \in \mathcal Q$, there is an open normal form
  $\mathcal U_{Q, C}$ such that $(Q, C) \in \mathcal U_{Q, C}
  \subseteq \mathcal W$ by Lemma~\ref{lemma:QL:base}, item~2.
  % These open normal forms form an open cover of $\mathcal Q$.
  Since $\mathcal Q$ is compact, finitely many of them already cover
  $\mathcal Q$.  Hence there is an open subset $\mathcal V$ of
  $\QLV (X)$, which we can write as a finite union of finite
  intersections of subbasic open sets, such that
  $\mathcal Q \subseteq \mathcal V \subseteq \mathcal W$.  We can also
  write $\mathcal V$ as a finite intersection of finite unions of
  subbasic open sets.  Profiting from the fact that $\Diamond^\quasi$
  commutes with (arbitrary) unions, hence that any finite union (even
  the empty union) of terms $\Diamond^\quasi U_i$ can be written as
  $\Diamond^\quasi U$ for some $U$, we can write $\mathcal V$ as
  $\bigcap_{i=1}^m \big(\bigcup_{j=1}^{n_i} \Box^\quasi V_{ij} \cup
  \Diamond^\quasi V_i\big)$ where $m, n_i \in \nat$ and each $V_{ij}$
  and each $V_i$ is open in $X$.  % (In
  We will assume that each $n_i$ is non-zero: otherwise, we can add a
  dummy term $\Box^\quasi \emptyset$ to the inner union.

  Let us write $\mathcal Q$ as
  $\Box^\quasi Q \cap \bigcap_{k \in K} \Diamond^\quasi {Q_k}$, where
  $K$ is non-empty, every $Q_k$ is a non-empty compact saturated
  subset of $X$ included in $Q$, which is itself non-empty and compact
  saturated.  For every $i \in \{1, \cdots, m\}$, we claim that one of
  the following two things happens: $(i)$
  $Q \subseteq V_i \cup V_{ij}$ for some $j \in \{1, \cdots, n_i\}$,
  or $(ii)$ $Q_k \subseteq V_i$ for some $k \in K$.  If
  $Q \subseteq V_i$, then $(i)$ holds, for $j \eqdef 1$, say (we
  recall that $n_i \neq 0$).  Henceforth, let us assume that
  $Q \not\subseteq V_i$.  Then $Q \diff V_i$ is a lens, so
  $\iota (Q \diff V_i)$ is a quasi-lens.  Since
  $\ua (Q \diff V_i) \subseteq \ua Q = Q$, $\iota (Q \diff V_i)$ is
  in $\Box^\quasi Q$.  We have
  $\mathcal Q \subseteq \bigcup_{j=1}^{n_i} \Box^\quasi V_{ij} \cup
  \Diamond^\quasi V_i$, and
  $\iota (Q \diff V_i) \not\in \Diamond^\quasi V_i$, since otherwise
  $\cl (Q \diff V_i)$ would intersect $V_i$, so $Q \diff V_i$ would
  intersect $V_i$, which is impossible.  Hence the implication
  $\iota (Q \diff V_i) \in \bigcap_{k \in K} \Diamond^\quasi {Q_k}
  \limp \iota (Q \diff V_i) \in \bigcup_{j=1}^{n_i} \Box^\quasi
  V_{ij}$ holds.  If the succedent holds, then there is a
  $j \in \{1, \cdots, n_i\}$ such that
  $\ua (Q \diff V_i) \subseteq V_{ij}$, so $(i)$ holds.  Otherwise
  the antecedent fails, so there is a $k \in K$ such that
  $\iota (Q \diff V_i) \not\in \Diamond^\quasi {Q_k}$.  Then
  $\cl (Q \diff V_i)$ is disjoint from $Q_k$, in particular
  $Q \diff V_i$ is disjoint from $Q_k$, therefore
  $(Q \cap Q_k) \diff V_i = \emptyset$.  Since $Q_k \subseteq Q$,
  $(ii)$ holds.
  
  Let $I$ be the set of indices $i \in \{1, \cdots, m\}$ such that
  $(ii)$ holds and $\overline I$ be its complement.  For every
  $i \in \overline I$, $(i)$ holds, and we pick an index
  $j_i \in \{1, \cdots, n_i\}$ such that
  $Q \subseteq V_i \cup V_{ij_i}$.  Let
  $V \eqdef \bigcap_{i \in \overline I} (V_i \cup V_{ij_i})$, and
  $\mathcal U \eqdef \Box^\quasi V \cap \bigcap_{i \in I}
  \Diamond^\quasi {V_i}$.

  We claim that $\mathcal Q \subseteq \mathcal U$.  Let $(Q', C')$ be
  an arbitrary quasi-lens in $\mathcal Q$.  For every $i \in I$, there
  is a $k \in K$ such that $Q_k \subseteq V_i$, by definition of $I$.
  Since $(Q', C') \in \mathcal Q \subseteq \Diamond^\quasi {Q_k}$,
  $C'$ intersects $V_i$, so $(Q', C') \in \Diamond^\quasi {V_i}$.  For
  every $i \in \overline I$,
  $(Q', C') \in \mathcal Q \subseteq \Box^\quasi Q$, so
  $Q' \subseteq Q \subseteq V_i \cup V_{ij_i}$.  Since that holds for
  every $i \in \overline I$, $Q' \subseteq V$, hence
  $(Q', C') \in \Box^\quasi V$.  It follows that
  $(Q', C') \in \mathcal U$.

  For every $i \in \{1, \cdots, m\}$, we claim that the set
  $\mathcal U$ is included in
  $\bigcup_{j=1}^{n_i} \Box^\quasi V_{ij} \cup \Diamond^\quasi V_i$.
  Let $(Q', C')$ be an arbitrary quasi-lens in $\mathcal U$.  If $C'$
  intersects $V_i$, then $(Q', C')$ is in
  $\bigcup_{j=1}^{n_i} \Box^\quasi V_{ij} \cup \Diamond^\quasi V_i$.
  This happens notably if $i \in I$, since
  $(Q', C') \in \mathcal U = \Box^\quasi V \cap \bigcap_{i \in I}
  \Diamond^\quasi {V_i}$.  Hence let us assume that $C'$ is disjoint
  from $V_i$, and therefore that $i \in \overline I$.  Since
  $(Q', C') \in \mathcal U$, $Q' \subseteq V$, so $Q'$ is included in
  $V_i \cup V_{ij_i}$.  By condition~2 of the definition of
  quasi-lenses,
  $Q' \subseteq \ua (Q' \cap C') \subseteq \ua ((V_i \cup V_{ij_i})
  \cap C') = \ua (V_{ij_i} \cap C')$ (since $C'$ is disjoint from
  $V_i$) $\subseteq \ua V_{ij_i} = V_{ij_i}$.  Therefore
  $(Q', C') \in \Box^\quasi {V_{ij_i}} \subseteq \bigcup_{j=1}^{n_i}
  \Box^\quasi V_{ij} \cup \Diamond^\quasi V_i$.

  Taking intersections over all $i$, we deduce that
  $\mathcal U \subseteq \mathcal V$, so
  $\mathcal U \subseteq \mathcal W$.  $\mathcal Q$ is non-empty by
  Lemma~\ref{lemma:QL:BoxDiaQ}.  Since
  $\mathcal Q \subseteq \mathcal U$, $\mathcal U$ is non-empty.  This
  allows us to use Lemma~\ref{lemma:QL:base}, item~1, and to rewrite
  the basic open set $\mathcal U$ as an open normal form.
\end{proof}

We finally arrive at the main theorem of this section.  We combine the
finite branching used for the Smyth hyperspace with the leaflessness
used for the Hoare hyperspace in a single tree. The same construction
will prove both of the following statements.

\begin{theorem}
  \label{thm:Chc:QL}
  For every compactly (resp.\ convergence) Choquet-complete space $X$,
  $\QLV (X)$ is compactly (resp.\ convergence) Choquet-complete.
\end{theorem}

\begin{proof}
  If $X$ is empty, so is $\QLV (X)$, and the claim is trivial. Hence
  we assume that $X$ is non-empty. Let $\sigma$ be a compactly winning
  strategy for $\alpha$ on $X$. We will show that the strategy
  constructed below is compactly winning, and that it is convergent
  winning if $\sigma$ is.

  We use the function $\last$ from Section~\ref{sec:smyth}:
  $\last(\beta)$ is the last open set on a non-empty $\beta$-history
  $\beta$, $\last(*)=X$ for the empty history $*$, and
  $\last(F)=\bigcup_{\beta\in F} \last(\beta)$ for a set $F$ of
  $\beta$-histories. We define a memoryful strategy $\mu$ on
  $\QLV (X)$. Its auxiliary datum at round $n$ will be a finite set
  $F^*_n$ of $\beta$-histories on $X$. In every actual $\mu$-play,
  $F^*_n$ will be non-empty, all its histories will be at round $n$,
  namely of the form
  $x_0, V_0, U_0, x_1, V_1, U_1, \cdots, U_{n-1}, x_n, V_n, U_n$, and
  will follow $\sigma$ in the sense that
  $U_k = \sigma(x_0, V_0, U_0, x_1, V_1, U_1, \cdots, U_{k-1}, x_k,
  V_k)$ for every $k \in \{0, 1, \cdots, n\}$; the response will be
  $\mathcal U_n$ where:
  \begin{equation}
    \label{eq:calUn:QL}
    \mathcal U_n\eqdef\Box^\quasi U_n\cap
    \bigcap_{\beta\in F^*_n}\Diamond^\quasi\last(\beta) ,\qquad
    U_n\eqdef\last(F^*_n).
  \end{equation}
  For convenience, let $F^*_{-1} \eqdef \{*\}$, $U_{-1} \eqdef X$, and
  $\mathcal U_{-1} \eqdef \QLV (X)$. Then \eqref{eq:calUn:QL} also
  holds for $n \eqdef -1$.

  Let us consider an $\alpha$-history
  $(Q_0,C_0),\mathcal V_0,\mathcal U_0,\ldots, \mathcal
  U_{n-1},(Q_n,C_n),\mathcal V_n$ and a memory
  $F^*_0,\cdots,F^*_{n-1}$.  We define the image of those two under
  $\mu$ under the assumption that they follow $\mu$, namely that
  $\mu ((Q_0,C_0),\mathcal V_0,\mathcal U_0,\ldots, \mathcal
  U_{k-1},(Q_k,C_k),\mathcal V_k; F^*_0, \cdots, F^*_{k-1}) = (\mathcal
  U_k,F^*_{k})$ for every $k \in \{0, 1, \cdots, n-1\}$.  The other cases do
  not matter, and we define $\mu$ arbitrarily on them.

  We first suppose that $F^*_{n-1}$ is a non-empty finite set of
  $\beta$-histories at round $n-1$ following $\sigma$, and that
  \eqref{eq:calUn:QL} holds at round $n-1$. These conditions hold by
  convention if $n=0$. Since
  $(Q_n,C_n)\in\mathcal V_n\subseteq\mathcal U_{n-1}$, we have
  $Q_n\subseteq U_{n-1}$ and $C_n\cap\last(\beta)\neq\emptyset$ for
  every $\beta\in F^*_{n-1}$.  Using Lemma~\ref{lemma:QL:base},
  item~3, with $W \eqdef U_{n-1}$, we choose an open normal form:
  \begin{equation}
    \label{eq:qlens:normal}
    (Q_n,C_n)\in
    \mathcal N_n\eqdef\Box^\quasi V_n\cap
    \bigcap_{j=1}^{m_n}\Diamond^\quasi V_{nj}
    \subseteq\mathcal V_n,
    \qquad V_n\subseteq U_{n-1}.
  \end{equation}
  Here $m_n\geq1$ and $\emptyset\neq V_{nj}\subseteq V_n$ for every
  $j$.  All choices in the construction are fixed once and for all.

  We build $F^*_n$ in three parts. First, for every
  $x\in Q_n\cap C_n$, we choose a $\beta$-history
  $\beta_{n-1}(x)\in F^*_{n-1}$ such that $x\in\last(\beta_{n-1}(x))$,
  and we form the $\alpha$-history
  $\alpha_n(x) \eqdef \beta_{n-1}(x),x,
  V_n\cap\last(\beta_{n-1}(x))$. Let
  $U_n(x) \eqdef \sigma(\alpha_n(x))$ and
  $\beta_n(x) \eqdef \alpha_n(x),U_n(x)$. By condition~2 of the
  definition of quasi-lenses, and since $Q_n$ is saturated,
  $Q_n=\ua(Q_n\cap C_n)$. The sets $U_n(x)$, for $x\in Q_n\cap C_n$,
  therefore cover $Q_n$: each is upper and contains $x$, hence
  contains $\ua x$. By compactness, there is a finite non-empty subset
  $E_n\subseteq Q_n\cap C_n$ such that
  $Q_n\subseteq\bigcup_{x\in E_n}U_n(x)$. Let
  $F_n^{(1)}=\{\beta_n(x)\mid x\in E_n\}$.

  Second, we extend every history $\beta$ in $F^*_{n-1}$.  Letting
  $\beta$ be fixed, the set $C_n$ intersects $\last(\beta)$. Since
  $Q_n\subseteq V_n$, condition~3 gives
  $C_n\subseteq \cl (V_n\cap C_n)$. As $\last(\beta)$ is open, it
  follows that $C_n\cap V_n\cap\last(\beta)\neq\emptyset$.  We choose
  $y_{n,\beta}$ in this intersection, we let
  $W_{n,\beta} \eqdef V_n\cap\last(\beta)$, and we form the
  $\beta$-history:
  \[
    \gamma_n(\beta)=\beta,y_{n,\beta},W_{n,\beta},
    \sigma(\beta,y_{n,\beta},W_{n,\beta}).
  \]
  We finally let
  $F_n^{(2)} \eqdef \{\gamma_n(\beta)\mid\beta\in F^*_{n-1}\}$.

  Third, for every $j\in\{1,\ldots,m_n\}$, we pick a point
  $z_{nj}\in C_n\cap V_{nj}$.  This exists because of the left part of
  (\ref{eq:qlens:normal}).  Since $V_{nj}\subseteq V_n$ (by definition
  of open normal forms) $\subseteq U_{n-1}$ (by the right part of
  (\ref{eq:qlens:normal})), there is a history
  $\eta_{nj}\in F^*_{n-1}$ with $z_{nj}\in\last(\eta_{nj})$; we pick
  one.  Let $W_{nj} \eqdef V_{nj}\cap\last(\eta_{nj})$.  We form the
  $\beta$-history
  $\delta_n(j)=\eta_{nj},z_{nj},W_{nj},\sigma(\eta_{nj},z_{nj},W_{nj})$.
  Finally, we let $F_n^{(3)} \eqdef \{\delta_n(j)\mid1\leq j\leq m_n\}$.

  We define $F^*_n$ as $F_n^{(1)}\cup F_n^{(2)}\cup F_n^{(3)}$, and
  $U_n$ and $\mathcal U_n$ by \eqref{eq:calUn:QL}; then $\mu$ returns
  $(\mathcal U_n,F^*_n)$. Every new history in $F^*_n$ is a legal
  extension by one round of a history in $F^*_{n-1}$ and follows
  $\sigma$. Moreover, $F^*_n$ is finite and non-empty, and
  $Q_n\subseteq U_n\subseteq V_n$. The first inclusion follows from
  the choice of $E_n$, and the second from the fact that every new
  response is included in $V_n$, whether it is a response $U_n (x)$ as
  in the construction of $F_n^{(1)}$ (included in
  $V_n \cap \last (\beta_{n-1} (x))$, hence in $V_n$),
  $\sigma (\beta, y_{n,\beta}, W_{n,\beta})$ as in the construction of
  $F_n^{(2)}$ (included in $W_{n,\beta} \subseteq V_n$), or
  $\sigma (\eta_{nj}, z_{nj}, W_{nj})$ as in the construction of
  $F_n^{(3)}$ (included in $W_{nj} \subseteq V_{nj} \subseteq V_n$).

  Every last open set of a history $\beta$ in $F^*_n$ intersects
  $C_n$, at the point $x$, $y_{n,\beta}$, or $z_{nj}$ used to define
  it. Hence $(Q_n,C_n) \in \mathcal U_n$.  We argue that
  $\mathcal U_n \subseteq \mathcal V_n$ as follows.  It suffices to
  show that $\mathcal U_n \subseteq \mathcal N_n$.  Let $(Q, C)$ be
  arbitrary in $\mathcal U_n$.  $Q$ is included in $U_n$, and
  recalling that $U_n \subseteq V_n$, we obtain that
  $Q \subseteq V_n$.  In order to show that $C$ intersects $V_{nj}$
  for every $j \in \{1, \cdots, m_n\}$, we use the fact that $C$
  intersects $\last (\beta)$ for every $\beta \in F^*_n$, in
  particular for every $\beta \in F_n^{(3)}$: hence $C$ intersects
  $\last (\delta_n (j)) = \sigma (\eta_{nj}, z_{nj}, W_{nj}) \subseteq
  W_{nj} \subseteq V_{nj}$.  We have shown
  $(Q_n, C_n) \in \mathcal U_n \subseteq \mathcal V_n$, and therefore
  $\mu$ is a legitimate memoryful strategy for $\alpha$.

  Let $\tau$ be any strategy for $\beta$ on $\QLV (X)$, and let us
  consider the $\mu/\tau$ play with associated data
  ${(F^*_n)}_{n\in\nat}$.  Let $p$ delete the last three entries of a
  non-empty $\beta$-history; in particular, $p(x,V,U)=*$. Every
  $\beta$-history of $F^*_n$ extends one in $F^*_{n-1}$, and the
  $F_n^{(2)}$ part of the construction extends every member of
  $F^*_{n-1}$. Hence $p[F^*_n]=F^*_{n-1}$ for every $n \geq 0$.  It
  follows that
  $\mathcal T^\natural \eqdef \{*\} \cup \bigcup_{n\in\nat}F^*_n$, with
  predecessor map $p$, is a finitely branching, leafless tree. Its
  level~$0$ is $\{*\}$, and $L_{n+1}(\mathcal T^\natural)=F^*_n$. In
  particular, every vertex lies on some infinite branch, and
  $\mathcal B_\infty(\mathcal T^\natural)$ is non-empty.

  Let $f \colon \mathcal T^\natural \to\Open(X)$ map $\beta$ to
  $\last(\beta)$ and $*$ to $X$. Then $\beta\to\beta'$ implies
  $f(\beta')\subseteq f(\beta)$. Every infinite branch
  $\varsigma \eqdef (*\to\beta_0\to\beta_1\to\cdots)$ is a
  $\sigma$-play.  Since $\sigma$ is compactly winning, the sets
  $f(\beta_n)$ form a base of open neighborhoods of a non-empty
  compact saturated set
  $\hat f(\varsigma) \eqdef \bigcap_{n\in\nat}f(\beta_n)$. By
  Lemma~\ref{lemma:B(T):f}, items~2 and~3,
  \begin{equation}
    \label{eq:qlens:Q}
    Q \eqdef \bigcup_{\varsigma \in \mathcal B_\infty(\mathcal
      T^\natural)}\hat f (\varsigma)
  \end{equation}
  is compact saturated, and ${(U_n)}_{n\in\nat}$ is a base of open
  neighborhoods of $Q$. Here the level~$n+1$ union in
  Lemma~\ref{lemma:B(T):f} is exactly $U_n$; omitting the root level
  does not change the neighborhood base property.

  Let:
  \begin{align*}
  \mathcal Q_\infty \eqdef \Box^\quasi Q \cap \bigcap_{\varsigma \in
    \mathcal B_\infty (\mathcal T^\natural)} \Diamond^\quasi {\hat f
    (\varsigma)}.
  \end{align*}
  $\mathcal Q_\infty$ is a compact normal form:
  $\mathcal B_\infty (\mathcal T^\natural)$ is non-empty because
  $\mathcal T^\natural$ is leafless, and for every
  $\varsigma \in \mathcal B_\infty (T^\natural)$,
  $\hat f (\varsigma) \subseteq Q$, by definition of $Q$.  Since
  $\mathcal Q_\infty$ is a compact normal form,
  Lemma~\ref{lemma:QL:BoxDiaQ} tells us that $\mathcal Q_\infty$ is
  non-empty and compact saturated in $\QLV (X)$.

  We claim that ${(\mathcal U_n)}_{n \in \nat}$ is a base of open
  neighborhoods of $\mathcal Q_\infty$.  Every open neighborhood of
  $\mathcal Q_\infty$ in $\QLV X$ contains an open normal form
  $\mathcal W \eqdef \Box^\quasi W \cap \bigcap_{k=1}^p
  \Diamond^\quasi {W_k}$ containing $\mathcal Q_\infty$ by
  Lemma~\ref{lemma:QL:base:Q}, and it suffices to show that this open
  normal form contains some $\mathcal U_n$.  By
  Lemma~\ref{lemma:QL:basic:inclusion}, and since
  $\mathcal Q_\infty \subseteq \mathcal W$, we must have $Q \subseteq W$ and
  for every $k \in \{1, \cdots, p\}$, there must be an infinite branch
  $\varsigma \in \mathcal B_\infty (\mathcal T^\natural)$ such that
  $\hat f (\varsigma) \subseteq W_k$.
  \begin{itemize}
  \item By Lemma~\ref{lemma:B(T):f}, item~3, the sets
    $\bigcup_{\beta \in L_{n+1} (\mathcal T^\natural)} f (\beta) =
    \bigcup_{\beta \in F^*_n} \last (\beta) = \last (F^*_n)$ form a
    base of open neighborhoods of $Q$ in $X$, so
    $\last (F^*_{n_0}) \subseteq W$ for some $n_0 \in \nat$.  Since
    $\beta \to \beta'$ implies $f (\beta') \subseteq f (\beta)$, and
    every history $\beta'$ in $F^*_{n+1}$ extends some history $\beta$
    of $F^*_n$, $\last (F^*_{n+1}) \subseteq \last (F^*_n)$ for every
    $n \in \nat$.  Therefore $\last (F^*_n) \subseteq W$ for every
    $n \geq n_0$.
  \item For every $k \in \{1, \cdots, p\}$, we have seen that there is
    an infinite branch
    $\varsigma \in \mathcal B_\infty (\mathcal T^\natural)$ such that
    $\hat f (\varsigma) \subseteq W_k$.  Let us write $\varsigma$ as
    $* \to \beta_0 \to \cdots \to \beta_n \to \cdots$.  Since the open
    sets $f (\beta_m)$ form a base of open neighborhoods of
    $\hat f (\varsigma)$, we must have $f (\beta_{n_k}) \subseteq W_k$
    for some $n_k \in \nat$.  Then $f (\beta_n) \subseteq W_k$ for
    every $n \geq n_k$.  We note that $\beta_n \in F^*_n$.  In other
    words, for every $n \geq n_k$, there is a history
    $\beta \in F^*_n$ such that $f (\beta) \subseteq W_k$, and this
    holds for every $k \in \{1, \cdots, p\}$.
  \end{itemize}
  Let $n$ be larger that or equal to $n_0$ and $n_1$, \ldots, $n_p$.
  By Lemma~\ref{lemma:QL:basic:inclusion},
  $\mathcal U_n = \Box^\quasi {\last (F^*_n)} \cap \bigcap_{\beta \in
    F^*_n} \Diamond^\quasi {\last (\beta)}$ is included in
  $\Box^\quasi W \cap \bigcap_{k=1}^p \Diamond^\quasi {W_k} = \mathcal
  W$.  This shows that ${(\mathcal U_n)}_{n \in \nat}$ is a base of
  open neighborhoods of $\mathcal Q_\infty$, and therefore that $\mu$
  is compactly winning.

  Finally, let us assume that $\sigma$ is convergent winning.  For
  every $\varsigma \in \mathcal B_\infty (\mathcal T^\natural)$,
  $\hat f (\varsigma)$ is the intersection of a family of open sets
  that form a base of open neighborhoods of some point $x_\varsigma$,
  so $\hat f (\varsigma) = \ua x_\varsigma$.  Let
  $A \eqdef \{x_\varsigma \mid \varsigma \in \mathcal B_\infty
  (\mathcal T^\natural)\}$ and $C \eqdef \cl (A)$.
  By~\eqref{eq:qlens:Q},
  $Q = \bigcup_{\varsigma \in \mathcal B_\infty (\mathcal T^\natural)}
  \ua x_\varsigma = \ua A$.  Let $L \eqdef Q \cap C$.  Since
  $\mathcal T^\natural$ is leafless,
  $\mathcal B_\infty (\mathcal T^\natural)$ is non-empty, so $L$ is a
  lens.  We note that $A \subseteq L$.  In particular,
  $Q = \ua A \subseteq \ua L$ and $C = \cl (A) \subseteq \cl (L)$.
  Conversely, $\ua L = \ua (Q \cap C) \subseteq \ua Q = Q$ and
  $\cl (L) = \cl (Q \cap C) \subseteq \cl (C) = C$, so $\ua L = Q$ and
  $\cl (L) = C$.  Therefore $(Q, C) = \iota (L)$, hence $(Q, C)$ is a
  quasi-lens.

  It remains to see that $\mathcal Q_\infty$ is the upward closure of $(Q, C)$
  in $\QLV (X)$: we know that ${(\mathcal U_n)}_{n \in \nat}$ is a
  base of open neighborhoods of the compact subset $\mathcal Q_\infty$
  of $\QLV (X)$, and this entails that it will be a base of open
  neighborhoods of the point $(Q, C)$ of $\QLV (X)$, hence that $\mu$
  is convergent winning.

  In one direction, $(Q, C) \in \mathcal Q_\infty$; it suffices to
  verify that ($Q \subseteq Q$ and) for every
  $\varsigma \in \mathcal B_\infty (\mathcal T^\natural)$, $C$
  intersects $\hat f (\varsigma)$, and it indeed does, at
  $x_\varsigma$.  Therefore the upward closure of $(Q, C)$ is included
  in $\mathcal Q_\infty$.  In the other direction, let $(Q', C')$ be
  an arbitrary element of $\mathcal Q_\infty$.  Then $Q' \subseteq Q$
  and $C'$ intersects $\hat f (\varsigma) = \ua x_\varsigma$ for every
  $\varsigma \in \mathcal B_\infty (\mathcal T^\natural)$.  Since $C'$
  is closed hence lower, it contains every $x_\varsigma$, so
  $C \subseteq C'$.  Therefore
  $(Q, C) \mathrel{(\supseteq \times \subseteq)} (Q', C')$.  We
  remember that $\supseteq \times \subseteq$ is the specialization
  ordering of $\QLV (X)$, and this allows us to conclude.
\end{proof}

The following example shows that Theorem~\ref{thm:Chc:QL} does not
extend to Choquet-completeness.

\begin{example}
  \label{exa:QL:Choquet:no}
  There are Choquet-complete spaces $X$ such that $\QLV (X)$ is not
  Choquet-complete.  Hol{\'a} and Zsilinszky exhibit a nonempty
  Hausdorff Choquet-complete space $X$ whose Vietoris hyperspace
  $K(X)$ is of first category in itself \cite[Example~2.7]{hola10a}.
  Since $X$ is Hausdorff, $\QLV(X) \cong \Plotkinn (X) \cong K(X)$,
  with the first homeomorphism given by
  \cite[Theorem~6.3]{GL:hal-04018812}; hence $\QLV (X)$ is not Baire
  and therefore not Choquet-complete.
\end{example}

%%% Local Variables:
%%% TeX-master: "choquet game"
%%% End:

\section{\v{C}ech-completeness}
\label{sec:cech-complete}

We use \v{C}ech-completeness \cite[Exercise~7.6.21]{goubault13a}.
Given an open cover $\mathcal C$ of a space $X$, let us say that a set
$F$ is \emph{$\mathcal C$-small} if and only if $F \subseteq V$ for
some $V \in \mathcal C$.  A space $X$ is \emph{\v{C}ech-complete} if
and only if there is a sequence ${(\mathcal C_n)}_{n\in\nat}$ of open
covers of $X$ such that for every filtered family $(F_j)_{j\in J}$ of
non-empty closed subsets, if for every $n \in \nat$, there is a
$j \in J$ such that $F_j$ is $\mathcal C_n$-small, then
$\bigcap_{j \in J} F_j \neq \emptyset$.  For example, every complete
metric space is \v{C}ech-complete, where $\mathcal C_n$ is an open
cover by all open balls with radius $1/2^n$, and then the condition on
$(F_j)_{j\in J}$ reduces to the well-fact, known as Cantor's theorem,
that if the diameters of $F_j$ can be made arbitrarily small, then
$\bigcap_{j \in J} F_j \neq \emptyset$.

Motivated by \cite[Exercise~7.6.21]{goubault13a}, which states that
every regular \v{C}ech-complete space is Choquet-complete, we obtain
the following stronger result.

\begin{theorem}
  \label{thm:regular:Cech}
  Every regular \v{C}ech-complete space $X$ is compactly
  Choquet-complete.  We can even require the compactly winning
  strategy to be stationary.
\end{theorem}
\begin{proof}
  Let $(\mathcal C_n)_{n \in \nat}$ be a sequence of open covers
  witnessing the \v{C}ech-completeness of $X$, as described above.
  % Thus every filtered family $(F_j)_{j \in J}$ of non-empty closed
  % subsets of $X$ has non-empty intersection whenever, for every
  % $n \in \nat$, some $F_j$ is included in some member of
  % $\mathcal C_n$.

  We define a stationary strategy $\sigma$ for $\alpha$.  For every
  non-empty open subset $V$ of $X$, let $m(V)$ be the least
  $n \in \nat$ such that $V$ is not included in any member of
  $\mathcal C_n$, if there is one, and let $m(V) \eqdef \infty$
  otherwise.  We order $\nat$ with its usual ordering, and consider
  $\infty$ to be larger than any natural number.  Given $x \in V$, if
  $m(V)<\infty$, we pick a member $W$ of $\mathcal C_{m(V)}$
  containing $x$; if $m(V)=\infty$, put $W \eqdef X$.  By regularity,
  we can choose an open set $\sigma(x,V)$ such that:
  \[
    x \in \sigma(x,V) \subseteq \cl(\sigma(x,V))
      \subseteq V \cap W.
  \]
  We fix these choices once and for all for each pair $(x,V)$.  This
  defines a stationary strategy.

  Let us consider any play $x_0,V_0,U_0,x_1,V_1,U_1,\cdots$ in which
  $\alpha$ follows $\sigma$, in the sense that
  $U_n = \sigma(x_0, V_0, U_0, x_1, V_1, U_1, \cdots, U_{n-1}, x_n,
  V_n)$ for every $n \in \nat$.  Let $F_n \eqdef \cl(U_n)$ for every
  $n \in \nat$.  If $m (V_n)<\infty$, then $U_n$ is included in a
  member of each of $\mathcal C_0,\ldots,\mathcal C_{m(V_n)}$.  Since
  $V_{n+1}\subseteq U_n$, it follows that $m(V_{n+1})\geq m(V_n)+1$.
  If $m(V_n)=\infty$, then $m(V_{n+1})=\infty$.  Hence $m(V_n)\geq n$
  for every $n \in \nat$.  It follows that $F_n$ is included in some
  member of $\mathcal C_n$: if $m(V_n)=n$, this is part of the choice
  of $\sigma(x_n,V_n)$; if $m(V_n)>n$, then $V_n$ itself is included
  in some member of $\mathcal C_n$, and $F_n\subseteq V_n$.

  We also have
  \[
    F_{n+1}\subseteq V_{n+1}\subseteq U_n\subseteq F_n
  \]
  for every $n \in \nat$.  Therefore $(F_n)_{n\in\nat}$ is a filtered
  family of non-empty closed subsets of $X$, and $F_n$ is
  $\mathcal C_n$-small for every $n \in \nat$.  By
  \v{C}ech-completeness,
  $Q_\infty \eqdef \bigcap_{n\in\nat}F_n = \bigcap_{n\in\nat}U_n$ is
  non-empty.  % The equality follows from
  % $F_{n+1}\subseteq U_n\subseteq F_n$.
  In particular, $Q_\infty$ is closed, and it is saturated since it is
  an intersection of open sets.

  We claim that $Q_\infty$ is compact.  Let $(W_i)_{i\in I}$ be a
  family of open subsets of $X$ covering $Q_\infty$, and suppose that
  no finite subfamily covers $Q_\infty$.  For every finite subset $J$
  of $I$, let $E_J \eqdef Q_\infty \diff \bigcup_{i\in J}W_i.$ These
  sets form a filtered family of non-empty closed subsets of $X$.  For
  every $n\in\nat$, each $E_J$ is included in $Q_\infty\subseteq F_n$,
  hence is $\mathcal C_n$-small.  By \v{C}ech-completeness, their
  intersection is non-empty, whereas
  $\bigcap_{\substack{J\subseteq I\\J\text{ finite}}} E_J = Q_\infty
  \diff \bigcup_{i\in I}W_i = \emptyset.$ This contradiction proves
  the claim.

  Finally, let $W$ be any open neighborhood of $Q_\infty$.  If no
  $F_n$ were included in $W$, then $(F_n\diff W)_{n\in\nat}$ would be
  a filtered family of non-empty closed subsets of $X$, and
  $F_n \diff W$ would again be $\mathcal C_n$-small for every
  $n \in \nat$.  By \v{C}ech-completeness, its intersection would be
  non-empty, contradicting
  \[
    \bigcap_{n\in\nat}(F_n\diff W)=Q_\infty\diff W=\emptyset.
  \]
  Thus $F_n\subseteq W$ for some $n\in\nat$, and therefore
  $U_n\subseteq W$.  Since every $U_n$ contains $Q_\infty$,
  $(U_n)_{n\in\nat}$ is a base of open neighborhoods of the
  non-empty compact saturated set $Q_\infty$.  Hence $\sigma$
  is a stationary compactly winning strategy.
\end{proof}

Let us give a counterexample showing that the converse of
Theorem~\ref{thm:regular:Cech} fails, even among regular Hausdorff
spaces.  We need the following lemma.

\begin{lemma}
  \label{lemma:coherent:Cech}
  Every $G_\delta$ subspace of a coherent, well-filtered, locally
  compact space is \v{C}ech-complete.
\end{lemma}
\begin{proof}
  Let $Z$ be a coherent, well-filtered, locally compact space, and let
  $X$ be a $G_\delta$ subspace of $Z$.  We write $X$ as
  $\bigcap_{n\in\nat}W_n$, where each $W_n$ is open in $Z$.  For every
  $n\in\nat$, let:
  \[
    \mathcal C_n\eqdef
    \{\intt_Z(Q)\cap X\mid
      Q\text{ compact saturated in }Z,\ Q\subseteq W_n\}.
  \]
  This is an open cover of $X$: for every $x\in X\subseteq W_n$,
  local compactness provides a compact saturated subset $Q$ of $Z$
  such that $x\in\intt_Z(Q)\subseteq Q\subseteq W_n$.

  Let $(F_j)_{j\in J}$ be a filtered family of non-empty closed
  subsets of $X$ such that, for every $n\in\nat$, some $F_j$ is
  $\mathcal C_n$-small.  Let us pick a $j_n\in J$ and a compact
  saturated subset $Q_n$ of $Z$ such that
  $F_{j_n}\subseteq\intt_Z(Q_n)\cap X,$ and $Q_n\subseteq W_n.$ By
  repeated use of filteredness, for every $j\in J$ and $n\in\nat$,
  there is a $k\in J$ such that
  $\emptyset\ne F_k \subseteq F_j\cap F_{j_0}\cap\cdots\cap F_{j_n}
  \subseteq F_j\cap\bigcap_{i=0}^nQ_i.$ In particular, every
  $\bigcap_{i=0}^nQ_i$ is non-empty.  These sets are compact saturated
  by coherence, and form a decreasing sequence.  Since $Z$ is
  well-filtered,
  $Q_\infty\eqdef\bigcap_{n\in\nat}Q_n
  \subseteq\bigcap_{n\in\nat}W_n=X$ is compact saturated.

  We claim that $Q_\infty\cap\cl_Z(F_j)$ is non-empty for every
  $j\in J$.  Otherwise, $Q_\infty\subseteq Z\diff\cl_Z(F_j)$ for some
  $j \in K$, and well-filteredness yields an $n\in\nat$ such that
  $\bigcap_{i=0}^nQ_i\subseteq Z\diff\cl_Z(F_j).$ This contradicts the
  fact, proved above, that $F_j\cap\bigcap_{i=0}^nQ_i$ is non-empty.

  Since $F_j$ is closed in $X$, $\cl_Z(F_j)\cap X=F_j$.
  As $Q_\infty\subseteq X$, it follows that $Q_\infty\cap\cl_Z(F_j)=Q_\infty\cap F_j.$ Hence $(Q_\infty\cap F_j)_{j\in J}$ is a filtered family of
  non-empty closed subsets of the compact space $Q_\infty$.
  Every finite intersection contains a member of this family,
  so it is non-empty.  Compactness therefore gives
$\emptyset\ne \bigcap_{j\in J}(Q_\infty\cap F_j) \subseteq\bigcap_{j\in J}F_j.$ This proves that $X$ is \v{C}ech-complete.
\end{proof}

Our counterexample is a construction due to Chaber, \v{C}oban and
Nagami \cite[Example~2.9]{CCN74}, which we recall below.  We then show
that it is domain-complete, hence LCS-complete, hence compactly
Choquet-complete.

\begin{example}\cite[Example~2.9]{CCN74}
  \label{exa:regular:LCS:not:Cech}
  Let $\omega_1$ be the first uncountable ordinal, and let
  $\mathcal S$ be a maximal family of strictly increasing maps
  $s\colon\nat\to\omega_1$ such that $s(\nat)\cap t(\nat)$ is finite
  whenever $s,t\in\mathcal S$ are distinct.  Let $X$ be the disjoint
  union of
  $A\eqdef\{a_s\mid s\in\mathcal S\}\ \text{and}\
  D\eqdef\{d_{\alpha,H}\mid \alpha<\omega_1,\ H\subseteq\mathcal
  S\text{ finite}\}$, where $a_s$ and $d_{\alpha, H}$ are all pairwise
  distinct.  Every point of $D$ is isolated. For each
  $s\in\mathcal S$, a base of open neighborhoods of $a_s$ is given by
  \begin{align}
    \label{eq:Usn}
    U_{s,n}
    & \eqdef \{a_s\}\cup \left\{d_{s (m),H}\in D\ \middle|\ s\in
      H, m\geq n \right\}
  \end{align}
  for every $n \in \nat$.  Then $X$ is regular Hausdorff and
  domain-complete, and really a $G_\delta$ subspace of an algebraic
  dcpo, but it is not \v{C}ech-complete.
\end{example}

\begin{proof}
  The fact that it is regular and not \v{C}ech-complete is
  from~\cite[Example~2.9]{CCN74}.  Let us show that $X$ is a
  $G_\delta$ subspace of an algebraic dcpo.

  Let $P$ be obtained as the disjoint union of $X$ with
  $\mathcal S \times \nat$.  We order $P$ as follows.  All the points
  of $X$ are pairwise incomparable: this is the specialization
  ordering of $X$, and the extra points
  $(s, n) \in \mathcal S \times \nat$ will be added below $X$.  We
  organize these as \emph{columns}
  $(s, 0) \leq (s, 1) \leq \cdots \leq (s, n) \leq \cdots$ (and we
  will call this column $C_s$), with $a_s$ above all points in that
  column, and also $d_{\alpha, H}$ provided that
  $d_{\alpha, H} \in U_{s, n}$.  Explicitly, the ordering on $P$ is
  defined as follows:
  \begin{align*}
    x \leq y & \quad\Longleftrightarrow\quad x=y
    & \text{if }x, y \in X \\
    (s, n) \leq (t, m)
             &\quad\Longleftrightarrow\quad s=t\text{ and }n\leq m\\
    (s, n) \leq a_t
             &\quad\Longleftrightarrow\quad s=t\\
    (s, n)\leq d_{\alpha,H}
             &\quad\Longleftrightarrow\quad d_{\alpha,H}\in U_{s,n}\\
    x \not\leq (s, n) && \text{for all }x \in X \text{ and } (s, n)
                         \in \mathcal S \times \nat.
  \end{align*}
  Note that all points of $X$ are maximal.  We omit the proof that
  $\leq$ is a partial ordering.  Among the many cases to be checked,
  one that stands out is the following case for transitivity: if
  $(s, n) \leq (s, m) \leq d_{\alpha, H}$ then
  $(s, n) \leq d_{\alpha, H}$.  We prove it by noting that
  $(s, n) \leq (s, m)$ implies $n \leq m$, that
  $(s, m) \leq d_{\alpha, H}$ implies $d_{\alpha, H} \in U_{s,m}$, and
  we conclude since $U_{s,m}\subseteq U_{s,n}$.

  Let us a say that a subset $E$ of a column $C_s$ is \emph{bounded}
  if and only $\{n \in \nat \mid (s, n) \in E\}$ is bounded, and
  \emph{unbounded} otherwise.

  We claim that $P$ is a dcpo.  Let $E$ be a directed subset of $P$.
  If $E$ is \emph{trivial}, in other words, if it has a largest
  element, then its supremum exists in $P$.  Hence let us assume that
  $E$ is not trivial.  $E$ cannot contain any point $x$ of $X$, since
  $x$ would then be largest in $E$.  Let us pick an element
  $(s, m) \in E$.  For every $(s', m') \in E$, $(s, m)$ and $(s', m')$
  have a common upper bound, which is not in $X$, hence if of the form
  $(t, p)$, and therefore $s=s'=t$.  In other words, $E$ is included
  in column $C_s$.  $E$ is unbounded, otherwise $E$ would be trivial.
  This entails that no $d_{\alpha, H}$ is an upper bound of $E$: if
  $(s, n) \leq d_{\alpha, H}$, then $d_{\alpha,H} \in U_{s,n}$, so
  $\alpha=s(m)$ for some $m \geq n$, and that would entail that $E$ is
  bounded.  Hence the only upper bound of $E$ is $a_s$, which is then
  its supremum in $P$.

  Every pair $(s,n)$ is finite. Indeed, for every directed subset $E$
  of $P$, if $(s, n)\leq\sup E$ and $E$ is not trivial, then $E$ is an
  unbounded subset of $C_s$, as we have just seen; then $(s, n)$ is
  below some element $(s, m)$ of $E$. The case where $E$ is trivial is
  immediate. Every point $d_{\alpha,H}$ is finite as well, since a
  directed set with supremum $d_{\alpha,H}$ must have $d_{\alpha,H}$
  as its largest element: we have seen that no non-trivial subset $E$
  of $P$ has any $d_{\alpha,H}$ as upper bound.  Finally, $a_s$ is the
  supremum of the directed set $C_s$.  Therefore $P$ is algebraic.

  A base for its Scott topology consists of the sets $\ua (s, n)$ and
  $\ua d_{\alpha,H}$, and:
  \[
    \ua (s, n)\cap X=U_{s,n},
    \qquad
    \ua d_{\alpha,H} \cap X=\{d_{\alpha,H}\}.
  \]
  Hence the subspace topology on $X$ is precisely the topology defined
  by the basic subsets~\eqref{eq:Usn}. For every $n\in\nat$, let
  $W_n\eqdef D\cup\bigcup_{s\in\mathcal S}\ua (s, n).$ This is
  Scott-open, since the sets $\ua (s, n)$ and the singletons
  $\ua d_{\alpha,H}=\{d_{\alpha,H}\}$ are Scott-open.  Moreover,
  $W_n=X\cup\{(s, m)\mid s\in\mathcal S,\ m\geq n\},\ \text{and}\
  X=\bigcap_{n\in\nat}W_n$.
    
  Therefore $X$ is domain-complete, and hence LCS-complete. Since $X$
  is Hausdorff, it is coherent.  By Lemma~\ref{lemma:coherent:Cech},
  $X$ cannot be homeomorphic to a $G_\delta$ subspace of a coherent,
  well-filtered, locally compact space, since it is not
  \v{C}ech-complete.  In particular, it cannot be a $G_\delta$
  subspace of a stably (locally) compact space.  (We have exhibited
  $X$ as a $G_\delta$ subspace of an algebraic dcpo $P$, and $P$ is in
  particular well-filtered and locally compact: what fails is
  necessarily that $P$ is not coherent.)
\end{proof}

\begin{remark}
  \label{rem:regular:LCS:not:Cech}
  Example~\ref{exa:regular:LCS:not:Cech} also provides negative
  answers to Questions~(ix) and~(iv) of \cite{DGJL-isdt19}.  The
  former asks whether every regular LCS-complete space is
  \v{C}ech-complete, and the latter whether every coherent
  LCS-complete space is a $G_\delta$ subspace of a stably (locally)
  compact space.  % A topological space is \emph{coherent} if the
% intersection of any two compact saturated subsets is compact.  Every
% Hausdorff space is coherent.  A space is \emph{stably locally compact}
% if it is locally compact, sober, and coherent, and \emph{stably
%   compact} if it is moreover compact.  
\end{remark}
\section{Consonance}
\label{sec:consonance}

The notion of consonance is due to Gabriele Greco, Szymon Dolecki and
Alojzy Lechicki \cite{dolecki1995when}.  Given a topological space
$X$, we can equip the lattice $\Open (X)$ with the Scott topology of
inclusion, or with the topology generated by the sets
$\blacksquare Q \eqdef \{V \in \Open(X) \mid Q \subseteq V\}$, where
$Q$ ranges over the compact saturated subsets of $X$.  It is easy to
see that $\blacksquare Q$ is always Scott-open, so the former topology
is finer than the latter.  The space $X$ is \emph{consonant} if these
two topologies on $\Open (X)$ coincide.  Equivalently, $X$ is
consonant if and only if for every Scott-open family $\mathcal F$ of
open subsets of $X$ (namely, $\mathcal F \in \Open (\Open(X))$, where
the inner $\Open (X)$ has the Scott topology), and for every
$V \in \mathcal F$, there exists $Q\in \Smythz (X)$ such that
$V \in \blacksquare Q \subseteq \mathcal F$.

Let us write $[X \to Y]$ for the set of continuous maps from a
topological space $X$ to a topological space $Y$.  There are several
topologies one can put on $[X \to Y]$, among which the compact-open
topology and the Isbell topology, see \cite[Section~5.4]{goubault13a}.
It turns out that these two coincide, for every space $Y$, if and only
if $X$ is consonant \cite[Exercise 5.4.12]{goubault13a}.  The same
exercise shows that every locally compact space is consonant.  Every
regular \v{C}ech-complete space is consonant~\cite[Theorem
4.1]{dolecki1995when} and every LCS-complete space is
consonant~\cite[Proposition 12.1]{DGJL-isdt19}.  The latter
generalizes as follows.

\begin{theorem}
  \label{Choquetconsonant}
  Let $X$ be a compactly Choquet-complete space.  For every
  $\mathcal F \in \Open (\Open (X))$ and for every $V \in \mathcal F$,
  there is a compact $G_\delta$ subset $Q$ of $X$ such that
  $V \in \blacksquare Q \subseteq \mathcal F$.  In particular, every
  compactly Choquet-complete space is consonant.
\end{theorem}
\begin{proof}
  Let $\sigma$ be a compactly winning strategy for $\alpha$ on $X$.
  Let $\mathcal F \in \Open (\Open (X))$ and $V \in \mathcal F$.  We
  build a finitely branching tree $\mathcal T$ of $\beta$-histories as
  follows.  We will maintain the invariant that
  $U_n \eqdef \bigcup_{\beta \in L_n (\mathcal T)} \last (\beta)$ is
  in $\mathcal F$ and is included in $V$, where $\last$ is the last
  open set $U_n$ on the $\beta$-history $\beta$ if $n \geq 1$, and $V$
  itself if $n=0$.
  
  The root $*$ is the empty $\beta$-history, and the predecessor map
  is as usual: $p (x_0, V_0, U_0, \cdots, x_n, V_n, \allowbreak U_n)$
  is $x_0, V_0, U_0, \cdots, \allowbreak x_{n-1}, V_{n-1}, U_{n-1}$
  provided that $n \geq 1$.  We build the set $L_n (\mathcal T)$ of
  vertices of $\mathcal T$ at level $n$ by induction on $n$, in such a
  way as to maintain the invariant.  When $n=0$, there is just one
  vertex at level $0$, and this is the root $*$.  When $n \geq 1$, for
  every $\beta \in L_{n-1} (\mathcal T)$, we form the $\alpha$-history
  $\beta, x, \last (\beta))$ obtained by letting player $\beta$ play
  an arbitrary point $x \in \last (\beta)$ and the open set
  $\last (\beta)$ itself, and we compute
  $\sigma (\beta, x, \last (\beta))$; varying $x$, we obtain that
  $\bigcup_{x \in \last (\beta)} \sigma (\beta, x, \last (\beta)) =
  \last (\beta)$.  It follows that we can write
  $U_{n-1} \eqdef \bigcup_{\beta \in L_{n-1} (\mathcal T)} \last
  (\beta)$ as
  $\bigcup_{\beta \in L_{n-1} (\mathcal T), x \in \last (\beta)}
  \sigma (\beta, x, \last (\beta))$.  The union of any family of sets
  ${(A_i)}_{i \in I}$ can be written as the directed union of the
  family ${(\bigcup_{i \in J} A_i)}_{J \text{ finite } \subseteq I}$.
  Since $U_{n-1} \in \mathcal F$ by induction hypothesis, it follows
  that there is a finite set $P_n$ of pairs $(\beta, x)$ with
  $\beta \in L_{n-1} (\mathcal T)$ and $x \in \last (\beta)$ such that
  $\bigcup_{(\beta, x) \in P_n} \sigma (\beta, x, \last (\beta)) \in
  \mathcal F$.  Equivalently, for every
  $\beta \in L_{n-1} (\mathcal F)$, there is a finite set $X_\beta$ of
  points of $\last (\beta)$ such that
  $\bigcup_{\beta \in L_{n-1} (\mathcal T), x \in X_\beta} \sigma
  (\beta, x, \last (\beta)) \in \mathcal F$.  We define the vertices
  of $L_n (\mathcal T)$ as the $\beta$-histories
  $\beta, x, \last (\beta), \sigma (\beta, x, \last (\beta))$, where
  $\beta \in L_{n-1} (\mathcal T)$ and $x \in X_\beta$.  In other
  words, the successors of each $\beta \in L_{n-1} (\mathcal T)$ in
  $\mathcal T$ are the $\beta$-histories
  $\beta, x, \last (\beta), \sigma (\beta, x, \last (\beta))$, where
  $x$ ranges over the finite set $X_\beta$.  We have just proved that
  $U_n \eqdef \bigcup_{\beta' \in L_n (\mathcal T)} \last (\beta')$,
  which is equal to
  $\bigcup_{\beta \in L_{n-1} (\mathcal T), x \in X_\beta} \sigma
  (\beta, x, \last (\beta))$, is in $\mathcal F$.  It is included in
  $V$ because for all $\beta \in L_{n-1} (\mathcal T)$ and
  $x \in X_\beta$,
  $\sigma (\beta, x, \last (\beta)) \subseteq \last (\beta) \subseteq
  V$.  Hence the invariant is maintained.

  Let $f \eqdef \last \colon \mathcal T \mapsto \Open (X)$.  Since
  $\sigma$ is compactly Choquet-winning, $f$ satisfies the assumptions
  of Lemma~\ref{lemma:B(T):f}, and therefore
  $Q \eqdef \bigcup_{b \in \mathcal B_\infty (\mathcal T)} \hat f (b)$
  is compact saturated in $X$ by item~2 of that lemma.  For every
  infinite branch $b$, $\hat f (b) \subseteq f (*) = \last (*) = V$,
  so $Q \subseteq V$.

  By Lemma~\ref{lemma:B(T):f}, item~3, the sets
  $\bigcup_{\beta \in L_n (\mathcal T)} \last (\beta)$ form a base of
  open neighborhoods of $Q$ as $n$ varies.  In particular, $Q$ is
  equal to the intersection of these countably many open sets, and is
  therefore $G_\delta$.  Also, for every open neighborhood $W$ of $Q$
  in $X$, there is an $n \in \nat$ such that
  $\bigcup_{\beta \in L_n (\mathcal T)} \last (\beta) \subseteq W$.
  We have seen that
  $\bigcup_{\beta \in L_n (\mathcal T)} \last (\beta)$ is in
  $\mathcal F$.  Because $\mathcal F$ is Scott-open in $\Open (X)$, it
  is upper, so $W \in \mathcal F$.  Since $W$ is arbitrary, we have
  just shown that $\blacksquare Q \subseteq \mathcal F$.
\end{proof}

\begin{remark}
  \label{rem:Cech:consonance}
  Combining Theorem~\ref{thm:regular:Cech} with
  Theorem~\ref{Choquetconsonant}, we obtain a new proof of the
  Dolecki--Greco--Lechicki theorem
  \cite[Theorem~4.1]{dolecki1995when}: every regular \v{C}ech-complete
  space is consonant.  In fact, Corollary~\ref{corl:odot:cons} below
  shows that every such space is $\odot$-consonant.
\end{remark}

The topological coproduct of two consonant spaces fails to be
consonant in general~\cite[Example 6.12]{Nogura96}, which leads to the
following definition: a topological space $X$ is
\emph{$\odot$-consonant} if and only if $n \odot X$ is consonant for
every $n \in \nat$ \cite[Definition 13.1]{DGJL-isdt19}.  Here
$n \odot X$ is the coproduct of $n$ identical copies of $X$.  Every
$\odot$-consonant space is consonant.

One use of this notion is that the compact-open topology on the space
$[X \to \creal]$ coincides with the Scott topology, provided that $X$
is $\odot$-consonant \cite[Corollary~13.5]{DGJL-isdt19}.  (We write
$\creal$ for $\Rp \cup \{\infty\}$, with $\infty$ larger than every
element of $\Rp$, and with the Scott topology of the resulting
ordering.)  The following is now easy, and generalizes Lemma 13.2 of
\cite{DGJL-isdt19}, which states the same thing for LCS-complete
spaces.

\begin{corollary}
  \label{corl:odot:cons}
  Every compactly Choquet-complete space is $\odot$-consonant.
\end{corollary}
\begin{proof}
  Given a compactly Choquet-complete space $X$, $n \odot X$ is
  compactly Choquet-complete for every $n \in \nat$ by
  Corollary~\ref{corl:coprod}, hence consonant by
  Theorem~\ref{Choquetconsonant}.
\end{proof}

\section{Choquet-Wilker Spaces}
\label{sec:choq-wilk-spac}

A family $\mathcal K$ of subsets of a topological space is \emph{rich}
if and only if for all open subsets $U_1$ and $U_2$ of $X$, for every
$Q \in \mathcal K$ such that $Q \subseteq U_1 \cup U_2$, there are
elements $Q_1, Q_2 \in \mathcal K$ such that $Q_1 \subseteq U_1$,
$Q_2 \subseteq U_2$ and $Q \subseteq Q_1 \cup Q_2$.  The notion of
richness is due to Gustave Choquet
\cite[Definition~17.3]{Choquet:capacities}.  It is used mostly when
$\mathcal K$ is the collection of compact subsets of a Hausdorff
topological space, for example to build measures from contents, see
\cite[Section~53]{Halmos:mes} for example.

When $\Smythz (X)$ is rich, Klaus Keimel and Jimmie Lawson say that
$X$ satisfies \emph{Wilker's condition} \cite[paragraph before
Lemma~6.2]{keimel05}, citing Peter Wilker \cite[Theorem~7,
condition~(D)]{wilker70}.  The name seems to have caught on since
then.  Due to the precedence of Choquet, we prefer to call spaces $X$
such that $\Smythz (X)$ is rich \emph{Choquet-Wilker spaces}.

Every KT$_4$ space, namely every space whose compact subspaces are all
normal, is Choquet-Wilker \cite[Theorem~8]{wilker70}.  In particular,
every Hausdorff space and every regular space, being KT$_4$, is
Choquet-Wilker.  Every locally compact space is Choquet-Wilker
\cite[corollary to Theorem~10]{wilker70}, and every LCS-complete space
is Choquet-Wilker \cite[Theorem~8.2]{DGJL-isdt19}.  We generalize the
latter as follows.

\begin{theorem}
  \label{thm:Wilker}
  Given a compactly Choquet-complete space $X$, $Q \in \Smythz X$ and
  $U_1, U_2 \in \Open X$ such that $Q \subseteq U_1 \cup U_2$, there
  are two compact $G_\delta$ subsets $Q_1$ and $Q_2$ of $X$ such that
  $Q_1 \subseteq U_1$, $Q_2 \subseteq U_2$ and
  $Q \subseteq Q_1 \cup Q_2$.  As a consequence, every compactly
  Choquet-complete space is a Choquet-Wilker space.
\end{theorem}
\begin{proof}
  % By Theorem~\ref{thm:Smyth:comp:Chc}, $\Smythz (X)$ is convergence
  % Choquet-complete, so let $\sigma$ be a convergent winning strategy
  % for $\alpha$ on $\Smythz (X)$.
  Let $\sigma$ be a compactly winning strategy for $\alpha$ on $X$.
  We form two finitely branching trees $\mathcal T_1$ and
  $\mathcal T_2$, consisting of $\beta$-histories.  As usual, the root
  $*$ is the empty $\beta$-history and the predecessor map $p$ removes
  the last three items of the $\beta$-history in argument.  We let
  $\last_1$ and $\last_2$ map every non-empty $\beta$-history to its
  last open subset (which we usually wrote as $U_n$), and we agree
  that $\last_1$ maps the empty history to $U_1$, and $\last_2$ maps
  it to $U_2$.  We build the $\beta$-histories of $\mathcal T_1$ and
  $\mathcal T_2$ at level $n$, namely the elements of
  $L_n (\mathcal T_1)$ and of $L_n (\mathcal T_2)$, by induction on
  $n$, in such a way that the following invariant is satisfied, where
  $V_{1n} \eqdef \bigcup_{\beta \in L_n (\mathcal T_1)} \last_1
  (\beta)$ and
  $V_{2n} \eqdef \bigcup_{\beta \in L_n (\mathcal T_2)} \last_2
  (\beta)$: $Q \subseteq V_{1n} \cup V_{2n}$, $V_{1n} \subseteq U_1$,
  $V_{2n} \subseteq U_2$.  We have already built
  $L_0 (\mathcal T_1), L_0 (\mathcal T_2) \eqdef \{*\}$.  At level
  $n$, for every $x \in Q$, we have
  $Q \subseteq V_{1(n-1)} \cup V_{2(n-1)}$, hence $x$ is in
  $\last_1 (\beta_1 (x))$ for some
  $\beta_1 (x) \in L_{n-1} (\mathcal T_1)$ or in
  $\last_2 (\beta_2 (x))$ for some
  $\beta_2 (x) \in L_{n-1} (\mathcal T_2)$.  Let $A_n$ be the set of
  points $x \in Q$ that are in the first case.  The points of
  $Q \diff A_n$ are in the second case.  For every $x \in A_n$, we
  form the $\alpha$-history $\beta_1 (x), x, \last_1 (\beta_1 (x))$
  and then the open set
  $\sigma (\beta_1 (x), x, \last_1 (\beta_1 (x)))$ contains $x$ and is
  included in $\last_1 (\beta_1 (x)) \subseteq U_1$.  The points
  $x \in Q \diff A_n$ are in the second case, and then the open set
  $\sigma (\beta_2 (x), x, \last_2 (\beta_2 (x)))$ contains $x$ and is
  included in $\last_2 (\beta_2 (x)) \subseteq U_2$.  These two
  collections of open sets form an open cover of $Q$ as $x$ varies
  over $A_n \cup (Q \diff A_n) = Q$.  Since $Q$ is compact, it has a
  finite subcover, namely there are finite subsets $B_{1n}$ of $A_n$
  and $B_{2n}$ of $Q \diff A_n$ such that
  $Q \subseteq \bigcup_{x \in B_{1n}} \sigma (\beta_1 (x), x, \last_1
  (\beta_1 (x))) \cup \bigcup_{x \in B_{2n}} \sigma (\beta_2 (x), x,
  \last_2 (\beta_2 (x)))$.  We define the $\beta$-histories at level
  $n$ of $\mathcal T_1$ as the $\beta$-histories
  $\beta_1 (x), x, \last_1 (\beta_1 (x)), \sigma (\beta_1 (x), x,
  \last_1 (\beta_1 (x)))$ (with predecessor $\beta_1 (x)$) where $x$
  ranges over $B_{1n}$, and the $\beta$-histories at level $n$ of
  $\mathcal T_2$ as the $\beta$-histories
  $\beta_2 (x), x, \last_2 (\beta_2 (x)), \sigma (\beta_2 (x), x,
  \last_2 (\beta_2 (x)))$ (with predecessor $\beta_2 (x)$) where $x$
  ranges over $B_{2n}$.  It is clear that the invariant is maintained
  at level $n$, and that every element of $L_{n-1} (\mathcal T)$ has
  finitely many successors.

  We also note the following inclusions:
  $U_1 = V_{10} \supseteq V_{11} \supseteq \cdots \supseteq V_{1n}
  \supseteq \cdots$ and
  $U_2 = V_{20} \supseteq V_{21} \supseteq \cdots \supseteq V_{2n}
  \supseteq \cdots$.

  Letting $f \eqdef \last_1 \colon \mathcal T_1 \mapsto \Open (X)$ or
  $f \eqdef \last_2 \colon \mathcal T_2 \mapsto \Open (X)$, we use
  Lemma~\ref{lemma:B(T):f}, item~3, and we obtain that
  $Q_1 \eqdef \bigcup_{b \in \mathcal B_\infty (\mathcal T_1)}
  \widehat\last_1 (b)$ and
  $Q_2 \eqdef \bigcup_{b \in \mathcal B_\infty (\mathcal T_2)}
  \widehat\last_2 (b)$ are compact saturated subsets of $X$.  By
  Lemma~\ref{lemma:B(T):f}, item~4, the sets
  $\bigcup_{\beta \in L_n (\mathcal T_1)} \last_1 (\beta) = V_{1n}$
  and
  $\bigcup_{\beta \in L_n (\mathcal T_1)} \last_2 (\beta) = V_{2n}$
  ($n \in \nat$) form bases of open neighborhoods of $Q_1$ and $Q_2$
  respectively.  In particular, $Q_1 = \bigcap_{n \in \nat} V_{1n}$
  and $Q_2 = \bigcap_{n \in \nat} V_{2n}$, and therefore $Q_1$ and
  $Q_2$ are $G_\delta$.  Since $V_{1n} \subseteq U_1$ for every
  $n \in \nat$, $Q_1 \subseteq U_1$, and similarly
  $Q_2 \subseteq U_2$.  For every $x \in Q$, it remains to see that
  $x$ is in $Q_1$ or in $Q_2$.  If it were in neither, it would be
  outside some $V_{1m}$ and outside some $V_{2n}$.  Hence it would be
  outside $V_{1p}$ and $V_{2p}$ with $p \eqdef \max (m, n)$, since
  $V_{1p} \subseteq V_{1m}$ and $V_{2p} \subseteq V_{2n}$.  This is
  impossible since $Q \subseteq V_{1p} \cup V_{2p}$.
\end{proof}

\section{Baire and Completely Baire Spaces}
\label{sec:compl-baire-spac}

A space is a \emph{Baire space} if and only if every countable
intersection of dense open subsets is dense.  It is \emph{completely
  Baire} if and only if every closed subspace is a Baire space.  De
Brecht showed that every quasi-Polish space is a Baire space
\cite[Corollary~52]{deBrecht:qPolish}.  Closed subspaces of
quasi-Polish spaces are UCO hence $\bPi^0_2$, and are therefore
quasi-Polish \cite[Corollary 23]{deBrecht:qPolish}, hence Baire
spaces.  It follows that every quasi-Polish space is completely Baire.
Another route to the same result is to use the implications
quasi-Polish $\limp$ LCS-complete $\limp$ completely Baire of
\cite[Figure~1]{DGJL-isdt19}.  Those generalize to the following.
\begin{proposition}
  \label{prop:cBaire}
  Every compactly Choquet-complete space is completely Baire.
\end{proposition}
\begin{proof}
  Every closed subspace of a compactly Choquet-complete space is
  compactly Choquet-complete by Theorem~\ref{thm:closed}, hence
  Choquet-complete.  Finally, every Choquet-complete space is Baire
  \cite[Theorem 7.6.8]{goubault13a}.
\end{proof}

The following example shows that the converse of
Proposition~\ref{prop:cBaire} fails in general.
\begin{example}
  \label{exa:S0}
  Matthew de Brecht's space $S_0$ \cite{deBrecht:Hurewicz} is the set
  of finite sequences of natural numbers, ordered by the prefix
  relation, and with the lower topology, namely the topology generated
  by the complements of sets $\da x$, $x \in S_0$.  The latter form a
  countable subbase of the topology, so $S_0$ is second-countable.
  $S_0$ is clearly $T_0$, too.  $S_0$ is completely Baire
  \cite[Theorem~6.3]{deBrecht:Hurewicz}, but is not quasi-Polish, as
  argued right after Lemma~6.1 of \cite{deBrecht:Hurewicz}.  It cannot
  be compactly Choquet-complete either, since every second-countable
  $T_0$ compactly Choquet-complete space is quasi-Polish
  \cite[Theorem~9.5]{DGJL-isdt19},
\end{example}
% \begin{remark}
%   \label{rem:UCO:Chc}
%   The space $F_I \limp F'_I$ of Example~\ref{exa:UCO} is
%   Choquet-complete.  The argument goes as follows.  First, we note
%   that $F_J \limp F'_J$ is compactly Choquet-complete for every
%   countable set $J$.  The reason is that $[0, 1]^J$ is completely
%   metrizable and second-countable, hence Polish (see Example~7.7.5 of
%   \cite{goubault13a} for instance), and that $F_J \limp F'_J$ is
%   $G_\delta$ in $[0, 1]^J$, hence Polish as well
%   \cite[Proposition~7.7.7]{goubault13a}.  In order to see that
%   $F_J \limp F'_J$ is $G_\delta$, we observe that the elements
%   $\vec x \eqdef (x_j)_{j \in J}$ of $F_J \limp F'_J$ is $G_\delta$
%   are those such that $x_j=0$ for every $j \in J$ or
  
%   Indeed, in any play
%   $x_0, V_0, U_{0}, x_1, V_1, U_{1}, \cdots, x_{n-1}, V_{n-1},
%   U_{n-1}, \cdots$ on this space, every $V_n$ contains an open
%   neighborhood of $x_n$ of the form $\prod_{i \in I} I_{ni}$ where the
%   sets $I_{ni}$ are open subsets of $[0, 1]$ and $I_{ni}$ is the whole
%   of $[0, 1]$ except for finitely many values of $i$, for each
%   $n \in \nat$.
%   %!!!
% \end{remark}

\section{Sobriety}
\label{sec:sobriety}

Finally, we examine the question whether compactly Choquet-complete
spaces are sober.  This is certainly true for second-countable
compactly Choquet-complete spaces, which are quasi-Polish (a fact we
have already mentioned and which comes from Theorem~9.5 of
\cite{DGJL-isdt19}), and since every quasi-Polish space is sober
\cite[Corollary 39]{deBrecht:qPolish}.

In general, every LCS-complete space is sober \cite[Proposition
7.1]{DGJL-isdt19}, and we may wonder whether all compactly
Choquet-complete spaces are sober.  This is not the case, as the
following example shows.
\begin{example}
  \label{exa:not:sober}
  Let $X$ be any uncountable set with the cofinite topology.  $X$ is
  Noetherian, so every subset of $X$ is compact.  $X$ is $T_1$,
  compactly Choquet-complete, but not sober.
\end{example}
\begin{proof}
  $X$ is Noetherian, see \cite[Section~9.7]{goubault13a} (or the proof
  of Example~\ref{ex:Xnotccc-HXccc}: every decreasing sequence of
  closed sets is stationary).  All subspaces of Noetherian spaces are
  Noetherian \cite[Proposition 9.7.7]{goubault13a}, in particular
  compact.

  The specialization ordering of $X$ is equality, as one sees easily.
  This means that $X$ is $T_1$.

  In order to show that $X$ is compactly Choquet-complete, we will
  show that the trivial stationary strategy $\sigma$ for $\alpha$ defined
  by $\sigma (x_n, V_n) \eqdef V_n$ is compactly winning.
  Given any strategy $\tau$ for $\beta$, the $\sigma$/$\tau$ play will
  be of the form $x_0, V_0, V_0, \cdots, x_n, V_n, V_n, \cdots$ where
  $V_0 \supseteq \cdots \supseteq V_n \cdots$ and $x_n \in V_n$ for
  every $n \in \nat$.  If every $V_n$ is equal to $X$, then
  ${(V_n)}_{n \in \nat}$ is a base of open neighborhoods of $X$, which
  is non-empty and compact saturated.

  Otherwise, there is an $n_0 \in \nat$ such that each $V_n$ with
  $n \geq n_0$ is the complement of a finite set $F_n$.  Then
  $Q \eqdef \bigcap_{n \in \nat} V_n = X \diff \bigcup_{n \in \nat}
  F_n$ is trivially compact, and is the complement of a countable set
  in the uncountable set $X$; therefore $Q$ is uncountable, hence
  non-empty.

  It remains to see that for every open neighborhood $W$ of $Q$ in
  $X$, $V_n \subseteq W$ for some $n \geq n_0$.  This is clear if
  $W=X$.  Otherwise, $W$ is the complement of some finite set $F$.
  Since $Q \subseteq W$, no element of $F$ is in $Q$.  Hence, for
  every element $x \in F$, there is an index $n_x \in \nat$ such that
  $x \not\in V_{n_x}$.  Let $n \in \nat$ be larger than every $n_x$.
  Then $F$ is disjoint from $V_n$, equivalently $V_n \subseteq W$.

  Finally, we show that $X$ is not sober.  It suffices to observe that
  $X$ is hyperconnected, namely that $X$ is itself an irreducible
  closed subset of itself, that is: any two non-empty open subsets
  intersect.  Indeed, any two non-empty open subsets must be
  complements of finite subsets, so their intersection is also a
  complement of a finite subset.  But $X$ is not the closure of any
  point, since $X$ is $T_1$ and therefore closures of points are
  one-element sets.
\end{proof}

While writing this paper, we learned that Xiaoyong Xi, Chong Shen,
Wengkin Ho and Dongsheng Zhao have shown that all $T_1$ convergence
Choquet-complete spaces are sober \cite{XSHZ:convChc:model}.

% While we do not solve the question, we show that in the context of
% convergence Choquet-complete spaces, sobriety is equivalent to
% monotone convergence, and that in the context of compactly
% Choquet-complete spaces, sobriety is equivalent to $T_0$ plus
% well-filteredness.

A \emph{monotone convergence space}, also known as a \emph{d-space},
is a $T_0$ topological space $X$ that is a dcpo when considered as a
poset with its specialization ordering, and whose open subsets are all
Scott-open.  Every sober space is a monotone convergence space
\cite[Proposition 8.2.34]{goubault13a}.  In fact, every $T_0$
well-filtered space is a monotone convergence space
\cite[Lemma~I]{JGL:non-omega-wf}.
% Proof that well-filtered T0 => d-space:
% If (x_i) directed family, then (\ua x_i)_i filtered family of
% compact sat sets, so has non-empty compact sat intersection Q.
% If Q \subseteq \bigcup U_j, then some x_i is in \bigcup U_j by wf,
% hence x_i \in U_j for some j; then Q \subseteq U_j.  Therefore Q is
% supercompact, hence of the form \ua x for some x.  This x is the sup
% of (x_i).
% Let U be open and \dsup x_i be in U.  Namely, Q=\ua x \subseteq U
% where Q and x are as above.  By wf, some \ua x_i is included in U.
% So U is Scott-open.

Given a subspace $C$ of a topological space $X$, we say that a subset
$A$ of $X$ is dense in $C$ if and only if $A \cap C$ is dense in $C$,
namely if and only if the closure of $A \cap C$ in $C$ is the whole of
$C$, or equivalently every open subset $U$ of $X$ that intersects $C$
intersects $A \cap C$.
\begin{lemma}
  \label{lemma:meet:dense}
  Let $C$ be an irreducible closed subset of a topological space $X$.
  Every open subset $V$ of $X$ that intersects $C$ is dense in $C$.
\end{lemma}
\begin{proof}
  This amounts to the fact that for every open subset $U$ of $X$, if
  both $U$ and $V$ intersect $C$, then $U$ intersects $V \cap C$,
  equivalently $U \cap V$ intersects $C$.  This follows directly from
  the fact that $C$ is irreducible.
\end{proof}

\begin{proposition}
  \label{prop:conv:mcs:sober}
  Given a convergence Choquet-complete space $X$, $X$ is sober if and
  only if $X$ is a monotone convergence space.
\end{proposition}
\begin{proof}
  The only if direction is clear.  Let us assume that $X$ is a
  monotone convergence space, and let $\sigma$ be a convergent winning
  strategy for $\alpha$ on $X$.  Let also $C$ be an irreducible closed
  subset of $X$.

  For every strategy $\tau$ for $\beta$ on $X$, we say that $\tau$ is
  \emph{good} if and only if, writing the $\sigma$/$\tau$ play as
  $x_0, V_0, U_0, \cdots, x_n, V_n, U_n, \cdots$, the points $x_n$ are
  in $C$, for every $n \in \nat$.  In this situation,
  ${(V_n)}_{n \in \nat}$ is a base of open neighborhoods of some point
  $x$ of $X$ because $\sigma$ is convergent winning.  Then
  $\ua x = \bigcap_{n \in \nat} V_n$, and this implies that $x$ is
  unique, since $X$ is $T_0$.  The sets $V_n$ all intersect $C$ (at
  $x_n$), hence they are dense in $C$ by Lemma~\ref{lemma:meet:dense}.
  We have shown that every compactly Choquet-complete space, hence
  in particular every convergence Choquet-complete space, is
  completely Baire in Proposition~\ref{prop:cBaire}.  Therefore $C$ is
  Baire, so that $\bigcap_{n \in \nat} V_n$ is dense in $C$.  In other
  words, $\ua x$ is dense in $C$, and in particular $x \in C$.

  By extension, we call \emph{good point} any point $x$ obtained as
  above from a good strategy $\tau$ for $\beta$.  We have just shown
  that every good point is in $C$.

  We claim that: $(*)$ for every point $x_0$ of $C$ and every open
  neighborhood $V_0$ of $x_0$ in $X$, there is a good point $x$ in
  $V_0$ such that $x \leq x_0$.  In order to see this, we define a
  strategy $\tau$ for $\beta$ as follows.  Initially, $\tau$ simply
  returns $x_0, V_0$.  For every $n \geq 1$, we let
  $\tau (x_0, V_0, U_0, \cdots, x_{n-1}, V_{n-1}, U_{n-1})$ be
  $x_{n-1}, U_{n-1}$.  Hence, in the $\sigma$/$\tau$ play, $x_n=x_0$
  for every $n \in \nat$ and the good point $x$ associated with $\tau$
  is such that $x_0 = x_n \in V_n$ for every $n \in \nat$, so
  $x_0 \in \bigcap_{n \in \nat} V_n = \ua x$.  Therefore $x \leq x_0$.
  Additionally, $\ua x \subseteq V_0$, so $x \in V_0$.
 
  We claim that the set of good points is directed in the
  specialization ordering $\leq$ of $X$.  It is non-empty by $(*)$,
  taking an arbitrary $x_0$ from $C$ and $V_0 \eqdef X$.  Let us
  assume two good points $x$ and $x'$, obtained from good strategies
  $\tau$ and $\tau'$ respectively.  Let
  $x_0, V_0, U_0, \cdots, x_n, V_n, U_n, \cdots$ be the
  $\sigma$/$\tau$ play and
  $x'_0, V'_0, U'_0, \cdots, x'_n, V'_n, U'_n, \cdots$ be the
  $\sigma$/$\tau'$ play.  % By convention, we agree to write $U_{-1}$
  % and $U'_{-1}$ for $X$. 
  We define a new strategy $\tau''$ for $\beta$ as follows.  Given a
  $\beta$-history
  $x''_0, V''_0, U''_0, \cdots, x''_{n-1}, V''_{n-1}, U''_{n-1}$:
  % , and
  % letting $U''_{-1}$ be the whole of $X$ by convention in case $n=0$:
  \begin{itemize}
  \item if $n=0$, we know that $V_0$ intersects $C$ (at $x_0$) and
    $V'_0$ intersects $C$ (at $x'_0$); since $C$ is irreducible, $C$
    intersects $V_0 \cap V'_0$, we let $x''_0$ be a point in the
    intersection, $V''_0 \eqdef V_0 \cap V'_0$, and $x''_0, V''_0$ is
    the value of $\tau'' ()$;
  \item if $n \geq 1$ and $x''_{n-1} \in C$, then $U''_{n-1}$
    intersects $C$ (at $x''_{n-1}$), $V_n$ intersects $C$ (at $x_n$),
    and $V'_n$ intersects $C$ (at $x'_n$), so
    $U''_{n-1} \cap V_n \cap V'_n$ intersects $C$, by irreducibility;
    we let $x''_n$ be a point in the intersection,
    $V''_n \eqdef U''_{n-1} \cap V_n \cap V'_n$, and
    $\tau'' (x''_0, V''_0, U''_0, \cdots, x''_{n-1}, V''_{n-1},
    U''_{n-1})$ be $x''_n, V''_n$;
  \item otherwise $\tau'' (x''_0, V''_0, U''_0, \cdots, x''_{n-1},
    V''_{n-1}, U''_{n-1})$ is arbitrary.
  \end{itemize}
  Let $x''_0, V''_0, U''_0, \cdots, x''_n, V''_n, U''_n, \cdots$ be
  the $\sigma$/$\tau''$ play.  By induction on $n$, every $x''_n$ is
  in $C$, so $\tau''$ is good, and $V''_n \subseteq V_n \cap V'_n$.
  Let $x''$ be the good point associated with $\tau''$.  Then
  $\ua x'' = \bigcap_{n \in \nat} V''_n \subseteq \bigcap_{n \in \nat}
  V_n \cap \bigcap_{n \in \nat} V'_n = \ua x \cap \ua x'$.  In other
  words, $x''$ is above both $x$ and $x'$, and is good by definition.

  Since $X$ is a monotone convergence space, the set of good points
  has a supremum $x$.  The family of good points is directed and
  included in the closed set $C$, which is Scott-closed since $X$ is a
  monotone convergence space, so $x$ is in $C$.  We claim that $x$ is
  the largest point of $C$.  Otherwise, there would be a point
  $x_0 \in C$ such that $x_0 \not\leq x$.  The set
  $V_0 \eqdef X \diff \da x$ is open, since $\da x$ is the closure of
  $\{x\}$, and would contain $x_0$, so by $(*)$ there would be a good
  point $y$ such that $y \leq x_0$ and $y \in V_0$, namely
  $y \not\leq x$.  This is impossible: by definition of $x$, $x$ is
  above every good point, in particular above $y$.

  Now that we know that $x$ is the largest element of $C$, it follows
  that $C = \da x$, since $C$ is closed hence lower.  Therefore $X$ is
  sober.
\end{proof}

\begin{proposition}
  \label{prop:conv:wf:sober}
  Given a compactly Choquet-complete space $X$, $X$ is sober if and
  only if $X$ is well-filtered and $T_0$.
\end{proposition}
\begin{proof}
  The only if direction is clear.  In the if direction, we assume $X$
  well-filtered and $T_0$, and we consider an arbitrary irreducible
  closed subset $C$ of $X$.  Let $\sigma$ be a compactly winning
  strategy for $\alpha$ on $X$.  We use a similar strategy as in the
  proof of Proposition~\ref{prop:conv:mcs:sober}.  We say that a
  strategy $\tau$ for $\beta$ on $X$ is \emph{good} if and only if,
  writing the $\sigma$/$\tau$ play as
  $x_0, V_0, U_0, \cdots, x_n, V_n, U_n, \cdots$, the points $x_n$ are
  in $C$, for every $n \in \nat$.  In this situation,
  ${(V_n)}_{n \in \nat}$ is a base of open neighborhoods of some
  non-empty compact saturated subset $Q_\tau$ of $X$, because $\sigma$
  is compactly winning.  Let us call \emph{good} compact sets the sets
  $Q_\tau$, where $\tau$ ranges over the good strategies for $\beta$.

  $X$ is completely Baire by Proposition~\ref{prop:cBaire}, and every
  $V_n$ intersects $C$ (at $x_n$) hence is dense in $C$ by
  Lemma~\ref{lemma:meet:dense}.  Therefore
  $Q_\tau = \bigcap_{n \in \nat} V_n$ is also dense in $C$.  In
  particular, $Q_\tau \cap C$ is non-empty, for every good strategy
  $\tau$.

  We claim that: $(*)$ for every $x_0 \in C$, for every open
  neighborhood $V_0$ of $x_0$ in $X$, there is a good compact set $Q$
  such that $x_0 \in Q \subseteq V_0$.  In order to see this, we
  define a strategy $\tau$ by letting $\tau ()$ be $x_0, V_0$ and
  $\tau (x_0, V_0, U_0, \cdots, x_{n-1}, V_{n-1}, U_{n-1})$ be
  $x_{n-1}, U_{n-1}$.  This forces $x_n=x_0$ for every $n \in \nat$,
  in particular $\tau$ is good.  Then
  $Q_\tau = \bigcap_{n \in \nat} V_n$ is included in $V_0$, and
  contains $x_0$ since $x_0 = x_n \in V_n$ for every $n \in \nat$.
  
  We claim that the family of good compact sets is filtered.  It is
  non-empty: we pick some arbitrary point $x_0$ in $C$, we let
  $V_0 \eqdef X$ and the result follows from $(*)$.  Let $\tau$ and
  $\tau'$ be two good strategies for $\beta$.  We define a new
  strategy $\tau''$ exactly as in the proof of
  Proposition~\ref{prop:conv:mcs:sober}, so that the $\sigma$/$\tau'$
  play $x''_0, V''_0, U''_0, \cdots, x''_n, V''_n, U''_n, \cdots$
  satisfies $V''_0 = V_0 \cap V'_0$ and
  $V''_n = U''_{n-1} \cap V_n \cap V'_n$ for every $n \geq 1$.  In
  particular, $V''_n \subseteq V_n \cap V'_n$ for every $n \in \nat$.
  Then
  $Q_{\tau''} = \bigcap_{n \in \nat} V''_n \subseteq \bigcap_{n \in
    \nat} V_n \cap \bigcap_{n \in \nat} V'_n = Q_\tau \cap Q_{\tau'}$.

  Since $X$ is well-filtered, the intersection $Q$ of the filtered
  family of all good compact sets $Q_\tau$ is compact saturated.  It
  also intersects $C$: otherwise $Q$ would be included in the
  complement of $C$, which is open, so some $Q_\tau$ would be included
  in that complement since $X$ is well-filtered; but this is
  impossible since we have seen that $Q_\tau \cap C$ is non-empty.

  We claim that $Q \cap C$ contains exactly one point.  Otherwise, and
  since it is non-empty, it would contain two distinct points $x_0$
  and $y_0$.  Since $X$ is $T_0$, we cannot have both $x_0 \leq y_0$
  and $y_0 \leq x_0$.  Let us assume that $x_0 \not\leq y_0$, by
  symmetry.  Then $V_0 \eqdef X \diff \da y_0$ is an open neighborhood
  of $x_0$.  By $(*)$ there is a good compact set $Q_\tau$ such that
  $x_0 \in Q_\tau \subseteq V_0$.  But
  $y_0 \in Q \cap C \subseteq Q_\tau \subseteq V_0$, which is
  impossible.

  Let $x$ be the unique point of $Q \cap C$.  For every $x_0 \in C$,
  for every open neighborhood $V_0$ of $x_0$, by $(*)$ there is a good
  compact set $Q_\tau$ such that $x_0 \in Q_\tau \subseteq V_0$.  Then
  $x \in Q \cap C \subseteq Q_\tau \subseteq V_0$.  Since $V_0$ is
  arbitrary, and by definition of the specialization ordering,
  $x_0 \leq x$.  Therefore $x$ is the largest element of $C$.  Since
  $C$ is lower, $C = \da x$.  Therefore $X$ is sober.
\end{proof}

\begin{example}
  \label{REMARK:ccc-d-not-wf}
  There is a compactly Choquet-complete monotone convergence space
  that is not well-filtered: any uncountable set $X$ with the cofinite
  topology fits (see Example~\ref{exa:not:sober}).  Consequently, in
  Proposition~\ref{prop:conv:wf:sober}, the assumption ``$T_0$
  well-filtered'' cannot be replaced by ``monotone convergence
  space''.
\end{example}
\begin{proof}
  We have seen in Example~\ref{exa:not:sober} that $X$ is compactly
  Choquet-complete, $T_1$, and that all its subsets are compact.

  Since $X$ is $T_1$, $X$ is a monotone convergence space: the only
  directed families are the one-element sets, they all have a
  supremum, and every subset of $X$ is Scott-open.

  It remains to show that $X$ is not well-filtered.  We consider the
  family $\mathcal F$ of non-empty open subsets of $X$, equivalently
  of complements of finite subsets of $X$.  $\mathcal F$ is filtered,
  consists of compact saturated subsets, and their intersection is
  empty: so $\bigcap \mathcal F \subseteq \emptyset$, although no
  element of $\mathcal F$ is included in $\emptyset$.
\end{proof}

\section{Closing Remarks and Questions}
\label{sec:conc}

The following figure summarizes the position of compactly
Choquet-complete spaces among various other kinds of spaces we have
mentioned.

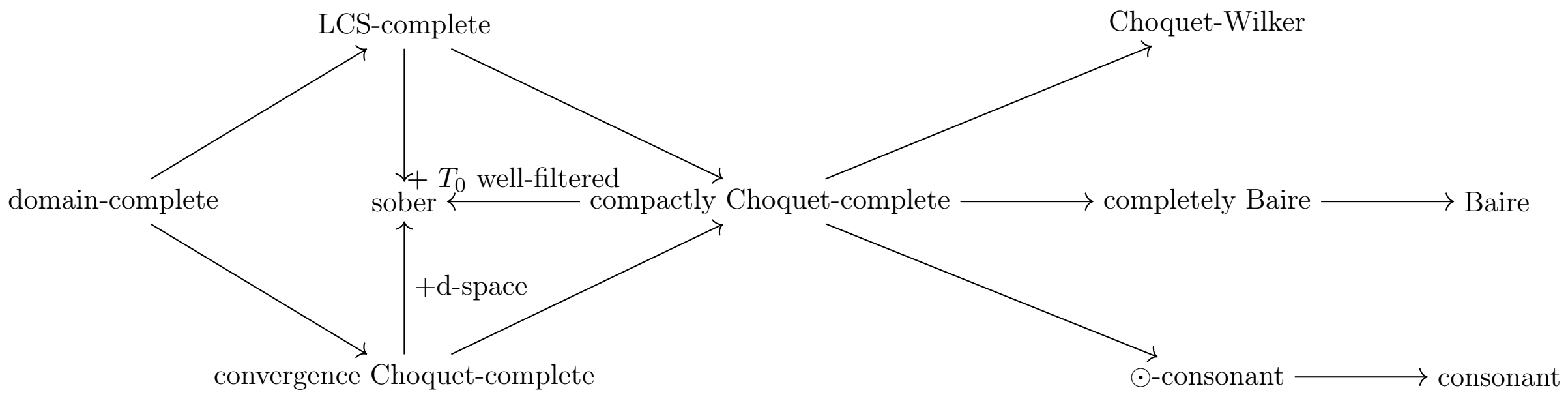
\begin{center}
    \begin{tikzpicture}[node distance = 1.8cm, auto, scale=0.75, transform shape]
        % 定义节点
        \node (S) {sober};  % 中心节点
        \node (A) [left=of S] {domain-complete};   
        \node (B) [right=of S] {compactly\ Choquet-complete};  % 右侧节点
        \node (C) [above=of S] {LCS-complete};  
        \node (D) [below=of S] {convergence\ Choquet-complete};  
        \node (F) [right=of B] {completely\ Baire};  
        \node (G) [above=of F] {Choquet-Wilker};  
        \node (I) [right=of F] {Baire};  
        \node (H) [below=of F] {$\odot$-consonant};  
        \node (J) [right=of H] {consonant};     
        % 绘制箭头
        \draw[->] (D) to node [right] {$+$d-space} (S); 
        \draw[->] (B) to node [above] {$+$ $T_0$ well-filtered} (S);  
        \draw[->] (A) to (C); 
        \draw[->] (C) to (B);  
        \draw[->] (A) to (D); 
        \draw[->] (D) to (B);  
        \draw[->] (C) to (S);
        \draw[->] (B) to (F);  
        \draw[->] (F) to (I);  
        \draw[->] (B) to (H);  
        \draw[->] (B) to (G);
        \draw[->] (H) to (J);  
    \end{tikzpicture}
    %\\Figure 1: compactly Choquet-complete spaces in relation to other classes of spaces
\end{center}

We have also shown that the class of compactly Choquet-complete spaces
is closed under several operations: taking closed subspaces,
$G_\delta$ subspaces, retracts, quasi-retracts, images under open
continuous maps, coproducts, lexicographic sums, lifts and colifts,
countable products, forming Smyth and Hoare hyperspaces, and spaces of
quasi-lenses.

% The results of this paper show that compact Choquet-completeness
% enjoys a substantial permanence theory---for instance under closed
% subspaces, $G_\delta$ subspaces, finite and countable products,
% continuous almost open surjective images, and retracts---while the
% analysis of Smyth and Hoare hyperspaces, together with the results on
% consonance, the Wilker condition, sobriety, and being completely
% Baire, places this notion more firmly within the general framework of
% non-Hausdorff topology.

Let us conclude with a few open questions.

% \begin{question}
%   \label{q:Plotkin}
%   If $X$ is compactly Choquet-complete, is its Plotkin hyperspace also
%   compactly Choquet-complete?  There are several inequivalent
%   definitions of the Plotkin hyperspace, the most popular being the
%   space of lenses with the Vietoris topology, but the space of
%   quasi-lenses is more likely to lend itself to a nice technical
%   treatment, see \cite[Section~6]{GL:hal-04018812} and further
%   references therein.
%   % , where Plotkin hyperspace is understood
%   % as in~\cite[Section 5]{de2019Commutativity}?
% \end{question}

\begin{question}
  \label{q:forbidden}
  Can one characterize spaces that are compactly Choquet-complete by
  excluding certain subspaces, in the spirit of forbidden subspace
  characterizations for quasi-Polish spaces among all $T_0$ spaces
  \cite{de2018generalization}, for sober spaces among all
  first-countable $T_0$ spaces \cite{li-jin-miao-chen-2023}, or for
  $\omega$-well-filtered spaces among $T_0$ spaces
  \cite{miao-jia-shen-li-2024}?
\end{question}

\begin{question}
  \label{q:wf}
  Is every $T_0$ well-filtered compactly Choquet-complete space LCS-complete?
\end{question}

\begin{question}
  \label{q:dspace}
  Is every convergence Choquet-complete monotone convergence space
  domain-complete?
\end{question}

\section*{Declaration of generative AI and AI-assisted technologies in the manuscript preparation process.}
\label{sec:ai}

During the preparation of this work, the authors used ChatGPT-6.2
Astra in order to find Example~\ref{exa:QL:Choquet:no}, as well as
Example~\ref{exa:regular:LCS:not:Cech} and its proof.  After using
this service, the authors reviewed and edited the content as needed
and take full responsibility for the content of the published article.
No generative AI tool was used in the discovery or proof of any other
result of this work.

\bibliographystyle{plain}
\bibliography{refs}

@string{cp = {Clarendon Press}}

@string{cup = {Cambridge University Press}}

@string{elsevier = {Elsevier Science Publishers {B.V.}}}

@string{lmcs = {Logical Methods in Computer Science}}

@string{ta = {Topology and its Applications}}

@string{tcs = {Theoretical Computer Science}}

@string{thd = {Technische Hochschule Darmstadt}}

@article{CCN74,
   author = {Chaber, J. and {\v{C}}oban, M. M. and Nagami, K.},
   title = {On monotonic generalizations of {Moore} spaces, {\v{C}ech} complete spaces and $p$-spaces},
   journal = {Fundamenta Mathematicae},
   volume = {84},
   number = {2},
   pages = {107--119},
   year = {1974},
   DOI = {10.4064/fm-84-2-107-119}
}

@article{dolecki1995when,
  title={When do the Upper {K}uratowski Topology (Homeomorphically, {S}cott Topology) and the Co-compact Topology Coincide?},
  author={Greco, Gabriele H. and Dolecki, Szymon and Lechicki, Alojzy},
  journal={Transactions of the American Mathematical Society},
  volume={347},
  pages={2869--2884},
  year={1995}
}

@article{Nogura96,
	Author = {Tsugunori, Nogura and Shakhmatov, Dmitri B.},
	Journal = {Topology and its Applications},
	Pages = {213-243},
	Title = {When does the Fell topology on a hyperspace of closed sets coincide
with the meet of the upper {K}uratowski and the lower {V}ietoris topologies?},
	Volume = {70},
	Year = {1996}}

@article{li-jin-miao-chen-2023,
  title   = {On Some Results Related to Sober Spaces},
  author  = {Li, Qingguo and Jin, Mengjie and Miao, Hualin and Chen, Siheng},
  journal = {Acta Mathematica Scientia},
  volume  = {43},
  number  = {4},
  pages   = {1477--1490},
  year    = {2023},
  doi     = {10.1007/s10473-023-0401-3},
  url     = {https://doi.org/10.1007/s10473-023-0401-3}
}

@article{miao-jia-shen-li-2024,
  title   = {{$\omega$}-well-filtered spaces revisited},
  author  = {Miao, Hualin and Jia, Xiaodong and Shen, Ao and Li, Qingguo},
  journal = {Houston Journal of Mathematics},
  volume  = {50},
  number  = {2},
  pages   = {477--495},
  year    = {2024}
}

@article{xu-shen-xi-zhao-2020,
  title   = {First Countability, {$\omega$}-Well-Filtered Spaces and Reflections},
  author  = {Xu, Xiaoquan and Shen, Chong and Xi, Xiaoyong and Zhao, Dongsheng},
  journal = {Topology and its Applications},
  volume  = {279},
  pages   = {107255},
  year    = {2020},
  doi     = {10.1016/j.topol.2020.107255},
  url     = {https://doi.org/10.1016/j.topol.2020.107255}
}

@article{hola10a,
	Author = {Hol{\'a}, {\v{L}}ubica and Zsilinszky, L{\'a}szl{\'o}},
	Journal = {Topology and its Applications},
	Number = {8},
	Pages = {1439--1447},
	Title = {{Vietoris} topology on partial maps with compact domains},
	Volume = {157},
	Year = {2010},
	Doi = {10.1016/j.topol.2009.03.057}}

@article{wilker70,
	Author = {Wilker, Peter},
	Journal = {Pacific Journal of Mathematics},
	Pages = {269-283},
	Title = {Adjoint product and hom functors in general topology},
	Volume = {34},
	Year = {1970}}

@article{xu2021coincidence,
  title={Coincidence of the Upper {V}ietoris Topology and the {S}cott Topology},
  author={Xu, Xiaoquan and Yang, Zhongqiang},
  journal={Topology and its Applications},
  volume={288},
  pages={107480},
  year={2021},
  publisher={Elsevier}
}

@incollection{abramsky94,
	Author = {Abramsky, Samson and Jung, Achim},
	Booktitle = {Semantic Structures},
	Editor = {Abramsky, Samson and Gabbay, Dov M. and Maibaum, Thomas Stephen Edward},
	Pages = {1--168},
	Publisher = cp,
	address = {Oxford},
	Series = {Handbook of Logic in Computer Science},
	Title = {Domain Theory},
	Volume = 3,
	Year = 1994}

@book{gierz03,
	Author = {Gierz, Gerhard and Hofmann, Karl H. and Keimel, Klaus and Lawson, Jimmie D. and Mislove, Michael and Scott, Dana S.},
	Publisher = cup,
	address = {Cambridge},
	Series = {Encyclopedia of Mathematics and its Applications},
	Title = {Continuous Lattices and Domains},
	Volume = 93,
	Year = {2003}}

@article{goubault12,
	Author = {Goubault-Larrecq, Jean},
	Doi = {doi:10.2168/LMCS-8(1:14)2012},
	Journal = lmcs,
	Note = {33 pages},
	Number = 1,
	Pages = {paper 14},
	Title = {{QRB}-Domains and the Probabilistic Powerdomain},
	Volume = 8,
	Year = 2012}

@book{goubault13a,
	address = {Cambridge, UK},
	Author = {Goubault-Larrecq, Jean},
	Publisher = cup,
	Series = {New Mathematical Monographs},
	Title = {Non-Hausdorff Topology and Domain Theory},
	Volume = 22,
	Year = 2013}

@article{heckmann93a,
	Author = {Heckmann, Reinhold},
	Journal = tcs,
	Pages = {59--88},
	Title = {Power domains and second order predicates},
	Volume = 111,
	Year = 1993}

@article{keimel05,
	Author = {Keimel, Klaus and Lawson, Jimmie D.},
	Journal = ta,
	Pages = {57--83},
	Title = {Measure extension theorems for {$T_0$-spaces}},
	Volume = 149,
	Year = 2005}

@article{de2018generalization,
  title={A Generalization of a Theorem of {H}urewicz for Quasi-{P}olish spaces},
  author={de Brecht, Matthew},
  journal={Logical Methods in Computer Science},
  volume={14},
  year={2018},
  publisher={Episciences. org}
}

@article{de2019Commutativity,
  title={On the Commutativity of the Powerspace Constructions},
  author={de Brecht, Matthew},
  journal={Logical Methods in Computer Science},
  volume={15},
  pages = {13:1-13:25},
  year={2019},
  publisher={Episciences. org}
}

@Book{Kelley:topology,
  author =	 {Kelley, John Leroy},
  ALTeditor = 	 {},
  title = 	 {General Topology},
  publisher = 	 {D. Van Nostrand company},
  year = 	 {1955},
  OPTkey = 	 {},
  OPTvolume = 	 {},
  OPTnumber = 	 {},
  series =	 {University Series in Higher Mathematics},
  address =	 {Princeton, New Jersey, Toronto, New York London},
  OPTedition = 	 {},
  OPTmonth = 	 {},
  OPTnote = 	 {},
  OPTannote = 	 {}
}

@phdthesis{schalk93a,
	Author = {Schalk, Andrea},
	Note = {166 pages},
	School = thd,
	Title = {Algebras for Generalized Power Constructions},
	Type = {Doctoral Thesis},
	Year = 1993}

@inproceedings{DGJL-isdt19,
  address = {Yangzhou, China},
  month = jun,
  volume = 345,
  series = {Electronic Notes in Theoretical Computer Science},
  publisher = {Elsevier Science Publishers},
  editor = {Jung, Achim and Li, Qingguo and Xu, Luoshan and Zhang, Guo-Qiang},
  acronym = {{ISDT}'19},
  booktitle = {{P}roceedings of the {I}nternational {S}ymposium on {D}omain {T}heory ({ISDT}'19)},
  author = {de Brecht, Matthew and Goubault{-}Larrecq, Jean and Jia, Xiaodong and Lyu, Zhenchao},
  title = {Domain-Complete and {LCS}-Complete Spaces},
  pages = {3-35},
  doi = {10.1016/j.entcs.2019.07.014},
  year = 2019
}

@Article{deBrecht:qPolish,
  address = {Elsevier, Netherlands},
  author = 	 {de Brecht, Matthew},
  title = 	 {Quasi-{P}olish Spaces},
  journal = 	 {Annals of Pure and Applied Logic},
  year = 	 {2013},
  OPTkey = 	 {},
  volume =	 {164},
  number =	 {3},
  pages =	 {356--381},
  OPTmonth = 	 {},
  OPTnote = 	 {},
  OPTannote = 	 {}
}

@Book{Choquet:lectures,
  author =	 {Choquet, Gustave},
  ALTeditor = 	 {},
  title = 	 {Lectures on Analysis},
  publisher = 	 {W.A. Benjamin, Inc.},
  year = 	 {1969},
  OPTkey = 	 {},
  volume =	 {I - Integration and Topological Vector Spaces},
  OPTnumber = 	 {},
  series =	 {Mathematics Lecture Note Series},
  OPTaddress = 	 {},
  OPTedition = 	 {},
  OPTmonth = 	 {},
  OPTnote = 	 {},
  OPTannote = 	 {}
}

@Article{DM:choquet,
  author = 	 {Dorais, Fran{\c{c}}ois G. and Mummert, Carl},
  title = 	 {Stationary and Convergent Strategies in {C}hoquet Games},
  journal = 	 {Fundamenta Mathematicae},
  year = 	 {2010},
  OPTkey = 	 {},
  volume =	 {209},
  OPTnumber = 	 {},
  pages =	 {59--79},
  OPTmonth = 	 {},
  OPTnote = 	 {},
  OPTannote = 	 {}
}

@Article{Martin:games,
  author = 	 {Martin, Keye},
  title = 	 {Topological Games in Domain Theory},
  journal = 	 {Topology and its Applications},
  year = 	 {2003},
  OPTkey = 	 {},
  volume =	 {129},
  number =	 {2},
  OPTpages = 	 {177--186},
  OPTmonth = 	 {},
  OPTnote = 	 {},
  OPTannote = 	 {}
}

@Book{Kechris:dec,
  author =	 {Kechris, Alexander},
  ALTeditor = 	 {},
  title = 	 {Classical Descriptive Set Theory},
  publisher = 	 {Springer-Verlag},
  year = 	 {1995},
  OPTkey = 	 {},
  volume =	 {156},
  OPTnumber = 	 {},
  series =	 {Graduate Texts in Mathematics},
  address =	 {New York},
  OPTedition = 	 {},
  OPTmonth = 	 {},
  OPTnote = 	 {},
  OPTannote = 	 {}
}

@Article{BLR:Choquet:domain,
  author = 	 {Bennett, Harold R. and Lutzer, David John and Reed, George M.},
  title = 	 {Domain Representability and the {C}hoquet Game in {M}oore and {BCO}-Spaces},
  journal = 	 {Topology and its Applications},
  year = 	 {2008},
  OPTkey = 	 {},
  volume =	 {155},
  number =	 {5},
  pages =	 {445--458},
  OPTmonth = 	 {},
  OPTnote = 	 {},
  OPTannote = 	 {}
}

@Article{MS:poset,
  author = 	 {Mummert, Carl and Stephan, Frank},
  title = 	 {Topological Aspects of Poset Spaces},
  journal = 	 {Michigan Mathematical Journal},
  year = 	 {2010},
  OPTkey = 	 {},
  volume =	 {59},
  OPTnumber = 	 {},
  pages =	 {3--24},
  OPTmonth = 	 {},
  OPTnote = 	 {},
  OPTannote = 	 {}
}

@Article{GT:stationary,
  author = 	 {Galvin, Fred and Telg{\'a}rsky, Ratislav},
  title = 	 {Stationary Strategies in Topological Games},
  journal = 	 {Topology and its Applications},
  year = 	 {1986},
  OPTkey = 	 {},
  volume =	 {22},
  number =	 {1},
  pages =	 {51--69},
  OPTmonth = 	 {},
  OPTnote = 	 {},
  OPTannote = 	 {}
}

@Article{Ponomarev:fstcountable,
  author = 	 {Ponomarev, Viktor Ivanovich},
  title = 	 {Axioms of Countability and Continuous Mappings},
  journal = 	 {Bulletin de l'Acad{\'e}mie Polonaise des Sciences, S{\'e}rie Sciences Math{\'e}matiques Astronomiques et Physiques},
  year = 	 {1960},
  OPTkey = 	 {},
  volume =	 {8},
  OPTnumber = 	 {},
  pages =	 {127--134},
  OPTmonth = 	 {},
  OPTnote = 	 {},
  OPTannote = 	 {}
}

@Article{JGL:qadj,
  author = 	 {Goubault-Larrecq, Jean},
  title = 	 {Proper Maps and Quasi-Adjoints},
  journal = 	 {Topology Proceedings},
  year = 	 {2026},
  OPTkey = 	 {},
  volume =	 {68},
  OPTnumber = 	 {},
  pages =	 {137--156},
  OPTmonth = 	 {},
  OPTnote = 	 {},
  OPTannote = 	 {}
}

@Article{Keimel:topcones2,
  author = 	 {Keimel, Klaus},
  title = 	 {Topological Cones: Functional Analysis in a {$T_0$}-Setting},
  journal = 	 {Semigroup Forum},
  year = 	 {2008},
  OPTkey = 	 {},
  volume =	 {77},
  number =	 {1},
  pages =	 {109--142},
  OPTmonth = 	 may,
  OPTnote = 	 {},
  OPTannote = 	 {}
}

@Inbook{Schröder2016,
author="Schr{\"o}der, Bernd",
title="Lexicographic Sums",
bookTitle="Ordered Sets: An Introduction with Connections from Combinatorics to Topology",
year="2016",
publisher="Springer International Publishing",
address="Cham",
pages="173--197",
isbn="978-3-319-29788-0",
doi="10.1007/978-3-319-29788-0_7",
url="https://doi.org/10.1007/978-3-319-29788-0_7"
}

@article{GL:duality,
  TITLE = {{D}e {G}root Duality and Models of Choice: Angels, Demons and Nature},
  AUTHOR = {Goubault{-}Larrecq, Jean},
  URL = {https://hal.inria.fr/hal-03195342},
  JOURNAL = {Mathematical Structures in Computer Science},
  PUBLISHER = {Cambridge University Press (CUP)},
  VOLUME = {20},
  NUMBER = {2},
  PAGES = {169--237},
  YEAR = {2010},
  OPTMONTH = Apr,
  DOI = {10.1017/S0960129509990363},
  HAL_ID = {hal-03195342},
  HAL_VERSION = {v1},
}

@Article{Choquet:capacities,
  author = 	 {Choquet, Gustave},
  title = 	 {Theory of Capacities},
  journal = 	 {Annales de l'Institut Fourier},
  year = 	 {1953--1954},
  OPTkey = 	 {},
  volume =	 {5},
  OPTnumber = 	 {},
  pages =	 {131--295},
  OPTmonth = 	 {},
  OPTnote = 	 {},
  OPTannote = 	 {}
}

@Book{Halmos:mes,
  author =	 {Halmos, Paul},
  ALTeditor = 	 {},
  title = 	 {Measure Theory},
  publisher = 	 {D. van Nostrand company},
  year = 	 {1964},
  OPTkey = 	 {},
  OPTvolume = 	 {},
  OPTnumber = 	 {},
  series =	 {The University Series in Higher Mathematics},
  address =	 {Princeton, New Jersey, Toronto London New York},
  edition =	 {8th printing, East-West student edition},
  OPTmonth = 	 {},
  note =	 {First published, 1950},
  OPTannote = 	 {}
}

@article{GL:hal-04018812,
  TITLE = {On Weakly {H}ausdorff Spaces and Locally Strongly Sober Spaces},
  AUTHOR = {Goubault-Larrecq, Jean},
  OPTURL = {https://inria.hal.science/hal-04018812},
  JOURNAL = {Topology Proceedings},
  PUBLISHER = {Auburn University Mathematics Dept.},
  VOLUME = {62},
  PAGES = {117-131},
  YEAR = {2023},
  MONTH = Oct,
  HAL_ID = {hal-04018812},
  HAL_VERSION = {v1},
}

@Misc{JGL:non-omega-wf,
  OPTkey = 	 {},
  author =	 {Goubault{-}Larrecq, Jean},
  title =	 {Characterizing non-$\omega$-Well-Filtered Spaces by Excluding Subspaces},
  howpublished = {From the Non-Hausdorff Topology and Domain Theory blog},
  month =	 feb,
  year =	 {2026},
  note =	 {\url{https://topology.lmf.cnrs.fr/characterizing-non-}$\omega$\url{-well-filtered-spaces-by-excluding-subspaces/}},
  OPTannote = 	 {}
}

@Misc{XSHZ:convChc:model,
  author       = {Xi, Xiaoyong and Shen, Chong and Ho, Weng Kin and Zhao, Dongsheng},
  title        = {Convergence {C}hoquet-complete spaces and domain representations},
  howpublished = {arXiv preprint},
  year         = {2026},
  note         = {arXiv:2607.25796 [math.GN]},
  url          = {https://arxiv.org/abs/2607.25796}
}

@Article{Heckmann:absval,
  author = 	 {Heckmann, Reinhold},
  title = 	 {Abstract Valuations: A Novel Representation of {P}lotkin Power Domain and {V}ietoris Hyperspace},
  LONGjournal = 	 {Electronic Notes in Theoretical Computer Science},
  journal = {Electron. Notes Theor. Comput. Sci.},
  year = 	 {1997},
  OPTkey = 	 {},
  volume =	 {6},
  OPTnumber = 	 {},
  OPTpages = 	 {},
  OPTmonth = 	 {},
  LONGnote =	 {Proc.\ 13th Intl.\ Symp.\ on Mathematical Foundations of Programming Semantics (MFPS'97 )},
  note = {Proc. MFPS'97},
  OPTannote = 	 {},
  url = {http://rw4.cs.uni-sb.de/~heckmann/papers/absval.ps.gz}
}

@Article{CKL:Hoare,
  author = 	 {Chen, Yu and Kou, Hui and Lyu, Zhenchao},
  title = 	 {Two Topologies on the Lattice of {S}cott Closed Subsets},
  journal = 	 {Topology and its Applications},
  year = 	 {2022},
  OPTkey = 	 {},
  volume =	 {306},
  OPTnumber = 	 {},
  pages =	 {107918},
  OPTmonth = 	 {},
  OPTnote = 	 {},
  OPTannote = 	 {}
}

@Article{Hertling:sup,
  author = 	 {Hertling, Peter},
  title = 	 {Topological Properties of the Binary Supremum Function},
  journal = 	 {Semigroup Forum},
  year = 	 {2022},
  OPTkey = 	 {},
  volume =	 {104},
  OPTnumber = 	 {},
  pages =	 {618--646},
  OPTmonth = 	 {},
  OPTnote = 	 {},
  OPTannote = 	 {}
}

@Article{deBrecht:Hurewicz,
  author = {de Brecht, Matthew},
  title= {A Generalization of a Theorem of {H}urewicz for Quasi-{P}olish Spaces},
  journal      = {Logical Methods in Computer Science},
  volume       = {14},
  number       = {1},
  year         = {2018},
  url          = {https://doi.org/10.23638/LMCS-14(1:13)2018},
  doi          = {10.23638/LMCS-14(1:13)2018},
  bibsource    = {dblp computer science bibliography, https://dblp.org}
}
\end{document}